\documentclass[11pt,reqno]{amsart}
\usepackage{CJK}

\usepackage{amsmath,amssymb,amsthm,amsfonts,mathtools}
\usepackage{mathrsfs}
\usepackage{xcolor}
\usepackage{hyperref}
\usepackage[noabbrev]{cleveref}
\usepackage{tikz}
\usepackage{amsmath}
\allowdisplaybreaks[4]
\usetikzlibrary{patterns}

\makeatletter
\@namedef{subjclassname@2020}{%
    \textup{2020} Mathematics Subject Classification}
\makeatother

\newcommand{\R}{\mathbb R}
\newcommand{\dd}{\,d}
\newcommand{\calC}{\mathcal C}

\newcommand{\supp}{\operatorname{supp}}

\DeclareSymbolFont{largesymbolsA}{U}{esint}{m}{n}
\DeclareMathSymbol{\fintop}{\mathop}{largesymbolsA}{'037}
\newcommand{\fint}{\fintop\nolimits}

\newcommand{\ind}{\mathbf{1}}

\newcommand{\osc}{\operatorname*{osc}}

\theoremstyle{plain}
\newtheorem{theorem}{Theorem}[section]
\newtheorem{lemma}[theorem]{Lemma}
\newtheorem{proposition}[theorem]{Proposition}

\theoremstyle{definition}

\theoremstyle{remark}
\newtheorem{remark}[theorem]{Remark}

\numberwithin{equation}{section}

\crefname{theorem}{Theorem}{Theorems}
\Crefname{theorem}{Theorem}{Theorems}
\crefname{lemma}{Lemma}{Lemmas}
\Crefname{lemma}{Lemma}{Lemmas}
\crefname{proposition}{Proposition}{Propositions}
\Crefname{proposition}{Proposition}{Propositions}
\crefname{corollary}{Corollary}{Corollaries}
\Crefname{corollary}{Corollary}{Corollaries}
\crefname{definition}{Definition}{Definitions}
\Crefname{definition}{Definition}{Definitions}
\crefname{assumption}{Assumption}{Assumptions}
\Crefname{assumption}{Assumption}{Assumptions}
\crefname{remark}{Remark}{Remarks}
\Crefname{remark}{Remark}{Remarks}
\crefname{section}{Section}{Sections}
\Crefname{section}{Section}{Sections}

\title[Harnack inequalities]
{On Harnack inequalities for nonlocal double phase problems}

\author[Y. Fang, M. Weidner and C. Zhang \hfil \hfilneg]{Yuzhou Fang, Marvin Weidner and Chao Zhang}

\address{Yuzhou Fang \hfill\break School of Mathematics, Harbin Institute of Technology, Harbin 150001, China}
\email{18b912036@hit.edu.cn}

\address{Marvin Weidner\hfill\break Institute for Applied Mathematics, University of Bonn, Endenicher Allee 60, 53115 Bonn, Germany}
\email{mweidner@uni-bonn.de}

\address{Chao Zhang \hfill\break School of Mathematics and Institute for Advanced Study in Mathematics, Harbin Institute of Technology, Harbin 150001, China}
\email{czhangmath@hit.edu.cn}

\hypersetup{
    colorlinks=false,
    pdfborder={0 0 1},
    linkbordercolor={1 0 0},
    citebordercolor={0 1 0},
    urlbordercolor={0 1 1},
    pdftitle={Harnack-type estimates for nonlocal double phase functionals},
    pdfauthor={Yuzhou Fang and Chao Zhang},
    pdfsubject={Regularity theory for nonlocal double phase variational problems},
    pdfcreator={LaTeX with hyperref},
    pdfkeywords={Local upper estimates; Harnack-type estimates; nonlocal double phase functionals; intrinsic tails}
}

\begin{document}

\begin{abstract}
We show that the Harnack inequality fails for weak solutions of nonlocal double phase equations. This reveals a phenomenon arising from the interplay between nonlocality and non-autonomous non-standard growth, which is absent in both local double phase and nonlocal problems with Orlicz growth.
Despite this failure, our main result establishes a generalized Harnack inequality based on a new potential-theoretic notion of a nonlocal tail adapted to the double phase structure. We also demonstrate the sharpness of our result by proving a two-sided estimate for the supremum in terms of the infimum and the nonlocal tail term.
\end{abstract}

\maketitle

\begingroup
\setlength{\parskip}{0pt}
%\tableofcontents
\endgroup

\section{Introduction}

In this article, we develop the theory of Harnack inequalities for nonlocal double phase equations,
whose prototype is given by
\begin{equation*}
    \text{P.V. } \int_{\R^n}
    \bigg(
    \frac{|u(x)-u(y)|^{p-2}(u(x)-u(y))}
    {|x-y|^{n+sp}} +a(x,y)
    \frac{|u(x)-u(y)|^{q-2}(u(x)-u(y))}
    {|x-y|^{n+tq}}
    \bigg)\dd y=0,
\end{equation*}
where $a : \R^n \times \R^n \to [0,\infty)$ is a symmetric modulating coefficient and we assume that
\begin{align}
\label{eq:exponents}
0<s,t<1, \qquad 1<p<q<\infty.
\end{align}
Since their introduction by De Filippis and Palatucci
\cite{DP19}, nonlocal double phase problems have attracted considerable attention in the regularity
theory of nonlocal equations (see \cite{SM22,BOS22,Balci23,FZ23,Kim25,FKZ26,GLZ26,LOS26,FZ26a,DJM26}). Their distinctive feature is the coexistence of two phases with different growth exponents $p,q$ and possibly different orders of differentiability $s,t$. The modulating coefficient $a$ determines where the $(q,t)$-phase is active. The resulting interplay between the two phases makes these equations a prototypical nonlocal model with nonautonomous nonstandard growth.

\subsection{Main results}
Our first main result shows that the \emph{Harnack inequality fails for nonlocal double phase problems}, even for globally nonnegative solutions and smooth coefficients.
This stands in stark contrast to the validity of the Harnack inequality for both local double phase problems \cite{BCM15,BO20} as well as for a wide range of nonlocal elliptic and parabolic equations \cite{BL02,CK03,CS09,K12,DKP14,Coz17,Str19,CKW20,KW24ns,KW24,LW25,L26,P26,CDS26,CN25,CN26,SSY26,SSY26a}, including nonlocal equations with Orlicz growth \cite{CKW22,CKW23,BKO,BKS23}.
Our result thus reveals a phenomenon arising from
the interplay between nonlocality and nonautonomous
nonstandard growth.

\begin{theorem}\label{thmf-intro}
Let $\alpha > 0$, $s,t\in(0,1)$, and $1<p<q$ with $sp\le n$. For any $\varepsilon \in (0,\frac{1}{16})$ there is a smooth symmetric function $a_\varepsilon\ge0$ satisfying
$$
\operatorname*{ess\,inf}_{\mathbb{R}^n\times\mathbb{R}^n}a_\varepsilon=0, \quad \|a_\varepsilon\|_{C^{\alpha}}\lesssim 1,
$$
 and a solution $u_\varepsilon\ge0$ in $\mathbb{R}^n$ to
$$
(-\Delta_p)^su_\varepsilon(x)+\text{P.V. }\int_{\mathbb{R}^n}a_\varepsilon(x,y)\frac{|u_\varepsilon(x)-u_\varepsilon(y)|^{q-2}(u_\varepsilon(x)-u_\varepsilon(y))}{|x-y|^{n+tq}}\,dy=0   \quad\text{in } B_1,
$$
such that for $\xi=\frac{e_1}{32}$ it holds $u_\varepsilon(\xi)\neq0$ and
$$
\sup_{B_{1/2}} u_\varepsilon \asymp 1, \qquad \frac{u_\varepsilon(0)}{u_\varepsilon(\xi)} \asymp \varepsilon^{\frac{sp-n}{p-1}} + |\log(\varepsilon)| \rightarrow\infty ~~ \text{ as }\varepsilon\rightarrow0.
$$
\end{theorem}

Several remarks on our first main result are in order.

\begin{remark}
Following the developments in the local theory (see \cite{CM15b,BCM15,BO20}), considerable effort has recently been devoted to establishing Harnack inequalities for nonlocal double phase problems. To put \autoref{thmf-intro} into perspective, it is instructive to recall some of these results and identify further settings in which the Harnack inequality remains valid.

\begin{itemize}

\item The Harnack inequality holds true in the special case $p=q$ and $s < t$, as has been shown in \cite{LOS26}. \autoref{thmf-intro} thus complements this result. It is an intriguing research question to analyze the case $p > q$.

\item In \cite{Kim25}, the Harnack inequality has been established under the additional assumption $\operatorname*{ess\,inf}a>0$, which makes the contribution of the $q$-phase comparable to $(-\Delta_q)^t$.

\item The Harnack inequality has also been established for mixed local--nonlocal double phase functionals (i.e. in case $t=1$) in \cite{BLS25}.

\item The Harnack inequality holds true if $n < sp$, as we establish below (see \autoref{thm:nsp-Harnack}).
\end{itemize}

\end{remark}

As we explain in more detail below, the proof of \autoref{thmf-intro} exploits the sensitivity of the nonlocal double phase operator to the exterior data. By a suitable choice of the modulating coefficient $a$, we guarantee that only a small region of the solution domain interacts with the nonzero exterior datum through the $q$-phase. Since $p < q$, we can make this effect strong while keeping the contribution of the $p$-phase negligible. This leads to a violation of the Harnack inequality. This suggests that the failure of the Harnack inequality can be quantified in terms of the strength of these long-range interactions. We are thus led to the following question:
\begin{equation*}
    \begin{gathered}
    \textit{What is the correct form of the Harnack inequality for nonlocal double phase equations?}
    \end{gathered}
\end{equation*}

In this paper, we give an answer to this question by defining a new nonlocal tail term that is adapted to the double phase structure and captures the nonlocal interactions in an optimal way. We set
\begin{equation*}
h_{z,r}(\tau):=\frac{\tau^{p-1}}{r^{sp}}+a_{z,r}^-\frac{\tau^{q-1}}{r^{tq}}  \quad\text{with } a_{z,r}^-=\inf_{B_r(z)\times B_r(z)} a(x,y)
\end{equation*}
and define the nonlocal tail term of a nonnegative function $u$ as follows:
\begin{align*}
\mathcal{T}_{R,x_0}(u) := \sup_{z \in B_{R}(x_0)} \int_0^{\frac R{256}} h_{z,r}^{-1} \left( \fint_{B_r(z)} \int_{\R^n\setminus B_{R}(x_0)} \left[ \frac{u(y)^{p-1}}{|y-x_0|^{n+sp}} +a(x,y)\frac{u(y)^{q-1}}{|y-x_0|^{n+tq}} \right] \,dy dx \right) \frac{dr}{r}.
\end{align*}

Our next main result establishes a generalized Harnack inequality involving $\mathcal{T}_{R,x_0}$. We consider not only solutions to the prototype model but allow for the following class of nonlocal double phase operators with measurable coefficients of the form
\begin{align}\label{Eu}
\begin{split}
    \mathcal Lu(x) &     := \text{P.V. }\int_{\R^n}\big(|u(x)-u(y)|^{p-2} (u(x)-u(y)) K_{sp}(x,y) \\
    &\qquad\qquad\qquad + a(x,y)|u(x)-u(y)|^{q-2} (u(x)-u(y)) K_{tq}(x,y)
    \big)\,dy,
    \end{split}
\end{align}
where the kernels \(K_{sp}, K_{tq} : \R^n \times \R^n \to [0,\infty]\) are assumed to be symmetric and satisfy the following uniform ellipticity assumption for some \(\Lambda\ge1\):
\begin{equation}\label{eq:kernel-bounds}
    \frac{\Lambda^{-1}}{|x-y|^{n+sp}}
    \le K_{sp}(x,y)\le
    \frac{\Lambda}{|x-y|^{n+sp}},\quad
    \frac{\Lambda^{-1}}{|x-y|^{n+tq}}
    \le K_{tq}(x,y)\le
    \frac{\Lambda}{|x-y|^{n+tq}}.
\end{equation}

Our second main result reads as follows:

\begin{theorem}
\label{thm:gen-Harnack}
Let $0<s,t<1$, $1<p\le q<\infty$ and $\alpha \in [0,1]$. Assume that there is $A > 0$ such that
\begin{equation}
\label{eq:ass}
\left\{
\begin{alignedat}{3}
|a(x_1,y_1)-a(x_2,y_2)|
    &\le A (|x_1-x_2|+|y_1-y_2|)^\alpha,
    \qquad & \alpha < tq &\le sp+\alpha,
    \qquad && \text{if } s\le t, \\[2mm]
|a(x,y)|
    &\le A,
    & tq &\le sp,
    && \text{if } s>t.
\end{alignedat}
\right.
\end{equation}
Let $R \in (0,1]$ and $x_0 \in \R^n$. Let $u$ be a globally nonnegative, locally bounded weak solution of
\begin{equation}\label{main}
\mathcal L u = 0 \quad\text{ in }  B_{2R}(x_0).
\end{equation}
Then, it holds
\begin{align*}
C^{-1} \sup_{B_R(x_0)} u \le \inf_{B_R(x_0)} u + \mathcal{T}_{R,x_0} u \le C \sup_{B_R(x_0)} u,
\end{align*}
where $C > 0$ depends only on $n,\Lambda,p,q,s,t,\alpha,A,\Vert u \Vert_{L^\infty(B_{2R}(x_0))}$.
\end{theorem}

To the best of our knowledge, \autoref{thm:gen-Harnack} provides the first Harnack inequality for nonlocal double
phase problems in the range $p < q$.
The essential feature of our result is that it establishes a \emph{two-sided estimate} in the same way as the classical Harnack inequality. The tail $\mathcal{T}_{R,x_0}$ compensates for the failure of the classical Harnack inequality and is at the same time controlled by the local supremum of $u$. In this sense, $\mathcal{T}_{R,x_0}$ corrects the nonlocal Harnack inequality in an optimal way and hence, \autoref{thm:gen-Harnack} gives a complete answer to the question posed above. Moreover, the validity of the classical Harnack inequality is equivalent to $\mathcal{T}_{R,x_0}(u)\le C\inf_{B_R(x_0)}u$.

The assumptions on the coefficient $a$ and the exponents $s,t,p,q,\alpha$ are in align with the regularity theory of nonlocal double phase problems (see \cite{DP19,BOS22,FKZ26}).\footnote{In fact, both conditions are sharp for the two-sided estimate in \autoref{thm:gen-Harnack}, as can be seen by considering constant solutions and $a(x,y)=\min\{|x-y|^\beta,1\}$, in which case $\mathcal{T}_{R} \gtrsim R^{\frac{sp+\beta-tq}{p-1}}$.} Note that, in the limit $s,t\to1$, the condition $tq\le sp+\alpha$ reduces to the classical assumption $q\le p+\alpha$ in the regularity theory of bounded minimizers of local double phase functionals \cite{BCM15,CM15a}. Also, the dependence of $C$ on the local supremum of $u$ is natural in view of the corresponding results in the local theory \cite{BCM15,BO20}.\footnote{Actually, $C$ only depends on an upper bound of the supremum of $u$ in \cite{BCM15,BO20} and also in \autoref{thm:gen-Harnack}.}

Moreover, note that the local boundedness assumption of $u$ in \autoref{thm:gen-Harnack} is automatically satisfied under suitable integrability assumptions on the exterior data and the following closeness condition on $p,q$ (see \cite{BOS22,FKZ26}):
\begin{equation}\label{eq:sobolev-range}
    q\le\frac{np}{n-sp}
    \quad\text{if }sp<n,
    \qquad
    p\le q<\infty
    \quad\text{if }sp\ge n.
\end{equation}

\subsection{Choice of the nonlocal tail}

The question of how to quantify the influence of the exterior data has played a central role in the theory of nonlocal Harnack inequalities. Starting with the works of Kassmann \cite{K07,K12} and Di Castro, Kuusi and Palatucci \cite{DKP14,DKP16} for fractional $p$-Laplace-type equations, tail terms of the form
\[
    \left(R^{sp}\int_{\R^n\setminus B_R(x_0)}
    \frac{u_-(y)^{p-1}}{|y-x_0|^{n+sp}}\,dy
    \right)^{\frac{1}{p-1}}
\]
were introduced to account for possible negative exterior values of the solution. In the present setting, however, a tail term is needed even for globally nonnegative solutions.

A central difficulty in the context of double phase problems comes from the possible degeneracy of the modulating coefficient $a$ in $x$ and in $y$. After integrating with respect to the exterior variable $y$, one is left with the question of how to measure the resulting contributions in the interior variable $x$. The tails that were previously considered in the literature of nonlocal double-phase problems (see \cite{BOS22,FKZ26}) simply take the supremum with respect to $x$,
\begin{align*}
 h_{x_0,2R}^{-1}\left( \sup_{x\in B_{2R}(x_0)}
    \int_{\mathbb R^n\setminus B_{R}(x_0)}
    \left[
        \frac{u(y)^{p-1}}{|y-x_0|^{n+sp}}
        +a(x,y)\frac{u(y)^{q-1}}{|y-x_0|^{n+tq}}
    \right]\,dy \right) .
\end{align*}
As the construction of the counterexample in \autoref{thmf-intro} shows, such tails cannot in general be controlled by the local supremum of $u$ (see Section \ref{sec4}). The particular form of $\mathcal{T}_{R,x_0}$ is thus crucial for the two-sided estimate in \autoref{thm:gen-Harnack} to hold.

A related difficulty arises for nonlocal parabolic and kinetic equations where the equation additionally depends on the time and transport variables. In the linear parabolic setting, the introduction of an $L^1_t$ tail in time was central to establishing the parabolic Harnack inequality in \cite{KW24} (see also \cite{L26,P26,CDS26} for recent nonlinear extensions). The kinetic setting is even closer to ours, since there the classical Harnack inequality also fails even for globally nonnegative solutions \cite{KW24kin}. One-sided Harnack-type inequalities involving a suitable $L_{t,x}^{\gamma}$ tail as an error term have subsequently been established in \cite{APP24}. The failure of the classical Harnack inequality for globally nonnegative solutions is also known for linear nonlocal operators with singular jump measures (see \cite{BS07,BC10}). In contrast to all of these results, \autoref{thm:gen-Harnack} shows that a suitable choice of the tail allows to recover a \emph{two-sided generalized Harnack inequality even in a setting where the classical Harnack inequality fails}.

The definition of $\mathcal{T}_{R,x_0}$ is inspired by nonlinear potential theory, in particular by the pointwise estimates for solutions to equations with measure data developed in \cite{KM92,KM94,TW02,DM10,KM12,KM14,CGZ24,B26}.
The key observation is that the long-range interactions enter the energy estimates in the same way as a source term of an inhomogeneous equation, through expressions of the form  (see \eqref{8-4-7} in Lemma \ref{lem8-4})
\[
    \int_{B_{2R}(x_0)} \mathfrak f_{R}(u;x)\varphi(x)\,dx,
\]
where $\varphi$ is a suitable test function supported inside $B_{R}(x_0)$ and
\[
    \mathfrak f_{R}(u;x):= \int_{\mathbb R^n\setminus B_{R}(x_0)} \left[\frac{u(y)^{p-1}}{|y-x_0|^{n+sp}}         +a(x,y)\frac{u(y)^{q-1}}{|y-x_0|^{n+tq}} \right]\,dy.
\]
In view of nonlinear potential theory it is thus natural to quantify the effect of the
exterior values by means of a Wolff-type potential of $\mathfrak f_{R}(u)$ adapted to the double
phase structure, namely
\[
    \mathbf W^f(z,L):=\int_0^L h_{z,r}^{-1}\left(\fint_{B_r(z)}f\,dx\right)\frac{dr}{r}.
\]
Indeed, our nonlocal tail term is precisely given by
\[
    \mathcal T_{R,x_0}(u)=\sup_{z\in B_{R}(x_0)}\mathbf W^{\mathfrak f_{R}(u)}(z,R/256).
\]

\begin{remark}\label{1.9}
Note that if $\mathfrak f_{R}(|u|)\in L^\gamma(B_{2R}(x_0))$ with
$\gamma>\max\{1,n/\min\{sp,tq\}\}$, then it holds
\begin{equation}\label{r1}
    \mathcal T_{R,x_0}(|u|) \le C h_{x_0,2R}^{-1}\left( \left(\fint_{B_{2R}(x_0)} \mathfrak f_{R}(|u|;x)^\gamma\,dx \right)^{1/\gamma}\right),
\end{equation}
where $C=C(n,p,q,s,t,\gamma)$. If $a^-_{2R}=0$, it suffices to assume $\gamma>\max\{1,n/sp\}$. The proof of this statement is given at the end of Section \ref{wolff}.
\end{remark}

The proof of \autoref{thm:gen-Harnack} relies on new upper and lower potential-type estimates for nonlocal
double phase operators. To this end, we adapt the methods recently developed in nonlinear nonlocal potential theory  \cite{KMS15,KKP17,KLL23,NOS24,KLL25,NNSW24,DKLN25,DKLN25p}. Let us also mention the recent work by Baroni \cite{B26}, which appeared during the completion of this manuscript and establishes potential estimates for local double phase equations with measure data. To establish the desired nonlocal theory, we treat the long-range
interactions in a similar way as a source term of an inhomogeneous equation and prove estimates on the solution in terms of the Wolff-type potential of $\mathfrak f_R(u)$. An essential difficulty, however, is that the nonlocal contributions depend on the solution itself and vary from scale to scale. In particular, we have to keep track of these interactions at intermediate scales and control how they accumulate throughout the entire proof (see Lemma \ref{lem8-5}).

\subsection{Further results}

The combination of upper and lower potential-type estimates allows us to show the following pointwise estimate, which provides a precise description of the influence of the long-range interactions on the solution at each point. This result implies \autoref{thm:gen-Harnack} as an immediate corollary.

\begin{theorem}[Two-sided bounds with Wolff potential]\label{lower}
Let $0<s,t<1$, $1<p\le q<\infty$ and $\alpha \in [0,1]$. Assume that there is $A > 0$ such that \eqref{eq:ass} holds.
Let $R \in (0,1]$ and $x_0 \in \R^n$. Let $u$ be a globally nonnegative, locally bounded weak solution of \eqref{main} in $B_{2R}(x_0)$. Then, it holds
\begin{align*}
 C^{-1} u(z)\le \left(\inf_{B_R(x_0)}u+\mathbf W^{\mathfrak{f}_{R}(u)}(z,R/256)\right) \le C u(z), \quad \text{a.e. } z \in B_{3R/2}(x_0),
\end{align*}
where $C > 0$ depends only on $n,\Lambda,p,q,s,t,\alpha,A,\Vert u \Vert_{L^\infty(B_{2R}(x_0))}$.
\end{theorem}

Note that \autoref{lower} also implies a two-sided bound for $\Vert u \Vert_{L^1(B_R(x_0))}$ in terms of an integral average of $\mathbf W^{\mathfrak f_{R}(u)}$ in $z$ and $\inf_{B_R(x_0)} u$, which is of independent interest.

Moreover, we obtain the following Harnack-type inequality for solutions that are allowed to be negative in the exterior of the solution domain.

\begin{theorem}[Harnack inequality]\label{thmharnack}
Let $0<s,t<1$, $1<p\le q<\infty$ and $\alpha \in [0,1]$. Assume that there is $A > 0$ such that \eqref{eq:ass} holds.
Let $R \in (0,1]$ and $x_0 \in \R^n$. Let $u$ be a locally bounded weak solution of \eqref{main} in $B_{2R}(x_0)$ with $u \ge 0$ in $B_{2R}(x_0)$. Then, it holds
\begin{equation*}
 \sup_{B_{R}(x_0)}u\le C\left[\inf_{B_{R}(x_0)}u+ \mathcal{\widetilde{T}}_{R,x_0}(|u|)\right],
\end{equation*}
where 
\begin{align*}
\mathcal{\widetilde{T}}_{R,x_0}(|u|)=\sup_{z\in B_{3R/2}(x_0)}\mathbf W^{\mathfrak f_{R}(|u|)}(z,R/256),
\end{align*}
and $C>0$ depends only on $n,\Lambda,p,q,s,t,\alpha,A$ and $\Vert u \Vert_{L^\infty(B_{2R}(x_0))}$.
\end{theorem}

In the preceding result and in those below we use the slightly larger nonlocal tail $\mathcal{\widetilde{T}}_{R,x_0}(|u|)$, which is more convenient when dealing with sub- and supersolutions that may change sign in the exterior of the solution domain.

We also have the following local boundedness estimate for subsolutions. Similar estimates have previously been established for weak solutions in \cite{BOS22} and for minimizers in \cite{FKZ26}. The following result generalizes \cite[Theorem 1.1]{BOS22} and \cite[Theorem 2.10]{FKZ26} in the sense that the exterior data enter the estimate only through the tail $\mathcal{\widetilde{T}}_{R,x_0}$.

\begin{theorem}[Supremum estimate]\label{thmw}
Let $0<s,t<1$, $1<p\le q<\infty$ and $\alpha \in [0,1]$. Assume that there is $A > 0$ such that \eqref{eq:ass} holds. Let $R \in (0,1]$ and $x_0 \in \R^n$. Let $u$ be a locally bounded weak subsolution of \eqref{main} in $B_{2R}(x_0)$. Then, for every $\ell>0$,
\begin{equation}\label{sw}
 \sup_{B_{R}(x_0)}u\le C_\ell\left[\left(\fint_{B_{2R}(x_0)}u_+^\ell\,d x\right)^{1/\ell} + \mathcal{\widetilde T}_{R,x_0}(u_+)\right],
\end{equation}
where $C>0$ depends only on $\ell, n,\Lambda,p,q,s,t,\alpha,A,\Vert u \Vert_{L^\infty(B_{2R}(x_0))}$.
\end{theorem}

We also prove a weak Harnack-type estimate for locally nonnegative supersolutions. This result generalizes \cite[Theorem 2.5]{FKZ26} in the sense that the exterior data enter the estimate only through the tail $\widetilde{\mathcal{T}}_{R,x_0}$.

\begin{theorem}[Weak Harnack estimate]\label{thmweak}
Let $0<s,t<1$, $1<p\le q<\infty$ and $\alpha \in [0,1]$. Assume that there is $A > 0$ such that \eqref{eq:ass} holds. Let $R \in (0,1]$ and $x_0 \in \R^n$. Let $u$ be a locally bounded weak supersolution of \eqref{main} in $B_{2R}(x_0)$ with $u\ge0$ a.e. in $B_{2R}(x_0)$. Then, for every $0<\ell\le p-1$,
\begin{equation}\label{T2-1}
 \left(\fint_{B_{2R}(x_0)}u^\ell\,d x\right)^{1/\ell}\le C\left[\inf_{B_{R}(x_0)}u+ \mathcal{\widetilde T}_{R,x_0}(u_-)\right],
\end{equation}
where $C>0$ depends only on $ n,\Lambda,p,q,s,t,\alpha,A,\Vert u \Vert_{L^\infty(B_{2R}(x_0))}$
\end{theorem}

Note that \autoref{thmw} and \autoref{thmweak} provide a natural starting point for establishing H\"older continuity of solutions under an optimal tail integrability assumption, similar to the recent parabolic theory developed in \cite{KW24} (see also \cite{Liao24}). In the context of nonlocal double phase equations, H\"older regularity was first established for globally bounded solutions in \cite{DP19,FZ23} and subsequently for weak solutions in the space $L^{q-1}_{sp}(\mathbb R^n)$ in \cite{BOS22}.

Finally, we prove that the classical Harnack inequality holds in case $n < sp$. Note that this perfectly complements the condition $n \ge sp$ covered by our counterexample (see \autoref{thmf-intro}).

\begin{theorem}
\label{thm:nsp-Harnack}
Let $0<s,t<1$, $1<p\le q<\infty$ with $sp > n$ and $\alpha \in [0,1]$. Assume that there is $A > 0$ such that \eqref{eq:ass} holds. Let $R \in (0,1]$ and $x_0 \in \R^n$. Let $u$ be a globally nonnegative, locally bounded weak solution of \eqref{main} in $B_{2R}(x_0)$. Then,
\begin{equation*}
\sup_{B_{R}(x_0)}u \le C \inf_{B_{R}(x_0)}u,
\end{equation*}
where $C>0$ depends only on $n,\Lambda,p,q,s,t,\alpha,A,\Vert u \Vert_{L^\infty(B_{2R}(x_0))}$.
\end{theorem}

Altogether, \autoref{thmf-intro}, \autoref{thm:gen-Harnack}, and \autoref{thm:nsp-Harnack} provide a complete understanding of the validity and failure of Harnack inequalities for nonlocal double-phase problems in the range $p < q$ and under the natural structural assumptions \eqref{eq:ass}.

It is an intriguing question for future research to develop a corresponding theory in the regime $p > q$. A closer examination of the counterexample in \autoref{thmf-intro} suggests that the classical Harnack inequality may fail in certain sub-regimes of $p > q$ also in this setting. Strikingly, the failure in this case seems to be due to small rather than large exterior values.

\subsection{Sketch of the proof of Theorem \ref{thmf-intro}}
\label{sec:counterexample-intro}

The goal of this subsection is to provide the main argument of the proof of Theorem \ref{thmf-intro} in the special case $p=2<q$ and for $2s < n$. Since the proof is less technical in this situation, we hope that this way, the reader can grasp more quickly the idea behind the counterexample to the Harnack inequality.

As before, we set
\begin{align*}%\label{L2}
\mathcal{L}_\varepsilon u(x):=(-\Delta)^s u(x)+\int_{\R^n}a_\varepsilon(x,y)\frac{|u(x)-u(y)|^{q-2}(u(x)-u(y))}{|x-y|^{n+tq}}\,dy.
\end{align*}

Let $\varepsilon \in (0,1/16)$, $z_0 \in \R^n$ with $|z_0| = 3$. We construct a symmetric modulating coefficient $a_\varepsilon$ with
\begin{align*}
 \supp\, a_\varepsilon \subset (B_\varepsilon\times B_\varepsilon(z_0)) \cup (B_\varepsilon(z_0) \times B_\varepsilon), \qquad a_\varepsilon = \varepsilon^\alpha ~~ \text{ in } (B_{\varepsilon/2}\times B_{\varepsilon/2}(z_0)) \cup (B_{\varepsilon/2}(z_0) \times B_{\varepsilon/2})
\end{align*}
and $\Vert a_\varepsilon \Vert_{C^{\alpha}}\lesssim 1$, which can easily be achieved by mollification.

The main observation is that $a_\varepsilon$ (and therefore the $q$-phase) interacts with the exterior of $B_1$ only in the small ball $B_\varepsilon$. To make use of this, we consider $u$ to be the solution to the Dirichlet problem
\[
\left\{
\begin{aligned}
    \mathcal L_\varepsilon u &= 0
        &&\text{in } B_1,\\
    u &= \varepsilon^{-\gamma}\ind_{E_\varepsilon(z_0)}
        &&\text{on } B_1^c.
\end{aligned}
\right.
\]
where we choose $E_\varepsilon(z_0):=B_{\varepsilon^{N/n}}(z_0)$ for some $N>n$ and $\gamma > 0$ to be determined later in such a way that the contribution of the exterior datum through the $p$-phase becomes negligible, while its contribution through the $q$-phase leads to a concentration of $u$ near the origin, so that
\begin{align}
\label{eq:ex-fails}
    \sup_{B_{1/2}}u\asymp1
    \qquad\text{and}\qquad
    \inf_{B_{1/2}}u\to0
    \quad\text{as }\varepsilon\to0.
\end{align}

\medskip

\begin{center}
\begin{tikzpicture}[scale=1, >=stealth]

    % Solution domain
    \draw (0,0) circle (1.65);

    % Regions coupled through the q-phase
    \draw[dashed, thick] (0,0) circle (0.72);
    \draw[dashed, thick] (5.8,0) circle (0.72);

    % Support of the exterior datum
    \fill (5.8,0) circle (0.24);

    % Center of the solution domain
    \fill (0,0) circle (1.5pt);

    % Ball labels
    \node at (-1.75,1.45) {$B_1(0)$};
    \node at (0,-1.05) {$B_\varepsilon(0)$};
    \node at (5.8,-1.05) {$B_\varepsilon(z_0)$};

    % Exterior datum
    \node[anchor=west,align=left] (datum)
        at (6.8,1.15)
        {$E_\varepsilon(z_0)$\\
         $u=\varepsilon^{-\gamma}$};

    \draw[->,thin] (datum.west) -- (5.97,0.17);

\end{tikzpicture}
\end{center}
\medskip

To achieve this, we rewrite the PDE for $u$ as a Dirichlet problem for the fractional Laplacian
\begin{equation*}
\left\{
\begin{aligned}
    (-\Delta)^s u &= f
        &&\text{in } B_1,\\
    u &= \varepsilon^{-\gamma}\ind_{E_\varepsilon(z_0)}
        &&\text{on } B_1^c.
\end{aligned}
\right.
\end{equation*}
with a source term $f$ that has the following representation, as by the maximum principle $0 \le u \le \varepsilon^{-\gamma}$,
\begin{align*}
f(x) = \int_{E_\varepsilon} a_\varepsilon(x,y) \frac{|\varepsilon^{-\gamma} - u(x)|^{q-1}}{|x-y|^{n+tq}} \, d y-\int_{B_\varepsilon(z_0) \setminus E_\varepsilon} a_\varepsilon(x,y) \frac{|u(x)|^{q-1}}{|x-y|^{n+tq}} \,d y.
\end{align*}

The key idea is that this linear problem admits a representation formula of $u$ in terms of the Green function $G$ and the Poisson kernel $P$ in $B_1$, which we will exploit, namely
$$
u(x)=\int_{B_\varepsilon}G(x,y)f(y)\,dy+h_\varepsilon(x), \qquad \text{ where } \qquad h_\varepsilon(x)=\int_{B_1^c}\varepsilon^{-\gamma}P(x,y)\ind_{E_\varepsilon(z_0)}(y)\,dy.
$$
By Poisson kernel estimates, one can check immediately that
for $x\in B_{3/4}$,
 $$
 h_\varepsilon(x)\asymp \varepsilon^{N-\gamma}.
$$
Our goal is now to estimate $u(0)$ and $u(e_1/32)$ by employing Green function estimates, as well as estimates on $f$. First, by the choice of $a$ it is easy to see that $f$ is supported only in $B_\varepsilon$ and that
\begin{align*}
f \lesssim \varepsilon^{N+\alpha - \gamma(q-1)} \ind_{B_\varepsilon}.
\end{align*}

By Green function estimates, and upon choosing $\gamma=\frac{N+\alpha+2s}{q-1}$ and $N>\frac{2s+\alpha}{q-2}$, this implies for $x \in B_{3/4}$,
\begin{align*}
u(x) \lesssim \varepsilon^{2s+N+\alpha-\gamma(q-1)} + \varepsilon^{N-\gamma} \lesssim 1.
\end{align*}
In particular, since $1 \ll \varepsilon^{-\gamma}$ we can show that $f \ge 0$ and also deduce a lower bound in $B_{\varepsilon/2}$
\begin{align*}
f(x) \gtrsim \varepsilon^{N+\alpha- \gamma(q-1)} - \varepsilon^{n+\alpha} \asymp \varepsilon^{-2s} - \varepsilon^{n+\alpha} \asymp \varepsilon^{-2s}.
\end{align*}
Altogether, we can now compute
\begin{align*}
u(0)&=\int_{B_\varepsilon}G(0,y)f(y)\,dy+h_\varepsilon(0)\asymp 1+\varepsilon^{N-\gamma}\asymp 1,\\
u\left(e_1/32\right)&=\int_{B_\varepsilon}G\left(e_1/32,y\right)f(y)\,dy+h_\varepsilon\left(e_1/32\right)
\asymp\varepsilon^{n-2s}+\varepsilon^{N-\gamma}\ll1.
\end{align*}

This implies \eqref{eq:ex-fails}, as desired. It is worth emphasizing that $a_\varepsilon$ vanishes identically on $B_1\times B_1$ for every $\varepsilon>0$. Thus, the failure of the Harnack inequality is entirely due to the long-range interactions in the $q$-phase.

The underlying idea of the proof remains the same in case $q > p \not=2$. However, the role of the representation formula for $u$ is taken by suitable nonlinear potential estimates for $(-\Delta_p)^s$.

\subsection{Outline}
The paper is organized as follows. In Section \ref{sec:algebra-euler} we collect some notation, definitions, and auxiliary lemmas. We construct the counterexample proving \autoref{thmf-intro} in Section \ref{sec4}. Section \ref{wolff} is devoted to proving the supremum estimate, and then Harnack inequalities with Wolff potential are established in Section \ref{sec7}. Finally, we show a  lower bound and deduce \autoref{thm:gen-Harnack} in Section \ref{sec8}. In Section \ref{sec:Harnack-nsp} we prove \autoref{thm:nsp-Harnack}.

\section{Preliminaries}
\label{sec:algebra-euler}

In this section, we give some necessary definitions and notation as well as auxiliary results to be used later. Unless explicitly stated otherwise, \(C\ge1\) denotes a constant that may change from line to line. Dependencies on parameters are indicated in parentheses; for example, \(C(p,q,n)\) means that \(C\) depends only on \(p,q,n\). No such constant depends on the radii, levels, or iteration indices under consideration. Moreover, for positive numbers $A$ and $B$, $A\lesssim B$ means $A\le CB$, and $A\asymp B$ denotes $cB\le A\le CB$. Here $c,C$ are positive absolute constants.

Throughout the paper, we write \(u_+:=\max\{u,0\}\), \(u_-:=\max\{-u,0\}\) and
\[
    J_{p-1}(\tau)=|\tau|^{p-2}\tau, \ \ J_{q-1}(\tau)=|\tau|^{q-2}\tau \quad\text{for } \tau\ge0.
\]
To facilitate the arguments below, we restate our standing hypotheses here. The basic conditions that \eqref{eq:exponents}, \eqref{eq:kernel-bounds} and $0\le a(x,y)=a(y,x)$ a.e. in $\R^n\times\R^n$ are always true. Moreover, we impose the regular conditions on $a(\cdot)$
\begin{equation}\label{eq:a-regular}
\begin{cases}
|a(x_1,y_1)-a(x_2,y_2)|\le [a]_\alpha(|x_1-x_2|+|y_1-y_2|)^\alpha, \quad &\text{if } s\le t,  \\[2mm]% \quad\text{in }
|a(x,y)|\le \|a\|_{L^\infty}, \quad &\text{if } s>t
\end{cases}
\end{equation}
with \(\alpha\in(0,1]\) and \(x,x_1,x_2,y,y_1,y_2\in\R^n\), and the balance condition on exponents
\begin{align}\label{pq}
\begin{cases}
\alpha<tq \leq sp+\alpha,  \quad &\text{for  } s\le t,\\[2mm]
tq\le sp,        \quad&\text{for  } s>t.
\end{cases}
\end{align}
Hereafter, we refer to
\begin{equation*}
\begin{cases}
n,p,q,s,t,\Lambda,\alpha,[a]_\alpha,  &\text{if } s\le t,\\[2mm]
 n,p,q,s,t,\Lambda,\|a\|_{L^\infty},  &\text{if } s> t
 \end{cases}
 \end{equation*}
 as \emph{structural data} of \eqref{Eu}.

For \(s\in(0,1)\) and \(p\ge1\), the fractional Sobolev space \(W^{s,p}(\Omega)\) is defined by
\[
W^{s,p}(\Omega):=\left\{u\in L^p(\Omega)\Bigg|[u]_{W^{s,p}(\Omega)}:=\left(\int_\Omega\int_\Omega\frac{|u(x)-u(y)|^p}{|x-y|^{n+sp}}\,dx\,dy\right)^\frac{1}{p}<\infty\right\},
\]
and is equipped with the norm
\[
\|u\|_{W^{s,p}(\Omega)}=\|u\|_{L^p(\Omega)}+[u]_{W^{s,p}(\Omega)}.
\]
Let
\[
\mathcal{E}(u;\Omega):=\iint_{\mathcal{C}_\Omega}\left(\frac{|u(x)-u(y)|^p}{|x-y|^{n+sp}}+a(x,y)\frac{|u(x)-u(y)|^q}{|x-y|^{n+tq}}\right)\,dx\,dy,
\]
and define a function space related to weak solutions of \eqref{main} as
\[
\mathcal{A}(\Omega):=\left\{u:\mathbb{R}^n\rightarrow\mathbb{R} \,\Big|\, u|_\Omega\in L^p(\Omega) \ \text{and } \mathcal{E}(u;\Omega)<\infty\right\}.
\]
By definition, \(\mathcal{A}(\Omega)\subset W^{s,p}(\Omega)\). Moreover, the fractional Sobolev embedding theorem gives \(\mathcal{A}(\Omega)\subset L^q(\Omega)\), provided \(p\le q\le np/(n-sp)\) if \(sp<n\), or \(p\le q<\infty\) if \(sp\ge n\).

We say that \(u \in \mathcal{A}(\Omega)\) is a weak solution to \eqref{main} if
\begin{equation}\label{def}
\begin{split}
\iint_{\mathcal{C}_\Omega} \Big[ & |u(x) - u(y)|^{p-2}(u(x) - u(y))(\varphi(x) - \varphi(y))K_{sp}(x,y) \\
& + a(x,y)|u(x) - u(y)|^{q-2}(u(x) - u(y))(\varphi(x) - \varphi(y))K_{tq}(x,y) \Big] \,dxdy = 0
\end{split}
\end{equation}
for any \(\varphi \in \mathcal{A}(\Omega)\) with \(\varphi = 0\) a.e. in \(\mathbb{R}^n \setminus \Omega\). In addition, \(u \in \mathcal{A}(\Omega)\) is a weak subsolution (resp. supersolution) when \eqref{def} with ``\(=\)'' replaced by ``\(\le\) (resp. \(\ge\))'' holds for each \(\varphi \in \mathcal{A}(\Omega)\) satisfying \(\varphi \ge 0\) a.e. in \(\mathbb{R}^n\) and \(\varphi = 0\) a.e. in \(\mathbb{R}^n \setminus \Omega\). The existence of weak solutions to \eqref{main} was discussed in \cite[Section 3]{BOS22}.

We recall the improved Caccioppoli inequality from~\cite[Lemma~3.2]{FKZ26}, which holds for weak solutions to \eqref{main} as well.

\begin{lemma}%\in\mathcal{A}(\Omega)\cap L^{p-1}_{sp}(\R^n)\cap L^{q-1}_{a,tq}(\Omega,\R^n)
\label{cac}
Let \(B_R=B_R(x_0)\) with \(R\le1\), and suppose that \(u\) is a weak solution of~\eqref{main}. If \(sp\le n\), assume in addition that \(u\) is bounded in \(B_R\). Then, for \(w_\pm(x):=(u-k)_\pm(x)\) with \(|k|\le\|u\|_{L^\infty(B_R)}\), we have
\begin{align*}
&\int_{B_\rho}\int_{B_\rho} \left(\frac{|w_\pm(x)-w_\pm(y)|^p}{|x-y|^{n+sp}}+a^-_{x_0,R}\frac{|w_\pm(x)-w_\pm(y)|^q}{|x-y|^{n+tq}}\right)\, dx\,dy\\
&\qquad+\int_{B_\rho}w_\pm(x)\left(\int_{\mathbb{R}^n}\frac{w_\mp^{p-1}(y)}{|x-y|^{n+sp}}+a(x,y)\frac{w_\mp^{q-1}(y)}{|x-y|^{n+tq}}\,dy\right)\,dx\\
&\le C\left(\frac{r}{r-\rho}\right)^{n+q}\Bigg[\int_{B_r} \left(\frac{w_\pm^p}{r^{sp}}+a^-_{x_0,R}\frac{w_\pm^q}{r^{tq}}\right)\,dx\\
&\qquad+\int_{B_r}w_\pm(y)\left(\int_{\mathbb{R}^n\setminus B_\rho}\frac{w^{p-1}_\pm(x)}{|x-x_0|^{n+sp}}+a(x,y)\frac{w^{q-1}_\pm(x)}{|x-x_0|^{n+tq}}\,dx\right)\,dy\Bigg]
\end{align*}
for \(R/2\le\rho<r\le R\), provided that \eqref{eq:a-regular} and
\begin{equation}
\label{exp}
\begin{cases}
tq\le sp+\alpha,  \quad &\text{for } sp\le n,\\[2mm]
tq\le n+\alpha+\left(s-\frac{n}{p}\right)q,  \quad &\text{for } sp>n
\end{cases}
\end{equation}
hold. Here \(C\ge1\) depends on \emph{structural data} and \(\|u\|_{L^\infty(B_R)}\).
If $u$ is a subsolution, then only the estimate for $w_+$ holds true. If $u$ is a supersolution, then only the estimate for $w_-$ holds true.
%for $sp\le n$, or \([u]_{W^{s,p}(B_R)}\) for $sp>n$.
\end{lemma}

Finally, we recall the following standard lemma from \cite{Giu03}.

\begin{lemma}\label{lem:hole-filling}
Let \(R>0\), and let \(\phi\) be nonnegative and bounded on \([R/2,R]\). Suppose that, for \(R/2\le\rho<r\le R\),
\[
    \phi(\rho) \le \frac12\phi(r) +A\left(\frac{R}{r-\rho}\right)^\nu+B
\]
with \(A,B\ge0\) and \(\nu>0\).  Then
\[
    \phi(R/2)\le C_\nu(A+B).
\]
\end{lemma}

\section{Counterexamples for elliptic Harnack inequality}
\label{sec4}

In this section, we are going to prove \autoref{thmf-intro} by constructing a counterexample to the classical elliptic Harnack inequality (i.e., $\sup u\le C \inf u$) for nonlocal double phase problems.  This feature distinguishes the nonlocal double phase problem from nonlocal problems with autonomous growth such as the nonlocal $p$-Laplace equations and more generally from the $G$-Laplacian. Below, we also discuss different choices of tail terms for our counterexample. % In other words, Harnack estimates for such equations must involve the nonlocal tail term with the positive part of solutions in Theorem \ref{thmharnack}, where we note $|u|=u_++u_-$. In the sequel, for positive numbers $A$ and $B$, $A\lesssim B$ means $A\le CB$, and $A\asymp B$ denotes $cB\le A\le CB$. Here $c,C$ are positive absolute constants.

Define the fractional double phase operator
\begin{align}\label{L}
\mathcal{\overline{L}}u(x)={}&(-\Delta_p)^s u(x)+\mathcal{L}_qu(x)  \notag\\
:={}& \int_{\R^n}\frac{|u(x)-u(y)|^{p-2}(u(x)-u(y))}{|x-y|^{n+sp}}  \notag\\ &\qquad+a(x,y)\frac{|u(x)-u(y)|^{q-2}(u(x)-u(y))}{|x-y|^{n+tq}}\,dy.
\end{align}
The following maximum principle for nonlocal double phase equations will be used in the proof of \autoref{thmf-intro}.

\begin{lemma}[Maximum principle]
\label{lem4.1}
Let $1<p\le q<\infty$, $0<s,t<1$ and $0\le a(x,y)=a(y,x)$ for a.e. $(x,y)\in\R^n\times\R^n$. Let $\Omega\subset\mathbb{R}^n$ be a domain and let \(g\in L^\infty(\Omega^c)\). Let $u\in \mathcal{A}(\Omega)$ be a weak solution to the Dirichlet problem
\begin{equation}\label{4.1}
\begin{cases}
\mathcal{\overline{L}}u(x)=0,&\text{in }\Omega,\\[2mm]
u(x)=g(x),&\text{on }\Omega^c.
\end{cases}
\end{equation}
Then it holds
$$
\inf_{\Omega^c}g\le u(x)\le\sup_{\Omega^c}g \quad\text{in } \ \Omega.
$$
\end{lemma}

\begin{proof}
To prove the upper bound, we take an admissible test function as
$$
v(x):=\left(u(x)-\sup_{\Omega^c}g\right)_+
$$
with $v=0$ a.e. on $\Omega^c$, and get
\begin{align*}
0&=\iint_{\calC_{\Omega}}\bigg[\frac{J_{p-1}(u(x)-u(y))}{|x-y|^{n+sp}}+a(x,y)\frac{J_{q-1}(u(x)-u(y))}{|x-y|^{n+tq}}\bigg](v(x)-v(y))
\,dxdy\\
&\ge\iint_{\calC_{\Omega}}\bigg(\frac{|v(x)-v(y)|^p}{|x-y|^{n+sp}}+a(x,y)\frac{|v(x)-v(y)^q}{|x-y|^{n+tq}}\bigg)\,dxdy\ge0.
\end{align*}
Here we have employed the fact that the truncation $T_+(r):=(r-\sup g)_+$ is nondecreasing and \(1\)-Lipschitz so that
\[
|r-s|^2\ge(r-s)\bigl(T(r)-T(s)\bigr)\ge0.
\]
By $a(x,y)\ge0$, we have
\[
\iint_{\calC_{\Omega}}\frac{|v(x)-v(y)|^p}{|x-y|^{n+sp}}\,dx\,dy=0.
\]
As \(v=0\) a.e. in \(\Omega^c\), it follows that $v=0$ a.e. in $\Omega$, which means $u\le \sup_{\Omega^c}g$ a.e. in $\Omega$.

For the lower bound, the proof is similar since we just take
$$
w(x)=\left(u(x)-\inf_{\Omega^c}g\right)_-
$$
as an admissible test function, and use properties of the truncation $T_-(r):=(r-\inf g)_-$. Hence we complete this proof.
\end{proof}

\subsection{Construction of the counterexample}

We are now ready to construct the counterexample to prove \autoref{thmf-intro}.
%Let $\Omega:=B_1(0)$, $0<\varepsilon<\frac{1}{16}$ and $z_0\in \R^n$ with $|z_0|=3$. Let the domain $E_\varepsilon(z_0):=B_{\varepsilon^{N/n}}(z_0)$ with any number $N>n$. Take a characteristic function
%$$
%\overline{a}(x,y)=\varepsilon^\alpha\ind_{\left(B_{3\varepsilon/4}\times B_{3\varepsilon/4}(z_0)\right)\cup\left(B_{3\varepsilon/4}(z_0)\times B_{3\varepsilon/4}\right)}(x,y).
%$$
%Let the coefficient $a(\cdot)$ in \eqref{L} be obtained by mollification
%$$
%a(x,y)=(\overline{a}*\eta_\frac{\varepsilon}{4})(x,y),
%$$
%where the symbol $*$ stands for convolution and $\eta_\frac{\varepsilon}{4}$ is a standard mollifier with $\supp {\eta_\frac{\varepsilon}{4}}\subset B_\frac{\varepsilon}{4}\times B_\frac{\varepsilon}{4}$. Thus we check that the support of $a$ is contained in $B_\varepsilon\times B_\varepsilon(z_0)\cup B_\varepsilon(z_0)\times B_\varepsilon$, and that the H\"older seminorm $[a]_{C^{0,\alpha}}\asymp1$.

We mainly follow the ideas presented in Subsection \ref{sec:counterexample-intro} for the special case $p=2$. Here, we need to make use of fractional Wolff potential estimates for nonlocal $p$-Laplacian equations in \cite{KMS15,KLL25}, which replace the Green function representation formula used for $p=2$.

\begin{proof}[Proof of \autoref{thmf-intro}]

We fix $1 < p < q < \infty$. We will prove the result simultaneously in case $sp < n$ and $sp=n$. For convenience, we introduce the notation
\[
\ell_\varepsilon:= \begin{cases}
1 & \text{if }sp<n,\\
|\log\varepsilon| & \text{if }sp=n.
\end{cases}
\]

\noindent \textbf{Step 1.} Construction of a globally nonnegative solution $u$.

\smallskip

Fix $z_0\in\mathbb R^n$ with $|z_0|=3$. For $N>n$ and $\varepsilon>0$ sufficiently small, let
\[
E_\varepsilon(z_0):=B_{\varepsilon^{N/n}}(z_0)
\subset B_{\varepsilon/2}(z_0),
\]
where $N$ will be specified later. Let $\eta\in C_c^\infty(B_1)$ be such that
$0\le\eta\le1$ and $\eta\equiv1$ in $B_{1/2}$.
We define
\[
a_\varepsilon(x):=\eta\left(\frac{x}{\varepsilon}\right),
\qquad
b_\varepsilon(x):=\eta\left(\frac{x-z_0}{\varepsilon}\right),
\]
and construct the coefficient $a$ by setting
\[
a(x,y):=\varepsilon^\alpha
\big(a_\varepsilon(x)b_\varepsilon(y)
+a_\varepsilon(y)b_\varepsilon(x)\big).
\]
Clearly, $a$ is smooth, nonnegative and symmetric, and
\[
\mathrm{supp}\,a
\subset
\big(B_\varepsilon\times B_\varepsilon(z_0)\big)
\cup
\big(B_\varepsilon(z_0)\times B_\varepsilon\big).
\]
Moreover, by construction we have $\|a\|_{C^{\alpha}(\mathbb R^{2n})}\lesssim1$.

 Let $u$ be a solution to the Dirichlet problem
\begin{equation}\label{5-2-1}
\begin{cases}
\mathcal{\overline{L}}u=0, & \text{in } B_1,\\[2mm]
u=g_\varepsilon\ind_{E_\varepsilon(z_0)}(x)=:f_\varepsilon(x),
& \text{on } B_1^c,
\end{cases}
\end{equation}
where the operator $\mathcal{\overline{L}}$ comes from \eqref{L} and $g_\varepsilon>0$ will be specified later. By the maximum principle (Lemma \ref{lem4.1}),
\begin{equation}\label{5-2-2}
0\le u\le g_\varepsilon  \quad\text{in } \mathbb{R}^n.
\end{equation}

\smallskip

\noindent\textbf{Step 2.} In order to apply the known Wolff potential estimate cleanly, we consider a $p$-Laplacian Dirichlet problem with zero boundary data, which will serve as a bridge. Roughly speaking, in \eqref{5-2-1} we regard the $q$-growth term and integrals over the exterior region as a source term of an equation for the fractional $p$-Laplacian. %The solution to such a Dirichlet problem will serve as a bridge to exploit potential estimates.

\smallskip

Next, introduce a function $v$ such that $v=u$ in $B_1$ and $v=0$ on $B^c_1$. Then, we can check that $v$ is a weak solution of
\begin{equation}\label{5-2-3}
\begin{cases}
(-\Delta_p)^sv(x)=P(x,u)+Q(x,u), & \text{in } B_1,\\[2mm]
v=0, & \text{on } B_1^c,
\end{cases}
\end{equation}
where
$$
P(x,u)=\int_{B^c_1}\frac{J_{p-1}(u(x))-J_{p-1}(u(x)-f_\varepsilon(y))}{|x-y|^{n+sp}}\,dy
$$
and
$$
Q(x,u)=\int_{B_\varepsilon(z_0)}a(x,y)\frac{J_{q-1}(f_\varepsilon(y)-u(x))}{|x-y|^{n+tq}}\,dy.
$$
In fact, for $x\in B_1$, due to our construction,
\begin{align*}
&\quad(-\Delta_p)^su(x)\\
&=\int_{B_1}\frac{J_{p-1}(u(x)-u(y))}{|x-y|^{n+sp}}\,dy+\int_{B^c_1}\frac{J_{p-1}(u(x)-u(y))}{|x-y|^{n+sp}}\,dy\\
&=\int_{B_1}\frac{J_{p-1}(v(x)-v(y))}{|x-y|^{n+sp}}\,dy+\int_{B^c_1}\frac{J_{p-1}(u(x)-f_\varepsilon(y))}{|x-y|^{n+sp}}\,dy\\
&=\int_{\mathbb{R}^n}\frac{J_{p-1}(v(x)-v(y))}{|x-y|^{n+sp}}\,dy-\left(\int_{B^c_1}\frac{J_{p-1}(v(x))}{|x-y|^{n+sp}}\,dy-
\int_{B^c_1}\frac{J_{p-1}(u(x)-f_\varepsilon(y))}{|x-y|^{n+sp}}\,dy\right)\\
&=(-\Delta_p)^sv(x)-P(x,u)
\end{align*}
and moreover by the property of $a$,
\begin{align*}
\mathcal{L}_qu(x)
&=\int_{B_\varepsilon(z_0)}a(x,y)\frac{J_{q-1}(u(x)-u(y))}{|x-y|^{n+tq}}\,dy   \\
&=\int_{B_\varepsilon(z_0)}a(x,y)\frac{J_{q-1}(u(x)-f_\varepsilon(y))}{|x-y|^{n+tq}}\,dy    \\
&=-\int_{B_\varepsilon(z_0)}a(x,y)\frac{J_{q-1}(f_\varepsilon(y)-u(x))}{|x-y|^{n+tq}}\,dy.
\end{align*}
That is,
$$
\mathcal{L}u(x)=(-\Delta_p)^sv(x)-P(x,u)-Q(x,u) \quad\text{for } x\in B_1,
$$
where we find $P(x,u)\ge0$ by the monotonicity of $J_{p-1}(\tau)=|\tau|^{p-2}\tau$.

Now, let us examine the terms $P(x,u)$ and $Q(x,u)$. For $x\in B_1$, by virtue of \eqref{5-2-2} we get
\begin{align}\label{5-2-4}
P(x,u)&=\int_{E_\varepsilon(z_0)}\frac{u(x)^{p-1}+(g_\varepsilon-u(x))^{p-1}}{|x-y|^{n+sp}}\,dy  \notag \\
&\asymp g_\varepsilon^{p-1}\int_{E_\varepsilon(z_0)}|x-y|^{-n-sp}\,dy \asymp \varepsilon^Ng_\varepsilon^{p-1}.
\end{align}
We split $Q(x,u)$ into
\begin{align*}
Q(x,u)&=\left(\int_{E_\varepsilon(z_0)}+\int_{B_\varepsilon(z_0)\setminus E_\varepsilon(z_0)}\right)a(x,y)\frac{J_{q-1}(f_\varepsilon(y)-u(x))}{|x-y|^{n+tq}}\,dy   \\
&=\int_{E_\varepsilon(z_0)}a(x,y)\frac{J_{q-1}(g_\varepsilon-u(x))}{|x-y|^{n+tq}}\,dy+\int_{B_\varepsilon(z_0)\setminus E_\varepsilon(z_0)}a(x,y)\frac{-u(x)^{q-1}}{|x-y|^{n+tq}}\,dy  \\
&=:Q_1+Q_2.
\end{align*}
For $x\in B_1$, via the properties of $a$ and $u$,
$$
Q_2\le 0\le Q_1\lesssim \varepsilon^{N+\alpha}g_\varepsilon^{q-1}\ind_{B_\varepsilon} \ \ \ \ \text{and}\ \ \ \ \ Q_1\gtrsim \varepsilon^{N+\alpha}(g_\varepsilon-u(x))^{q-1}\ind_{B_{\varepsilon/2}}.
$$
and thus
\begin{align}\label{5-2-5}
 Q(x,u)\lesssim \varepsilon^{N+\alpha}g_\varepsilon^{q-1}\ind_{B_\varepsilon}.
\end{align}
Moreover,  %and for $x\in B_{\varepsilon/2}$
\begin{equation*}
Q_2\asymp-\varepsilon^\alpha u(x)^{q-1}|B_\varepsilon(z_0)\setminus E_\varepsilon(z_0)|\asymp-\varepsilon^{n+\alpha} u(x)^{q-1}  \quad \text{for } x\in B_{\varepsilon/2}
\end{equation*}
and so
\begin{align}\label{5-2-6}
 Q(x,u)\gtrsim \left[\varepsilon^{N+\alpha}(g_\varepsilon-u(x))^{q-1}-\varepsilon^{n+\alpha}u(x)^{q-1}\right]\ind_{B_{\varepsilon/2}} \quad \text{for } x\in B_{\varepsilon/2}.
\end{align}

\smallskip

\noindent\textbf{Step 3.} Introduce an upper comparison solution $w$ related to the solution $u$. And we deduce the upper bound on $w$ via potential estimates, which in turn yields that of $u$.

\smallskip

Merging \eqref{5-2-4}, \eqref{5-2-5} with \eqref{5-2-3} yields that
\begin{equation*}
\begin{cases}
(-\Delta_p)^sv(x)\le C\left(\varepsilon^Ng_\varepsilon^{p-1}+\varepsilon^{N+\alpha}g_\varepsilon^{q-1}\ind_{B_\varepsilon}\right), & \text{in } B_1,\\[2mm]
v=0, & \text{on } B_1^c
\end{cases}
\end{equation*}
in the weak sense. We proceed with considering the weak solution $w$ to
\begin{equation}\label{5-2-7}
\begin{cases}
(-\Delta_p)^sw(x)= C\left(\varepsilon^Ng_\varepsilon^{p-1}+\varepsilon^{N+\alpha}g_\varepsilon^{q-1}\ind_{B_\varepsilon}\right), & \text{in } B_1,\\[2mm]
w=0, & \text{on } B_1^c.
\end{cases}
\end{equation}
It follows from the comparison principle that $0\le v\le w$ in $\mathbb{R}^n$. For brevity, set
$$
\delta_\varepsilon=\varepsilon^Ng_\varepsilon^{p-1}, \quad \lambda_\varepsilon=\varepsilon^{N+\alpha}g_\varepsilon^{q-1} \quad\text{and}\quad  \mu_\varepsilon=C(\delta_\varepsilon+\lambda_\varepsilon\ind_{B_\varepsilon}).
$$

Next, we claim that
\begin{equation}\label{5-2-8}
\Vert w \Vert_{L^{p-1}(B_1)} \le C\sigma_\varepsilon^{\frac1{p-1}},
\end{equation}
where we set
\[
\sigma_\varepsilon:= \delta_\varepsilon+\lambda_\varepsilon\varepsilon^n.
\]
To prove this, we test the equation \eqref{5-2-7} with $T_k(w):=\min\{w,k\}$ for $k>0$, which yields
\begin{align*}
[T_k(w)]_{W^{s,p}(\mathbb R^n)}^p
&\le C\int_{B_1}
(\delta_\varepsilon+
\lambda_\varepsilon\ind_{B_\varepsilon})
T_k(w)\,dx \le Ck\sigma_\varepsilon.
\end{align*}
Since $sp\le n$, we can choose some fixed $m>p$ such that $W_0^{s,p}(B_1)\hookrightarrow L^m(B_1)$. Thus, by the Sobolev embedding, we obtain
\begin{align*}
k^p|\{w\ge k\}|^{p/m}
\le \|T_k(w)\|_{L^m(B_1)}^p
\le Ck\sigma_\varepsilon.
\end{align*}
Setting $M_\varepsilon:=\sigma_\varepsilon^{\frac1{p-1}}$, we obtain
\[
|\{w\ge k\}| \le C\min\left\{ 1,\left(\frac{M_\varepsilon}{k}\right)^{\frac{m(p-1)}p} \right\}.
\]
Hence, by the layer-cake representation, and taking $\frac{m(p-1)}p>p-1$
\begin{align*}
\int_{B_1}w^{p-1}\,dx &=(p-1)\int_0^\infty k^{p-2}|\{w\ge k\}|\,dk\\
&\le C\int_0^{M_\varepsilon}k^{p-2}\,dk +CM_\varepsilon^{\frac{m(p-1)}p} \int_{M_\varepsilon}^\infty
k^{p-2-\frac{m(p-1)}p}\,dk\\
&\le CM_\varepsilon^{p-1} =C\sigma_\varepsilon.
\end{align*}
This proves \eqref{5-2-8}.

For the nonnegative measure $\mu$, recall the fractional Wolff potential,
$$
\mathbf W_{s,p}^{\mu}(x,r):=\int_0^r\left(\frac{\mu(B_\rho(x))} {\rho^{n-sp}}\right)^{\frac1{p-1}}\frac{\,d\rho}{\rho}.
$$
We are going to apply the potential estimate in \cite{KMS15,KLL25} for the Dirichlet problem \eqref{5-2-7}. So we begin with some preparations. Direct computations give
$$
\mathbf W_{s,p}^{\delta_\varepsilon\,dx}(x,1/2)=\int_0^\frac{1}{2}\left(\frac{\delta_\varepsilon|B_\rho(x)|}{\rho^{n-sp}}\right)
^{\frac1{p-1}}\frac{\,d\rho}{\rho}\asymp\delta_\varepsilon^{\frac1{p-1}}
$$
and
\begin{align*}
\mathbf W_{s,p}^{\lambda_\varepsilon\ind_{B_\varepsilon}\,dx}(x,1/2)&=\int_0^\frac{1}{2}\left(\frac{\lambda_\varepsilon|B_\rho(x)\cap B_\varepsilon|}{\rho^{n-sp}}\right)^{\frac1{p-1}}\frac{\,d\rho}{\rho}\\
%&\lesssim \lambda_\varepsilon^\frac1{p-1}\int_0^\frac{1}{2}\left(\frac{\min\{\rho^n,\varepsilon^n\}}{\rho^{n-sp}}\right)^
%{\frac1{p-1}}\frac{\,d\rho}{\rho}\\
&\lesssim\lambda_\varepsilon^\frac1{p-1}\left(\int_0^\varepsilon\left(\frac{\rho^n}{\rho^{n-sp}}\right)^{\frac1{p-1}}\frac{\,d\rho}{\rho}+
\int_\varepsilon^\frac{1}{2}\left(\frac{\varepsilon^n}{\rho^{n-sp}}\right)^{\frac1{p-1}}\frac{\,d\rho}{\rho}\right)   \\    &\asymp(\lambda_\varepsilon\varepsilon^{sp})^{\frac1{p-1}}\ell_\varepsilon,
\end{align*}
In particular, at the origin we have
\[
\mathbf W_{s,p}^{\lambda_\varepsilon \ind_{B_\varepsilon}\,dx}(0,1/2) \asymp (\lambda_\varepsilon\varepsilon^{sp})^{\frac1{p-1}} \ell_\varepsilon.
\]
Moreover, for $x$ staying a fixed positive distance from $B_\varepsilon$, we have
\begin{equation}\label{5-2-9}
\mathbf W_{s,p}^{\lambda_\varepsilon\ind_{B_\varepsilon}\,dx}(x,1/2)=\lambda_\varepsilon^\frac1{p-1}\left(\int_0^{\mathrm{dist}}+
\int_{\mathrm{dist}}^\frac{1}{2}\left(\frac{|B_\rho(x)\cap B_\varepsilon|}{\rho^{n-sp}}\right)^{\frac1{p-1}}\frac{\,d\rho}{\rho}\right)   \lesssim (\lambda_\varepsilon\varepsilon^n)^{\frac1{p-1}}  .
\end{equation}

Next, we examine the supremum of $u$ in $B_{1/2}$. To this end, we first evaluate $\|w\|_{L^\infty(B_{1/2})}$, and then by $0\le u=v\le w$ in $B_{1/2}$ achieve this aim. For any $x_0\in B_{1/2}$, applying the pointwise upper bound in \cite[Theorem 1.2]{KLL25},
$$
w(x_0)\lesssim\mathbf W_{s,p}^{\mu_\varepsilon}(x,1/2)+\inf_{B_{1/4}(x_0)}w+\mathrm{Tail}_p(w;x_0,1/4)
$$
with
$$
\mathrm{Tail}_p(w;x_0,r)=\left(r^{sp}\int_{B^c_r(x_0)}\frac{|w(x)|^{p-1}}{|x-x_0|^{n+sp}}\,dx\right)^\frac{1}{p-1}.
$$
Recalling $w=0$ in $B^c_1$, we see
$$
\inf_{B_{1/4}(x_0)}w+\mathrm{Tail}_p(w;x_0,1/4)\lesssim\left(\int_{B_1}w^{p-1}\,dx\right)^{\frac1{p-1}}.
$$
It follows from \eqref{5-2-8} that
\begin{equation}\label{5-2-10}
\inf_{B_{1/4}(x_0)}w+\mathrm{Tail}_p(w;x_0,1/4)\lesssim\sigma_\varepsilon^{\frac1{p-1}}.
\end{equation}
For the Wolff potential, owing to the definition of $\mu_\varepsilon$,
$$
\mathbf W_{s,p}^{\mu_\varepsilon}(x,1/2)\lesssim \mathbf W_{s,p}^{\delta_\varepsilon\,dx}(x,1/2)+\mathbf W_{s,p}^{\lambda_\varepsilon\ind_{B_\varepsilon}\,dx}(x,1/2)\lesssim \delta_\varepsilon^\frac{1}{p-1}+(\lambda_\varepsilon\varepsilon^{sp})^\frac{1}{p-1}\ell_\varepsilon.
$$
Consequently, we choose
\[
g_\varepsilon=\varepsilon^{-\gamma}
\ell_\varepsilon^{-\frac{p-1}{q-1}}
\quad\text{with}\quad
\gamma=\frac{N+\alpha+sp}{q-1}.
\]
Recalling the definitions of $\delta_\varepsilon$ and
$\lambda_\varepsilon$, we have
\[
\delta_\varepsilon
=\varepsilon^{N-\gamma(p-1)}
\ell_\varepsilon^{-\frac{(p-1)^2}{q-1}}
\quad\text{and}\quad
\lambda_\varepsilon
=\varepsilon^{-sp}\ell_\varepsilon^{-(p-1)}.
\]
Noting that
\[
N-\gamma(p-1)
=\frac{N(q-p)-(\alpha+sp)(p-1)}{q-1},
\]
we choose
\[
N>\max\left\{
n,\frac{(\alpha+sp)(p-1)+(n-sp)(q-1)}{q-p}
\right\},
\]
so that $N-\gamma(p-1)>n-sp$. In particular, we have
$\delta_\varepsilon \ll \lambda_\varepsilon\varepsilon^n$
and hence
\[
\sigma_\varepsilon=\delta_\varepsilon+\lambda_\varepsilon\varepsilon^n
\asymp\lambda_\varepsilon\varepsilon^n=\varepsilon^{n-sp}\ell_\varepsilon^{-(p-1)}.
\]
Combining the above estimates, we get
\begin{align*}
w(x_0) \lesssim
\delta_\varepsilon^{\frac1{p-1}}
+(\lambda_\varepsilon\varepsilon^{sp})^{\frac1{p-1}}
\ell_\varepsilon
+\sigma_\varepsilon^{\frac1{p-1}} \lesssim
1+\varepsilon^{\frac{n-sp}{p-1}}\ell_\varepsilon^{-1}
\lesssim1.
\end{align*}
Consequently,
\begin{equation}\label{5-2-11}
w(x_0)\lesssim1
\qquad\text{for any }x_0\in B_{1/2},
\end{equation}
and hence $\|u\|_{L^\infty(B_{1/2})}\lesssim1$.

Besides, invoking \eqref{5-2-9} and \eqref{5-2-10},
we obtain
\begin{align*}
u(e_1/32) \le w(e_1/32) \lesssim \delta_\varepsilon^{\frac1{p-1}}  + (\lambda_\varepsilon\varepsilon^n)^{\frac1{p-1}} +\sigma_\varepsilon^{\frac1{p-1}} \asymp
(\lambda_\varepsilon\varepsilon^n)^{\frac1{p-1}} =\varepsilon^{\frac{n-sp}{p-1}}\ell_\varepsilon^{-1} \ll 1.
\end{align*}

\smallskip

\noindent\textbf{Step 4.} We construct a lower comparison solution $w'$ associated with $u$ and infer the pointwise lower bound on $u$ by $w'$.

\smallskip

We now analyze the lower bound on the function $Q(x,u)$. Obviously, $Q(x,u)=0$ for $x\in B^c_\varepsilon$.
For sufficiently small $\varepsilon>0$, by \eqref{5-2-11}
we have $0\le u(x)\lesssim1<g_\varepsilon/4$ in $B_{1/2}$.
Recalling \eqref{5-2-6} and noting that
\[
\lambda_\varepsilon
=\varepsilon^{N+\alpha}g_\varepsilon^{q-1}
=\varepsilon^{-sp}\ell_\varepsilon^{-(p-1)}
\longrightarrow\infty
\quad\text{as }\varepsilon\to0,
\]
we obtain, for $x\in B_{\varepsilon/2}$,
\[
Q(x,u)\ge
c\varepsilon^{N+\alpha}g_\varepsilon^{q-1}
-C\varepsilon^{n+\alpha}
=c\lambda_\varepsilon-C\varepsilon^{n+\alpha}
\gtrsim\lambda_\varepsilon,
\]
provided $\varepsilon$ is sufficiently small.

Using the fact that $0\le u(x)\lesssim1<\frac{1}{4}g_\varepsilon$ in $B_\frac{1}{2}$ again, we could deduce $Q(x,u)\ge0$ for $x\in B_\varepsilon$. Indeed, for $x\in B_\varepsilon$, we write
$a(x,y)=\varepsilon^\alpha a_\varepsilon(x)b_\varepsilon(y)$,
where $a_\varepsilon,b_\varepsilon\in[0,1]$ are smooth
functions satisfying
$\mathrm{supp}\,a_\varepsilon\subset B_\varepsilon$
and
$\mathrm{supp}\,b_\varepsilon\subset B_\varepsilon(z_0)$.
Then, for $x\in B_\varepsilon$,
\begin{align*}
Q(x,u)&=\int_{E_\varepsilon(z_0)}a(x,y)\frac{J_{q-1}(g_\varepsilon-u(x))}{|x-y|^{n+tq}}\,dy+\int_{B_\varepsilon(z_0)\setminus E_\varepsilon(z_0)}a(x,y)\frac{-u(x)^{q-1}}{|x-y|^{n+tq}}\,dy  \\
&=\varepsilon^\alpha a_\varepsilon(x)\left(\int_{E_\varepsilon(z_0)}b_\varepsilon(y)\frac{(g_\varepsilon-u(x))^{q-1}}{|x-y|^{n+tq}}\,dy-
\int_{B_\varepsilon(z_0)\setminus E_\varepsilon(z_0)}b_\varepsilon(y)\frac{u(x)^{q-1}}{|x-y|^{n+tq}}\,dy\right) \\
&\ge\varepsilon^\alpha a_\varepsilon(x)
\left(
c(g_\varepsilon-u(x))^{q-1}\varepsilon^N
-Cu(x)^{q-1}\varepsilon^n
\right)\\
&\ge a_\varepsilon(x)
\left(c\lambda_\varepsilon-C\varepsilon^{n+\alpha}\right)
\ge0.
\end{align*}
That is,
\begin{equation}\label{5-2-12}
Q(x,u)\gtrsim\lambda_\varepsilon\ind_{B_{\varepsilon/2}}  \qquad\text{for any }x\in B_1.
\end{equation}
As a consequence, combining \eqref{5-2-4}, \eqref{5-2-12} with \eqref{5-2-3} derives
\[
\begin{cases}
(-\Delta_p)^sv\ge
c\left(\delta_\varepsilon+
\lambda_\varepsilon\ind_{B_{\varepsilon/2}}\right),
&\text{in }B_1,\\[2mm]
v=0,&\text{on }B_1^c,
\end{cases}
\]
in the weak sense.

Let $w'$ be a weak solution of
\begin{equation*}
\begin{cases}
(-\Delta_p)^sw'= c\left(\delta_\varepsilon+\lambda_\varepsilon\ind_{B_{\varepsilon/2}}\right)=:\nu_\varepsilon, & \text{in } B_1,\\[2mm]
w'=0, & \text{on } B_1^c,
\end{cases}
\end{equation*}
where $c$ is chosen sufficiently small. Via the comparison principle, $0\le w'\le v$ and so $w'\le u$ in $B_1$. Applying the pointwise lower bound in \cite[Theorem 1.3]{KLL25} and the nonnegativity of $w'$, we have
$$
\mathbf W_{s,p}^{\nu_\varepsilon}(x_0,r/8)\lesssim w'(x_0)+\mathrm{Tail}_p(w'_-;x_0,r/2)=w'(x_0)
$$
whenever $B_r(x_0)\subset B_1$. Taking $x_0=0$ and $r=\frac12$, by the monotonicity of measure and our previous computations of the Wolff potential, we get
\begin{align*}
w'(0) \gtrsim \mathbf W_{s,p}^{\nu_\varepsilon}(0,1/16) \gtrsim
\mathbf W_{s,p}^{\lambda_\varepsilon
\ind_{B_{\varepsilon/2}}\,dx}(0,1/16) \asymp
(\lambda_\varepsilon\varepsilon^{sp})^{\frac1{p-1}}
\ell_\varepsilon
=1.
\end{align*}
Then, by \eqref{5-2-11},
$$
1\lesssim w'(0)\le u(0)\le w(0)\lesssim1.
$$

Now take $x_0=\frac{e_1}{32}$ and $r=\frac{1}{2}$. Then we see
\begin{align*}
w'\left(\frac{e_1}{32}\right)
&\gtrsim
\mathbf W_{s,p}^{\nu_\varepsilon}
\left(\frac{e_1}{32},\frac1{16}\right)\gtrsim
\mathbf W_{s,p}^{\lambda_\varepsilon
\ind_{B_{\varepsilon/2}}\,dx}
\left(\frac{e_1}{32},\frac1{16}\right)\\
&\gtrsim
(\lambda_\varepsilon\varepsilon^n)^{\frac1{p-1}}
\int_{3/64}^{1/16}
\rho^{-\frac{n-sp}{p-1}}\frac{d\rho}{\rho}\\
&\asymp
(\lambda_\varepsilon\varepsilon^n)^{\frac1{p-1}},
\end{align*}
where we have used that $B_{\varepsilon/2}\subset B_\rho(e_1/32)$ for every $\rho\in[3/64,1/16]$, if $\varepsilon$ is sufficiently small.

Combining this estimate with the upper bound established in Step 3, we conclude that
\[
(\lambda_\varepsilon\varepsilon^n)^{\frac1{p-1}}
\lesssim w'\left(\frac{e_1}{32}\right)
\le u\left(\frac{e_1}{32}\right)
\le w\left(\frac{e_1}{32}\right)
\lesssim
(\lambda_\varepsilon\varepsilon^n)^{\frac1{p-1}}.
\]
In particular,
\[
u\left(\frac{e_1}{32}\right)
\asymp
\varepsilon^{\frac{n-sp}{p-1}}\ell_\varepsilon^{-1}.
\]
Consequently, setting $\xi=e_1/32$, we obtain
\begin{equation*}
\frac{u(0)}{u(\xi)}
\asymp
\varepsilon^{-\frac{n-sp}{p-1}}\ell_\varepsilon
\asymp
\varepsilon^{-\frac{n-sp}{p-1}}+|\log\varepsilon|
\longrightarrow\infty
\qquad\text{as }\varepsilon\to0.
\end{equation*}
This concludes the proof.
\end{proof}

\smallskip

\subsection{Discussion of tail terms}

We close this section with a discussion of the nonlocal tail term of the counterexample constructed above. For simplicity, we restrict ourselves to the case $sp < n$.

First, let us recall the notation: %compute for the solution $u$ from above:
\[
\mathfrak{f}_{1/2}(u;x)=\int_{B^c_{1/2}}\left(\frac{u(y)^{p-1}}{|y|^{n+sp}}+a(x,y)\frac{u(y)^{q-1}}{|y|^{n+sp}}\right)\,dy.
\]
Here we note $u\ge0$ in $\R^n$. For the $p$-growth term, in view of the properties of $u$, % and \eqref{5-2-8},
\begin{align*}
\int_{B^c_{1/2}}\frac{u(y)^{p-1}}{|y|^{n+sp}}\,dy=\int_{B_1\setminus B_{1/2}}\frac{u(y)^{p-1}}{|y|^{n+sp}}\,dy+\int_{B_1^c}\frac{f_\varepsilon(y)^{p-1}}{|y|^{n+sp}}\,dy\lesssim\varepsilon^N g_\varepsilon^{p-1},
\end{align*}
and then by the definition of $a(\cdot)$,
\[
\mathfrak{f}_{1/2}(u;x)\lesssim\varepsilon^N g_\varepsilon^{p-1}+\int_{E_\varepsilon(z_0)}g_\varepsilon^{q-1}\frac{a(x,y)}{|y|^{n+tq}}\,dy.
\]
Remembering $h_{z,r}(\tau)=\frac{\tau^{p-1}}{r^{sp}}+a^-_{z,r}\frac{\tau^{q-1}}{\tau^{tq}}$ and $\operatorname{supp}a\subset B_\varepsilon\times B_\varepsilon(z_0)\cup B_\varepsilon(z_0)\times B_\varepsilon$, for $z\in B_{3/4}$ and $r\in(0,\frac1{512}]$ we have
\[
a^-_{z,r}=0  \quad\text{and so}\quad  h_{z,r}^{-1}(\tau)=r^{\frac{sp}{p-1}}\tau^{\frac1{p-1}}.
\]
%For clarity, recall the definition of Wolff-potential tail
%\[
%\sup_{z\in B_{3/8}}\mathbf W^{\mathfrak{f}^+_{\frac14}(u)}(z,1/8)=\sup_{z\in B_{3/8}}\int_0^{\frac18}h_{z,r}^{-1}\left(\fint_{B_r(z)}\mathfrak{f}^+_{\frac14}(u;x)\,dx\right)\frac{dr}{r}
%\]

If we select $z=0$, then
\begin{align*}
\mathbf W^{\mathfrak{f}_{1/2}(u)}(0,1/512)
&=\int_0^{\frac1{512}}r^{\frac{sp}{p-1}-1}\left(\varepsilon^N g_\varepsilon^{p-1}+\fint_{B_r(z)}\int_{E_\varepsilon(z_0)}g_\varepsilon^{q-1}\frac{a(x,y)}{|y|^{n+tq}}\,dydx\right)^{\frac1{p-1}}\,dr\\
&\asymp\varepsilon^{\frac N{p-1}}g_\varepsilon+\int_0^\varepsilon\left(g_\varepsilon^{q-1}\varepsilon^{N+\alpha}\right)^{\frac1{p-1}}r^{\frac{sp}{p-1}-1}\,dr\\
&\asymp\varepsilon^{\frac N{p-1}}g_\varepsilon+\varepsilon^{\frac{N+\alpha+sp}{p-1}}g_\varepsilon^{\frac{q-1}{p-1}}  \asymp1
\end{align*}
by $g_\varepsilon=\varepsilon^{-\frac{N+\alpha+sp}{q-1}}$ and $N>\frac{(\alpha+sp)(p-1)}{q-p}$. That is,
\[
1\lesssim\sup_{z\in B_{3/4}}\mathbf W^{\mathfrak{f}_{1/2}(u)}(z,1/512).
\]
For the upper bound on the Wolff potential, noting $sp<n$, we may deduce for every $z\in B_{3/4}$,
\begin{align*}
\mathbf W^{f_{1/2}(u)}\Big(z,\frac1{512}\Big)
&\asymp\varepsilon^{\frac N{p-1}}g_\varepsilon
 +\left(\int_0^\varepsilon+\int_\varepsilon^{\frac1{512}}\right)
 \left(\fint_{B_r(z)}\int_{E_\varepsilon(z_0)}g_\varepsilon^{q-1}\frac{a(x,y)}{|y|^{n+tq}}\,dydx\right)^{\frac1{p-1}}
 \frac{dr}{r^{1-\frac{sp}{p-1}}}\\
 %&\lesssim\varepsilon^\frac{N}{p-1} g_\varepsilon+\int_0^\varepsilon r^{\frac{sp}{p-1}-1}\left(\varepsilon^{N+\alpha}g_\varepsilon^{q-1}\right)^{\frac1{p-1}}\,dr \\
%&\quad+\int_\varepsilon^{\frac18}r^{\frac{sp-n}{p-1}-1}\left(\int_{B_r(z)\cap B_\varepsilon(0)}\varepsilon^{N+\alpha}g_\varepsilon^{q-1}\,dx\right)^{\frac1{p-1}}dr\\
&\lesssim\varepsilon^{\frac N{p-1}}g_\varepsilon+\int_0^\varepsilon r^{\frac{sp}{p-1}-1}\left(\varepsilon^{N+\alpha}g_\varepsilon^{q-1}\right)^{\frac1{p-1}}\,dr
+\int_\varepsilon^{\frac1{512}}r^{\frac{sp-n}{p-1}-1}\left(\varepsilon^{n+N+\alpha}g_\varepsilon^{q-1}\right)^{\frac1{p-1}}\,dr\\
&\asymp\varepsilon^{\frac N{p-1}}g_\varepsilon
 +\varepsilon^{\frac{sp+N+\alpha}{p-1}}g_\varepsilon^{\frac{q-1}{p-1}}
 +\varepsilon^{\frac{sp-n}{p-1}}\varepsilon^{\frac{n+N+\alpha}{p-1}}g_\varepsilon^{\frac{q-1}{p-1}} \\
 &\asymp1,
\end{align*}
where
$$
\int_\varepsilon^{\frac1{512}}\left(\fint_{B_r(z)}\int_{E_\varepsilon(z_0)}\frac{g_\varepsilon^{q-1}a(x,y)}{|y|^{n+tq}}\,dydx\right)
^{\frac1{p-1}}\frac{dr}{r^{1-\frac{sp}{p-1}}}\lesssim \int_\varepsilon^{\frac1{512}}r^{\frac{sp-n}{p-1}-1}\left(\int_{B_r(z)\cap B_\varepsilon}\varepsilon^{N+\alpha}g_\varepsilon^{q-1}\,dx\right)^{\frac1{p-1}}dr.
 $$
As a result,
\[
\mathcal{\widetilde{T}}_{1/2,0}(u) = \sup_{z\in B_{3/4}}\mathbf W^{\mathfrak{f}_{1/2}(u)}(z,1/512)\asymp1 \asymp u(0).
\]
This shows that the two-sided Harnack estimate from \autoref{thm:gen-Harnack} holds true for the example constructed in \autoref{thmf-intro}.

%In the end, we could obtain two pieces of information from \eqref{5-2-13},\eqref{5-2-15} for the general case $1<p<q$: The first one is that the classical Harnack inequality does not hold for globally nonnegative solutions, which is markedly different from the nonlocal $p$-Laplacian and even the $G$-Laplacian; the second is that the nonlocal tail with positive part of solutions is necessary in the Harnack inequality for $n\ge sp$, and the Wolff-potential tail is optimal in Theorem \ref{thmharnack}.

\medskip

\begin{remark}
Recall from Remark \ref{1.9}  that if $\mathfrak{f}_{2R}(|u|) \in L^\gamma(B_{2R}(0))$ for some $\gamma> \frac{n}{sp}$, then we can estimate $\mathcal{T}_{R,0}(|u|)$ by an $L^\gamma$-tail of the following form
$$
\mathcal{T}_{1/2}^{\gamma}(|u|;0) :=\int_{B^c_{1/2}}\frac{u(y)^{p-1}}{|y|^{n+sp}}\,dy+\left(\fint_{B_{1}}\left(
\int_{B^c_{1/2}}a(x,y)\frac{u(y)^{q-1}}{|y|^{n+tq}}\,dy\right)^\gamma dx\right)^\frac{1}{\gamma}.
$$
In the sequel we compute this tail term for the counterexample constructed above. This investigation will show that a two-sided Harnack inequality cannot hold with the $L^\gamma$ tail for any $\gamma > \frac{n}{sp}$, thereby justifying the construction of $\mathcal{T}_{R,x_0}(u)$.

For the first integral, in view of the properties of $u$,% and \eqref{5-2-8},
\begin{align*}
\int_{B^c_{1/2}}\frac{u(y)^{p-1}}{|y|^{n+sp}}\,dy&=\int_{B_1\setminus B_{1/2}}\frac{u(y)^{p-1}}{|y|^{n+sp}}\,dy+ \int_{B^c_1}\frac{f_\varepsilon(y)^{p-1}}{|y|^{n+sp}}\,dy
\lesssim  g^{p-1}_\varepsilon\varepsilon^N.
\end{align*}
For the second integral, thanks to the properties of $u$ and $a$,
\begin{align*}
\left(\fint_{B_{1}}\left(
\int_{B^c_{1/2}}a(x,y)\frac{u(y)^{q-1}}{|y|^{n+tq}}\,dy\right)^\gamma dx\right)^\frac{1}{\gamma}&\asymp
 \left(\int_{B_\varepsilon}\left(
\int_{B_\varepsilon(z_0)}a(x,y)\frac{u(y)^{q-1}}{|y|^{n+tq}}\,dy\right)^\gamma dx\right)^\frac{1}{\gamma}  \\
&= \left(\int_{B_\varepsilon}\left(
\int_{E_\varepsilon(z_0)}a(x,y)\frac{g_\varepsilon^{q-1}}{|y|^{n+tq}}\,dy\right)^\gamma dx\right)^\frac{1}{\gamma}  \\
&\asymp \varepsilon^\alpha g^{q-1}_\varepsilon|E_\varepsilon(z_0)||B_\varepsilon|^\frac1\gamma  \\
&\asymp \varepsilon^{N+\alpha+\frac n\gamma}g^{q-1}_\varepsilon= \varepsilon^{\frac n\gamma-sp}.
\end{align*}
Hence, there holds
$$
\mathcal{T}_{1/2}^{\gamma}(u_+;0)\asymp \varepsilon^{N}g^{p-1}_\varepsilon+ \varepsilon^{\frac n\gamma-sp}.
$$
Furthermore, due to the definition of $a$,
\begin{align*}
h_{1}(\tau):=\frac{\tau^{p-1}}{(1)^{ps}}+a_{1}^-\frac{\tau^{q-1}}{(1)^{tq}}=\tau^{p-1} \quad{and}\quad h_{1}^{-1}(\tau)=\tau^\frac{1}{p-1},
\end{align*}
where $a^-_1=\inf_{B_1(0)\times B_1(0)}a(x,y)$. Therefore, we have
\[
h_{1}^{-1}\left(\mathcal{T}_{1/2}^{\gamma}(u_+;0)\right)\asymp \left(g_\varepsilon^{p-1}\varepsilon^N+\varepsilon^{\frac n\gamma-sp}\right)^\frac{1}{p-1},
\]
from which together with $\gamma>\frac{n}{sp}$ we arrive at
\begin{align*}
u(0)\asymp 1 \ll h_{1}^{-1}\left(\mathcal{T}_{1/2}^{\gamma}(u_+;0)\right).
\end{align*}
\end{remark}

%($\sup_B u\le C\inf_B u$)

\section{Sup-estimates with Wolff potential}
\label{wolff}

This section is dedicated to proving a Wolff potential-type local upper bound for bounded weak subsolutions of \eqref{main}. We adapt the approach developed by Kilpel\"ainen-Mal\'{y} \cite{KM94} for problems of second order and the technique used by Kim-Lee-Lee \cite{KLL25} for nonlocal equations with Orlicz growth. Note that, since the modulating coefficient \(a(\cdot)\) may vanish, the ellipticity can change dramatically with position, which, together with the mixed differentiability orders, creates nontrivial challenges that are absent from nonlocal problems with Orlicz growth.

We first give some new notation that is solely used throughout this section. Fix a ball $B_R(x_0)$, and let $B_r(z)\subset B_R(x_0)$. We introduce several local freezing functions with nonstandard growth. For $\tau\ge0$, we set
\begin{equation*}
h_{z,r}(\tau):=\frac{\tau^{p-1}}{r^{sp}}+a^-_{z,r}\frac{\tau^{q-1}}{r^{tq}} \quad\text{with } a^-_{z,r}=\inf_{B_r(z)\times B_r(z)}a(x,y)
\end{equation*}
and
\begin{equation}\label{gzr}
g_{z,r}(\tau):=\begin{cases}
\tau^{p-1}+a^-_{z,r}r^{-(t-s)q}\tau^{q-1}, \quad & s\le t,\\[2mm]
r^{-(s-t)p}\tau^{p-1}+a^-_{z,r}\tau^{q-1}, \quad & t<s,
\end{cases}
\end{equation}
as well as
\begin{equation*}
G_{z,r}(\tau):=\int^\tau_0g_{z,r}(\xi)\,d\xi\asymp \tau g_{z,r}(\tau). %\quad \bar{g}_{z,r}(\tau)=\frac{G_{z,r}(\tau)}{\tau},
\end{equation*}

Note that, in contrast to \cite{BOS22,FKZ26}, here we are taking the infimum of $a(\cdot)$ over smaller balls $B_r(z)$, instead of the fixed ball $B_R(x_0)$. The reason is that at a small scale in the iteration argument below, the error term $a-a_{x_0,R}^-$ would be of size $R^\alpha$, whereas the balance condition requires an error of the size of the current radius.

Let
\begin{equation}\label{dsf}
\sigma:=\min\{s,t\} \quad \text{and } \quad  D^\sigma f:=D^\sigma f(x,y):=\frac{f(x)-f(y)}{|x-y|^\sigma}.
\end{equation}
Take two positive numbers $\sigma_0,\delta$ satisfying
\begin{equation}\label{sigma}
0<\sigma_0<\min\left\{\sigma,\frac np\right\} \quad \text{and } \quad \delta\in\left(1,\frac n{n-\sigma_0(p-1)}\right).
\end{equation}
A basic fact is $\delta<p(\le q)$. Denote
$$
\theta_{z,r}(u):=\frac{|B_r(z)\cap\{u>0\}|}{|B_r|} \quad\text{and}\quad
A_{z,r}(u):=\left(\fint_{B_r(z)}g_{z,r}\left(\frac{u_+}{r^\sigma}\right)^\delta\,dx\right)^\frac{1}{\delta}.
$$
Set
$$
a\vee b:=\max\{a,b\} \quad\text{and}\quad  a\wedge b:=\min\{a,b\}.
$$
 Define
\begin{equation}\label{phi}
\omega(\tau)=\left(\frac{g_{z,2r}(\lambda)}{g_{z,2r}(\lambda+\tau)}\right)^\frac{\delta-1}{q-1} \quad\text{and}\quad \Phi(\tau)=1-\omega(\tau) \quad\text{for } \lambda>0.
\end{equation}

The following estimate can be understood as a De Giorgi-type reverse H\"older inequality. Based on this estimate and an iteration scheme, we may deduce the pointwise upper bound (Proposition \ref{pro8-2}) on subsolutions of \eqref{main} with Wolff potential. Define
$$
\mathfrak{f}^+_{z,r}(w;x):=\int_{B^c_r(z)}\left(\frac{w^{p-1}_+(y)}{|y-z|^{n+sp}}+a(x,y)\frac{w^{q-1}_+(y)}{|y-z|^{n+tq}}\right)\,dy.
$$

\begin{proposition}[Reverse H\"older inequality]\label{pro8-1}
Let $B_{2r}(z)\Subset B_R(x_0), w_+=(u-k)_+$ with $r\le1, k\ge0$ and $u$ be a locally bounded weak subsolution of \eqref{main}. Let the conditions \eqref{eq:a-regular} and \eqref{pq} be in force. Then, it holds
$$
A_{z,r}(w)\le C\theta^{\beta_1}_{z,2r}(w)A_{z,2r}(w)+Cr^\sigma\theta^{\beta_2}_{z,2r}(w)\fint_{B_{2r}(z)}\mathfrak{f}^+_{z,2r}(w;x)\,dx,
$$
where $\beta_1=\frac{\sigma_0p}{n\delta}, \beta_2=\frac{1}{\delta}-\frac{p}{p^*_{\sigma_0}}$ and $C>0$ depends only on \emph{structural data} and $\|u\|_{L^\infty(B_R(x_0))}$.
\end{proposition}

We divide the proof of this proposition into several steps.

\begin{lemma}\label{lem8-1}
Let $m\in\{p,q\}$, $\eta(x)\in[0,1]$ and $T_{xy}=\lambda+\max\{v(x),v(y)\}$ with $v(x)=\frac{w_+(x)}{\rho^\sigma}$ ($\rho>0$). Then, it holds
\begin{align*}
J_{m-1}(D^\sigma w)D^\sigma(\Phi(v)\eta^q)\ge&{} \frac c{\rho^\sigma}|D^\sigma w_+|^m\mathcal{I}(v(x),v(y))(\eta(x)\wedge\eta(y))^q\\
&-\frac{C}{\rho^\sigma}T_{xy}^{m-1}\left(\frac{g_{z,\rho}(T_{xy})}{g_{z,\rho}(\lambda)}\right)^{\delta-1}(\rho^\sigma|D^\sigma \eta|)^m\ind_{\{v(x)\neq v(y)\}},
\end{align*}
where the constants $c,C>0$ depend on $p,q,\delta$ and
\begin{equation}\label{I}
\mathcal{I}(v(x),v(y))=\fint^{v(x)}_{v(y)}\frac{\omega(t)}{\lambda+t}\,dt=\fint^{v(x)}_{v(y)}\left(\frac{g_{z,\rho}(\lambda)}{g_{z,\rho}
(\lambda+\tau)}\right)^\frac{\delta-1}{q-1}\frac{dt}{\lambda+t}.
\end{equation}
\end{lemma}

\begin{proof}
Symmetry permits us to assume $w(x)>w(y)$. Direct calculations give
$$
\frac{(\delta-1)(p-1)}{q-1}\frac{\omega(t)}{\lambda+t}\le \Phi'(t)\le (\delta-1)\frac{\omega(t)}{\lambda+t}
$$
and
$$
c(v(x)-v(y))\mathcal{I}(v(x),v(y))\le \Phi(v(x))-\Phi(v(y))\le C(v(x)-v(y))\mathcal{I}(v(x),v(y)).
$$

\noindent\textbf{Case 1.} $w(y)\le 0<w(x)$. We have $v(y)=0=\Phi(v(y))$ and $\rho^\sigma v(x)\le w(x)-w(y)$. So we get
\begin{align*}
J_{m-1}(D^\sigma w)D^\sigma(\Phi(v)\eta^q)&\ge\frac{\rho^{\sigma(m-1)}v(x)^{m-1}\Phi(v(x))\eta^q(x)}{|x-y|^{m\sigma}}\\
&\ge \frac{c}{\rho^\sigma}|D^\sigma w_+|^m\mathcal{I}(v(x),0)(\eta(x)\wedge\eta(y))^q.
\end{align*}

\noindent\textbf{Case 2.} $0<w(y)<w(x)$. It is easy to see
$$
J_{m-1}(D^\sigma w)D^\sigma(\Phi(v)\eta^q)=\frac{\rho^{\sigma(m-1)}(v(x)-v(y))^{m-1}(\Phi(v(x))\eta^q(x)-\Phi(v(y))\eta^q(y))}{|x-y|^{m\sigma}}.
$$
If $\eta(x)\ge\eta(y)$, then
\begin{align*}
J_{m-1}(D^\sigma w)D^\sigma(\Phi(v)\eta^q)&\ge c\rho^{\sigma(m-1)}\frac{(v(x)-v(y))^m}{|x-y|^{\sigma m}}\mathcal{I}(v(x),v(y))\eta^q(y)  \\
&= \frac{c}{\rho^\sigma}|D^\sigma w_+|^{m}\mathcal{I}(v(x),v(y))(\eta(x)\wedge\eta(y))^q.
\end{align*}
If $\eta(x)<\eta(y)\le 2\eta(x)$, then by $\Phi(v)\le 1$ we obtain
\begin{align*}
&\quad\Phi(v(x))\eta^q(x)-\Phi(v(y))\eta^q(y)) \\
&=(\Phi(v(x))-\Phi(v(y)))\eta^q(x)-\Phi(v(y))(\eta^q(y)-\eta^q(x)) \\
&\ge c(v(x)-v(y))\mathcal{I}(v(x),v(y))\eta^q(x)-q2^{q-1}\eta^{q-1}(x)(\eta(y)-\eta(x)).
\end{align*}
Now applying Young's inequality with $\varepsilon>0$ deduces
\begin{align*}
&\quad (v(x)-v(y))^{m-1}\eta^{q-1}(x)(\eta(y)-\eta(x))  \\
&\le \varepsilon(v(x)-v(y))^m\mathcal{I}(v(x),v(y))\eta^q(x)+C_\varepsilon\mathcal{I}(v(x),v(y))^{1-m}\eta^{q-m}(x)(\eta(y)-\eta(x))^m  \\
&\le \varepsilon(v(x)-v(y))^m\mathcal{I}(v(x),v(y))\eta^q(x)+C_\varepsilon T^{m-1}_{xy}\left(\frac{g(T_{xy})}{g(\lambda)}\right)^\frac{(\delta-1)(m-1)}{q-1}(\eta(y)-\eta(x))^m,
\end{align*}
where we have used $q\ge m$, $\eta(x)\le1$ and
$$
\mathcal{I}(v(x),v(y))\ge\frac{1}{T_{xy}}\left(\frac{g(\lambda)}{g(T_{xy})}\right)^\frac{\delta-1}{q-1} \quad \text{with } g:=g_{z,\rho}.
$$
Therefore, taking $\varepsilon=\frac{c}{2}$ yields that
\begin{align*}
&\quad J_{m-1}(D^\sigma w)D^\sigma(\Phi(v)\eta^q)  \\
&\ge\frac{c\rho^{\sigma(m-1)}(v(x)-v(y))^m}{|x-y|^{\sigma m}}\mathcal{I}(v(x),v(y))\eta^{q}(x) \\
&\quad -C\frac{\rho^{\sigma(m-1)}T_{xy}^{m-1}}{|x-y|^{\sigma m}}\left(\frac{g(T_{xy})}{g(\lambda)}\right)^\frac{(\delta-1)(m-1)}{q-1}(\eta(y)-\eta(x))^m  \\
&=\frac{c}{\rho^\sigma}|D^\sigma w_+|^m\mathcal{I}(v(x),v(y))\eta^{q}(x)-C\frac{T_{xy}^{m-1}}{\rho^\sigma}\left(\frac{g(T_{xy})}{g(\lambda)}\right)^\frac{(\delta-1)(m-1)}{q-1}
(\rho^\sigma |D^\sigma\eta|)^m .
\end{align*}
If $2\eta(x)<\eta(y)$, then $\eta(y)\le 2(\eta(y)-\eta(x))$. Due to $0\le \Phi(v)\le1$ and $v(x)-v(y)\le T_{xy}$,
$$
(v(x)-v(y))^{m-1}((\Phi(v)\eta^q)(x)-(\Phi(v)\eta^q)(y))\ge -2^qT_{xy}^{m-1}(\eta(y)-\eta(x))^m.   %\ge (v(x)-v(y))^{m-1}(-\Phi(v)\eta^q(y))
$$
Moreover,
\begin{align*}
(v(x)-v(y))^{m}\mathcal{I}(v(x),v(y))\eta^q(x)&\le C(v(x)-v(y))^{m-1}(\Phi(v(x))-\Phi(v(y)))\eta^q(x)  \\
&\le CT_{xy}^{m-1}(\eta(y)-\eta(x))^m.
\end{align*}
Consequently, we get
\begin{align*}
J_{m-1}(D^\sigma w)D^\sigma(\Phi(v)\eta^q)&\ge \frac{c}{\rho^\sigma}|D^\sigma w_+|^m\mathcal{I}(v(x),v(y))\eta^q(x)   \\
&\quad-\frac{C}{\rho^\sigma}T_{xy}^{m-1}\left(\frac{g(T_{xy})}{g(\lambda)}\right)^\frac{(\delta-1)(m-1)}{q-1}
(\rho^\sigma |D^\sigma\eta|)^m .
\end{align*}
Finally, noting $\frac{g(T_{xy})}{g(\lambda)}\ge1$ and $\frac{(\delta-1)(m-1)}{q-1}\le \delta-1$, we could infer the desired result from these inequalities above.
\end{proof}

Let us introduce the normalized kernels
$$
k_p(x,y):=K_{sp}(x,y)|x-y|^{n+sp} \quad\text{and}\quad k_q(x,y):=K_{tq}(x,y)|x-y|^{n+tq}.
$$
Then, $\Lambda^{-1}\le k_p(x,y),k_q(x,y)\le \Lambda$. Set
\begin{equation}\label{8-0}
p(x,y)=k_p(x,y)|x-y|^{-p(s-t)_+}, \ \ \ q(x,y)=a(x,y)k_q(x,y)|x-y|^{-q(t-s)_+}
\end{equation}
and
\begin{equation}\label{8-0-1}
\underline{p}=\rho^{-p(s-t)_+}, \ \ \ \underline{q}=\rho^{-q(t-s)_+}a^-_{z,\rho}.
\end{equation}
As a consequence, for $x,y\in B_{\rho}(z)$, we find
$$
p(x,y)\ge\frac{p}{\Lambda}2^{-p(s-t)_+}\underline{p}, \ \ \  q(x,y)\ge\frac{q}{\Lambda}2^{-q(t-s)_+}\underline{q}
$$
and further for $c_0:=(2\Lambda)^{-1}\min\{2^{-p(s-t)_+},2^{-q(t-s)_+}\}$ get
$$
a_p(x,y):=p(x,y)-c_0\underline{p}\ge0, \ \ \ a_q(x,y):=q(x,y)-c_0\underline{q}\ge0.
$$
We write an identity as
\begin{align}\label{8-1}
&\quad p(x,y)J_{p-1}(\xi)+q(x,y)J_{q-1}(\xi)  \notag\\
&=c_0(\underline{p}J_{p-1}(\xi)+\underline{q}J_{q-1}(\xi))+(a_p(x,y)J_{p-1}(\xi)+a_q(x,y)J_{q-1}(\xi))  \notag\\
&=:c_0A_0(\xi)+R_{xy}(\xi)
\end{align}
for $\xi\in \R$.

In order to handle the remainder $R_{xy}$ in \eqref{8-1}, we need to choose carefully the nonlinear parameter $\lambda$ in the proof of Proposition \ref{pro8-1} ahead of time, which is presented as below.

\begin{lemma}\label{lem8-2}
Let $k\ge0, B_{2r}(z)\Subset B_R(x_0)$, $v=\frac{w_+}{(2r)^\sigma}:=\frac{(u-k)_+}{(2r)^\sigma}$ and $\theta:=\theta_{z,2r}(w)$. Set
$$
\mathfrak{A}_{r}=\left(\fint_{B_r(z)}g_{z,2r}(v)^\delta\,dx\right)^\frac{1}{\delta}.
$$
If $\mathfrak{A}_{r}=0$, then $u\le k$ a.e. in $B_r(z)$. Otherwise, $\theta>0$ and for any $\kappa_\lambda\ge1$ there is a unique $\lambda_*>0$ fulfilling
$$
[g(\lambda_*)]^{-1}=\kappa_\lambda\theta^\frac{1}{\delta}\mathfrak{A}^{-1}_r.
$$
Furthermore,
\begin{equation}\label{8-2-1}
\lambda_*\le C\frac{\|u\|_{L^\infty(B_R(x_0))}}{(2r)^\sigma} \quad\text{and}\quad  \lambda_*+\max\{v(x),v(y)\}\le C\frac{\|u\|_{L^\infty(B_R(x_0))}}{(2r)^\sigma} \ \ \text{a.e. } x,y\in B_r(z),
\end{equation}
where $C>0$ depends on $n,p,\delta$, not on $\kappa_\lambda$.
\end{lemma}

\begin{proof}
By the strict monotonicity of $g_{z,2r}$, the existence of $\lambda_*$ is obvious. Note $k\ge0$ and $B_r(z)\subset B_R(x_0)$,
\begin{equation*}
 0\le w_+=(u-k)_+\le u_+\le \|u\|_{L^\infty(B_R(x_0))} \quad\text{and}\quad  v\le \frac{\|u\|_{L^\infty(B_R(x_0))}}{(2r)^\sigma}.
\end{equation*}
Then,
\begin{align*}
 \mathfrak A_r^\delta \le \frac{|B_r(z)\cap\{w>0\}|}{|B_r|}g\left(\frac{\|u\|_{L^\infty(B_R(x_0))}}{(2r)^\sigma}\right)^\delta\le 2^n\theta g\left(\frac{\|u\|_{L^\infty(B_R(x_0))}}{(2r)^\sigma}\right)^\delta.
\end{align*}
Thus, $g(\lambda_*)\le 2^\frac{n}{\delta}g\left(\frac{\|u\|_{L^\infty(B_R(x_0))}}{(2r)^\sigma}\right)$ when $\kappa_\lambda\ge1$. Then we get
$$
\lambda_*\le 2^\frac{n}{\delta(p-1)}\frac{\|u\|_{L^\infty(B_R(x_0))}}{(2r)^\sigma},
$$
as desired.
\end{proof}

\begin{lemma}\label{lem8-3}
Let $k>0, \rho=2r\le1$, $B_\rho:=B_\rho(z)\subset B_R(x_0)$ and $v(x)=\frac{w_+(x)}{\rho^\sigma}=\frac{(u-k)_+(x)}{\rho^\sigma}$. Let $\eta\in C^\infty_c(B_{3r/2}(z))$ satisfy $0\le \eta\le1$ and $|D\eta|\le \frac{C}{r}$. There is a constant $C>0$, depending only on \emph{structural data} and $\|u\|_{L^\infty(B_R(x_0))}$, such that
\begin{align*}
&\quad \int_{B_\rho}\int_{B_\rho}R_{xy}(D^\sigma w)D^\sigma(\Phi_*(v)\eta^q)\frac{dxdy}{|x-y|^n}  \\
&\ge -\frac{Cg_{z,\rho}(\lambda_*)}{\rho^\sigma}|B_\rho|
\left[\theta_{z,\rho}(w)+\fint_{B_\rho}\left(\frac{g_{z,\rho}(v)}{g_{z,\rho}(\lambda_*)}\right)^\delta\,dx\right],
\end{align*}
provided the conditions \eqref{eq:a-regular} and
\begin{align}\label{t1}
\begin{cases}
tq \leq sp+\alpha,  \quad &\text{for  } s\le t,\\[2mm]
tq\le sp,        \quad&\text{for  } s>t.
\end{cases}
\end{align}
 hold. Here $\Phi_*$ is defined in \eqref{phi} for $\lambda:=\lambda_*$.
\end{lemma}

\begin{proof}
Let us abbreviate $g:=g_{z,\rho}=g_{z,2r}$ and $M:=\|u\|_{L^\infty(B_R(x_0))}$ below. According to Lemma \ref{lem8-1}, we derive
\begin{align*}
R_{xy}(D^\sigma w)D^\sigma(\Phi_*(v)\eta^q)\ge&{} -\frac{C}{\rho^\sigma}\left(\frac{g(T_*)}{g(\lambda_*)}\right)^{\delta-1} \\
&\times\left[p(x,y)T_{*}^{p-1}(\rho^\sigma|D^\sigma \eta|)^p+q(x,y)T_{*}^{q-1}(\rho^\sigma|D^\sigma \eta|)^q\right]\ind_{\{v(x)\neq v(y)\}},
\end{align*}
where $T_*=\lambda_*+\max\{v(x),v(y)\}$ and we have used the fact that $0\le a_p(x,y)\le p(x,y)$, $0\le a_q(x,y)\le q(x,y)$.

For the case $s\le t$, we find
$$
p(x,y)T^{p-1}_*\le p\Lambda g(T_*)
$$
and, via H\"older continuity of $a$ in $\eqref{eq:a-regular}_1$,
$$
a(x,y)\le a^-_{z,2r}+4[a]_\alpha\rho^\alpha \quad\text{for }  x,y\in B_{2r}(z).
$$
Thus, using the balance condition $tq\le sp+\alpha$ and \eqref{8-2-1}, we have
\begin{align*}
q(x,y)T^{q-1}_*&\le \Lambda(a^-_{z,2r}+4[a]_\alpha\rho^\alpha)T^{q-1}_*|x-y|^{-(t-s)q}   \\
&\le \frac{\Lambda\rho^{(t-s)q}}{|x-y|^{(t-s)q}}\left(g(T_*)+4[a]_\alpha\rho^{\alpha-(t-s)q}T^{q-1}_*\right) \\
&\le \frac{C\rho^{(t-s)q}}{|x-y|^{(t-s)q}}\left(g(T_*)+\rho^{\alpha-(t-s)q}\left(\frac{M}{\rho^\sigma}\right)^{q-p}T^{p-1}_*\right) \\
&\le  \frac{C(M)\rho^{(t-s)q}}{|x-y|^{(t-s)q}}\left(g(T_*)+\rho^{\alpha-(t-s)q-s(q-p)}g(T_*)\right) \\
&\le \frac{C(M)\rho^{(t-s)q}}{|x-y|^{(t-s)q}}g(T_*),
\end{align*}
where we noted $\sigma=s$ for $s\le t$ and $\rho\le1$.

For the case $s>t$, we may infer that
$$
p(x,y)T^{p-1}_*\le \frac{\Lambda\rho^{(s-t)p}}{|x-y|^{(s-t)p}} \frac{T_*^{p-1}}{\rho^{(s-t)p}}\le \frac{C\rho^{(s-t)p}}{|x-y|^{(s-t)p}} g(T_*)
$$
and
\begin{align*}
q(x,y)T^{q-1}_*&\le C\Lambda\|a\|_{L^\infty}\left(\frac{M}{\rho^\sigma}\right)^{q-p}T^{p-1}_*  \\
&=C\Lambda\|a\|_{L^\infty}M^{q-p}\rho^{-t(q-p)+(s-t)p}\frac{T_*^{p-1}}{\rho^{(s-t)p}}\le C(M)g(T_*),
\end{align*}
where we used \eqref{8-2-1}, $\eqref{t1}_2$ and $\rho\le1$, $\sigma=t$ for $s>t$.

In summary, we conclude
\begin{align*}%\label{R}
R_{xy}(D^\sigma w)D^\sigma(\Phi_*(v)\eta^q)&\ge -\frac{Cg(\lambda_*)}{\rho^\sigma}\left(\frac{g(T_*)}{g(\lambda_*)}\right)^{\delta} \notag\\
&\times\left[\frac{\rho^{p(s-t)_+}}{|x-y|^{p(s-t)_+}}(\rho^\sigma|D^\sigma \eta|)^p+\frac{\rho^{q(t-s)_+}}{|x-y|^{q(t-s)_+}}(\rho^\sigma|D^\sigma \eta|)^q\right]\ind_{\{v(x)\neq v(y)\}},
\end{align*}
where $C>0$ depends on \emph{structural data} and $\|u\|_{L^\infty(B_R(x_0))}$. Moreover, we notice that
\begin{equation}\label{gt}
\left(\frac{g(T_*)}{g(\lambda_*)}\right)^\delta\le C\left[1+\left(\frac{g(v(x))}{g(\lambda_*)}\right)^\delta+\left(\frac{g(v(y))}{g(\lambda_*)}\right)^\delta\right]
\end{equation}
and
\begin{equation}\label{ind}
\ind_{\{v(x)\neq v(y)\}}\le \ind_{\{v(x)>0\}}+\ind_{\{v(y)>0\}}
\end{equation}
as well as
\begin{equation}\label{eta}
\sup_{x\in B_\rho(z)}\int_{B_\rho(z)}\frac{\rho^{m_{st}}}{|x-y|^{m_{st}}}(\rho^\sigma|D^\sigma \eta|)^m\frac{dy}{|x-y|^n}\le C\int_{B_{2\rho}(x)}\frac{\rho^{m_{st}+\sigma m-m}}{|x-y|^{n+m_{st}+\sigma m-m}}\,dy\le C,
\end{equation}
where $m_{st}=p(s-t)_+$ for $m=p$, and $m_{st}=q(t-s)_+$ for $m=q$. Here we observed that $m_{st}+\sigma m-m=(s-1)p<0$ for $m=p$, and $m_{st}+\sigma m-m=(t-1)q<0$ for $m=q$, and moreover we exploited the property of $\|D\eta\|_{L^\infty}\le \frac{C}{\rho}$. %in $B_\rho(z)$.

Finally, merging the last four inequalities above, we infer that
\begin{align*}
&\quad\int_{B_\rho}\int_{B_\rho}R_{xy}(D^\sigma w)D^\sigma(\Phi_*(v)\eta^q)\frac{dxdy}{|x-y|^n}  \\
&\ge -\frac{Cg(\lambda_*)}{\rho^\sigma}
\left[|B_\rho(z)\cap\{v>0\}|+\int_{B_\rho(z)}\left(\frac{g(v)}{g(\lambda_*)}\right)^\delta\,dx\right]
\end{align*}
with $C>0$ depending only on \emph{structural data} and $\|u\|_{L^\infty(B_R(x_0))}$.
\end{proof}

Now we are going to establish an energy estimate that plays a crucial role in obtaining the reverse H\"older inequality in Proposition \ref{pro8-1}.

\begin{lemma}\label{lem8-4}
Let $k>0, r\le1$, $B_{2r}(z)\subset B_R(x_0)$ and $v(x)=\frac{w_+(x)}{(2r)^\sigma}=\frac{(u-k)_+(x)}{(2r)^\sigma}$. Let $\eta\in C^\infty_c(B_{3r/2}(z))$ with $0\le \eta\le1$, $\eta\equiv1$ in $B_r(z)$ and $|D\eta|\le \frac{C}{r}$. Then,
\begin{align*}
&\quad\frac{1}{g_{z,2r}(\lambda_*)}\fint_{B_{2r}(z)}\int_{B_{2r}(z)}G_{z,2r}(|D^\sigma w_+|)\mathcal I_*(v(x),v(y))(\eta(x)\wedge\eta(y))^q\frac{dxdy}{|x-y|^n} \\
&\le C
\left[\theta_{z,2r}(w)+\fint_{B_{2r}(z)}\left(\frac{g_{z,2r}(v)}{g_{z,2r}(\lambda_*)}\right)^\delta\,dx+\frac{(2r)^\sigma}{g_{z,2r}(\lambda_*)}
\fint_{B_{2r}(z)}\mathfrak{f}^+_{z,2r}(w;x)\,dx\right],
\end{align*}
provided the conditions \eqref{eq:a-regular} and \eqref{pq} hold, where $C>0$ depends only on \emph{structural data} and $\|u\|_{L^\infty(B_R(x_0))}$, not on $\lambda_*$. Here $\mathcal I_*(v(x),v(y))$ is defined in \eqref{I} for $\lambda:=\lambda_*$. %and
%$$
%\mathfrak{f}^+_{z,\rho}(w;x):=\int_{B^c_\rho(z)}\left(\frac{w^{p-1}_+(y)}{|x-z|^{n+sp}}+a(x,y)\frac{w^{q-1}_+(y)}{|x-z|^{n+tq}}\right)\,dy.
%$$
\end{lemma}

\begin{proof}
Let $B_\rho:=B_{2r}(z)$ for simplicity. Take $\psi=\Phi_*(v)\eta^q$ with $\Phi_*$ from \eqref{phi} for $\lambda:=\lambda_*$. We can check that $\psi$ is a bounded nonnegative admissible test function of weak (sub)solutions to \eqref{main}. Therefore, because of $u$ being a weak subsolution,
$$
0\ge \iint_{\mathcal{C}_{B_\rho}}[J_{p-1}(u(x)-u(y))K_{sp}+a(x,y)J_{q-1}(u(x)-u(y))K_{tq}](\psi(x)-\psi(y))\,dxdy. %\,dydx
$$

By $\psi=0$ on $B^c_\rho$, symmetry of $K_{sp}(x,y),K_{tq}(x,y)$ and $a(x,y)$ gives
\begin{align}\label{8-4-1}
0&\ge \int_{B_\rho}\int_{B_\rho}\big[J_{p-1}(u(x)-u(y))K_{sp}+a(x,y)J_{q-1}(u(x)-u(y))K_{tq}\big](\psi(x)-\psi(y))\,dxdy  \nonumber\\
&\quad+2\int_{B_\rho}\int_{B^c_\rho}[J_{p-1}(u(x)-u(y))\psi(x)K_{sp}+a(x,y)J_{q-1}(u(x)-u(y))\psi(x)K_{tq}]\,dydx  \nonumber\\
&=:I_1+2I_2.
\end{align}
Now let us consider the case $s\le t$. This time $\sigma=s$. Set $w=u-k$, $k_p(x,y)=K_{sp}(x,y)|x-y|^{n+sp}$ and $k_q(x,y)=K_{tq}(x,y)|x-y|^{n+tq}$. Then rewriting $I_1$ as
$$
I_1=\int_{B_\rho}\int_{B_\rho}[p(x,y)J_{p-1}(D^sw)D^s\psi +q(x,y)J_{q-1}(D^sw)D^s\psi]\frac{dxdy}{|x-y|^n},
$$
where $p(x,y)=k_p(x,y)$ and $q(x,y)=a(x,y)k_q(x,y)|x-y|^{-(t-s)q}$. If $s>t$, then $\sigma=t$. We rewrite $I_1$ as
$$
I_1=\int_{B_\rho}\int_{B_\rho}[p(x,y)J_{p-1}(D^tw)D^t\psi +q(x,y)J_{q-1}(D^tw)D^t\psi]\frac{dxdy}{|x-y|^n},
$$
where $p(x,y)=pk_p(x,y)|x-y|^{-(s-t)p}$ and $q(x,y)=qa(x,y)k_q(x,y)$. Thus, we denote uniformly $I_1$ as
$$
I_1=\int_{B_\rho}\int_{B_\rho}\left[p(x,y)J_{p-1}(D^\sigma w)D^\sigma\psi +q(x,y)J_{q-1}(D^\sigma w)D^\sigma\psi\right]\frac{dxdy}{|x-y|^n},
$$
where $p(x,y), q(x,y)$ are in \eqref{8-0}. Based on \eqref{8-1},
\begin{equation}\label{8-4-2}
I_1=\int_{B_\rho}\int_{B_\rho}c_0A_0(D^\sigma w)D^\sigma\psi\frac{dxdy}{|x-y|^n}+\int_{B_\rho}\int_{B_\rho}R_{xy}(D^\sigma w)D^\sigma\psi\frac{dxdy}{|x-y|^n}.
\end{equation}

From the remainder estimate (Lemma \ref{lem8-3}), we directly get
\begin{equation}\label{8-4-3}
\fint_{B_\rho}\int_{B_\rho}R_{xy}(D^\sigma w)D^\sigma\psi\frac{dxdy}{|x-y|^n}\ge -\frac{Cg_{z,\rho}(\lambda_*)}{\rho^\sigma}
\left[\theta_{z,\rho}(w)+\fint_{B_\rho}\left(\frac{g_{z,\rho}(v)}{g_{z,\rho}(\lambda_*)}\right)^\delta\,dx\right].
\end{equation}
Recalling definitions of functions $g_{z,\rho},G_{z,\rho}$, and applying Lemma \ref{lem8-1}, we deduce
\begin{align}\label{8-4-4}
c_0A_0(D^\sigma w)D^\sigma\psi&\ge\frac{c}{\rho^\sigma}G_{z,\rho}(|D^\sigma w_+|)\mathcal{I}_*(v(x),v(y))(\eta(x)\wedge \eta(y))^q  \notag\\
&\quad-\frac{Cg_{z,\rho}(\lambda_*)}{\rho^\sigma}\left(\frac{g_{z,\rho}(T_*)}{g_{z,\rho}(\lambda_*)}\right)^{\delta}[(\rho^\sigma|D^\sigma \eta|)^p\vee (\rho^\sigma|D^\sigma \eta|)^q]\ind_{\{v(x)\neq v(y)\}},
\end{align}
where we used $\underline{p}|\xi|^p+\underline{q}|\xi|^q\ge pG_{z,\rho}(|\xi|)$ and $\underline{p}T_*^{p-1}+\underline{q}T_*^{q-1}=g_{z,\rho}(T_*)$ with $\underline{p},\underline{q}$ in \eqref{8-0-1}. It yields from $|D\eta|\le C/\rho$ that
$$
\rho^\sigma|D^\sigma\eta|\le C(|x-y|/\rho)^{1-\sigma}.
$$
Furthermore, similar to \eqref{eta},
\begin{equation}\label{8-4-5}
\sup_{x\in B_\rho}\int_{B_\rho}\frac{(\rho^\sigma|D^\sigma\eta|)^m}{|x-y|^n}\,dy\le C,
\end{equation}
where $m\in\{p,q\}$ and $C>0$ depends only on $n,m,\sigma$. Combining \eqref{gt}, \eqref{ind} and \eqref{8-4-5} yields
\begin{align}\label{8-4-6}
&\quad\fint_{B_\rho}\int_{B_\rho}\left(\frac{g_{z,\rho}(T_*)}{g_{z,\rho}(\lambda_*)}\right)^{\delta}[(\rho^\sigma|D^\sigma \eta|)^p\vee (\rho^\sigma|D^\sigma \eta|)^q]\ind_{\{v(x)\neq v(y)\}}\frac{dxdy}{|x-y|^n} \notag\\
&\le C\theta_{z,\rho}(w)+C\fint_{B_\rho}\left(\frac{g_{z,\rho}(v)}{g_{z,\rho}(\lambda_*)}\right)^{\delta}\,dx.
\end{align}

Next, let us treat $I_2$. First, observe that $\psi(x)>0$ implies $u(x)>k$, and that for such point $x$,
$$
[-J_{m-1}(u(x)-u(y))]_+=(u(y)-u(x))_+^{m-1}\le(u(y)-k)_+^{m-1}=w_+(y)^{m-1} \quad\text{with } m\in\{p,q\}.
$$
For $x\in B_{3r/2}(z)$ and $y\in B^c_\rho(z)$, $|x-y|\ge\frac1 4|y-z|$. As a result, remembering kernel upper bounds and $0\le \psi\le 1$, we obtain
\begin{align}\label{8-4-7}
-I_2&\le C\int_{B_\rho}\int_{B^c_\rho}\left(\frac{w^{p-1}_+(y)}{|x-y|^{n+sp}}+a(x,y)\frac{w^{q-1}_+(y)}{|x-y|^{n+tq}}\right)\psi(x)\,dydx
\le C\int_{B_\rho}\mathfrak{f}^+_{z,\rho}(w;x)\,dx.
\end{align}

Finally, merging \eqref{8-4-2}-\eqref{8-4-4}, \eqref{8-4-6}, \eqref{8-4-7} with \eqref{8-4-1}, we arrive at
\begin{align*}
&\quad\frac{c}{\rho^\sigma}\fint_{B_\rho}\int_{B_\rho} G_{z,\rho}(|D^\sigma w_+|)\mathcal{I}_*(v(x),v(y))(\eta(x)\wedge \eta(y))^q \frac{dxdy}{|x-y|^n} \\
&\le\frac{Cg_{z,\rho}(\lambda_*)}{\rho^\sigma}\left[\theta_{z,\rho}(w)+\fint_{B_\rho}\left(\frac{g_{z,\rho}(v)}{g_{z,\rho}(\lambda_*)}\right)
^\delta\,dx\right]+ C\fint_{B_\rho}\mathfrak{f}^+_{z,\rho}(w;x)\,dx,
\end{align*}
which immediately implies the desired result.
\end{proof}

Now with the aid of Lemma \ref{lem8-4}, we give the proof of Proposition \ref{pro8-1}.

\begin{proof}[\textbf{Proof of Proposition \ref{pro8-1}}]
For simplicity, let
$$
B_r:=B_r(z), \ \  g:=g_{z,2r},\ \ G:=G_{z,2r}, \ \ \rho:=2r \ \ \text{and}\ \  v:=\frac{w_+}{\rho^\sigma}=\frac{(u-k)_+}{\rho^\sigma}.
$$
Take
$$
\widetilde\delta=\frac{p(q-1)\delta}{q-\delta} \quad\text{and}\quad W(v)=\left(\frac{g(\lambda_*+v)}{g(\lambda_*)}\right)^\frac{\delta}{\widetilde\delta}-1,
$$
where $\delta>1$ is from \eqref{sigma}. Observe a simple fact that $p<\widetilde\delta<p^*_{\sigma_0}$ because of $\widetilde\delta<\frac{np}{n-\sigma_0(p-1)q/(q-1)}$. From this, we have
$$
\left(\frac{g(v)}{g(\lambda_*)}\right)^\delta=\left(\frac{g(v)}{g(\lambda_*)}\right)^\delta\ind_{\{0<v\le\lambda_*\}}+
\left(\frac{g(v)}{g(\lambda_*)}\right)^\delta\ind_{\{v>\lambda_*\}}\le C\ind_{\{v>0\}}+CW(v)^{p^*_{\sigma_0}}
$$
and further
\begin{equation}\label{8-1-1}
\fint_{B_r}\left(\frac{g(v)}{g(\lambda_*)}\right)^\delta\,dx\le C\theta_{z,2r}(w)+C\fint_{B_r}W(v)^{p^*_{\sigma_0}}\,dx.
\end{equation}
Applying the fractional Sobolev inequality yields
\begin{equation}\label{8-1-2}
\left(\fint_{B_r}W(v)^{p^*_{\sigma_0}}\,dx\right)^\frac{p}{p^*_{\sigma_0}}\le C\fint_{B_r}W(v)^{p}\,dx+Cr^{\sigma_0p}\fint_{B_r}\int_{B_r}
\frac{|D^{\sigma_0}W(v)|^p}{|x-y|^{n}}\,dxdy.
\end{equation}
Noting $W(v)\le C$ on $\{0<v\le \lambda_*\}$ and $W(v)\le C(g(v)/g(\lambda_*))^{\delta/\tilde\delta}$ on $\{v\ge\lambda_*\}$, we directly get
\begin{align}\label{8-1-3}
\fint_{B_r}W(v)^{p}\,dx\le C\theta_{z,2r}(w)+C\fint_{B_r}\left(\frac{g(v)}{g(\lambda_*)}\right)^{\delta}\,dx.
\end{align}

Through the fundamental theorem of calculus and Jensen's inequality and $\tau g'(\tau)\asymp g(\tau)$,
\begin{align*}
|D^{\sigma}W(v)|^p&=|x-y|^{-\sigma p}|v(x)-v(y)|^p\left|\frac{\delta}{\widetilde\delta}\fint^{v(x)}_{v(y)}\left(\frac{g(\lambda_*+\tau)}
{g(\lambda_*)}\right)^{\frac{\delta}{\widetilde\delta}-1}\frac{g'(\lambda_*+\tau)}{g(\lambda_*)}\,d\tau \right|^p  \\
&\le C|D^{\sigma}v|^p\fint^{v(x)}_{v(y)}\left(\frac{g(\lambda_*+\tau)}
{g(\lambda_*)}\right)^{\frac{p\delta}{\widetilde\delta}}\frac{d\tau}{(\lambda_*+\tau)^p}.
\end{align*}
For every $A\ge0$, $T>0$,
$$
\left(\frac{A}{T}\right)^p\le1+\frac{G(A)}{G(T)}.
$$
Indeed, for $A\ge T$, we not $G(A)\ge(A/T)^pG(T)$; for $A<T$, it is obvious. Now set $A=|D^{\sigma}w_+|(=\rho^\sigma|D^{\sigma}v|)$ and $T=\lambda_*+\tau$. We infer from the last two displays that
\begin{align*}
|D^{\sigma}W(v)|^p&\le \frac{C}{\rho^{\sigma p}}\fint^{v(x)}_{v(y)}\left(\frac{g(\lambda_*+\tau)}
{g(\lambda_*)}\right)^{\frac{p\delta}{\widetilde\delta}}\ind_{\{v(x)\neq v(y)\}}\,d\tau   \\
&\quad+\frac{C}{\rho^{\sigma p}}G(|D^{\sigma}w_+|)\fint^{v(x)}_{v(y)}\left(\frac{g(\lambda_*+\tau)}
{g(\lambda_*)}\right)^{\frac{p\delta}{\widetilde\delta}}\frac{d\tau}{G(\lambda_*+\tau)}.
\end{align*}
Then noting $D^{\sigma_0}W(v)=|x-y|^{\sigma-\sigma_0}D^{\sigma}W(v)$, we arrive at
\begin{align}\label{8-1-4}
&\quad r^{\sigma_0p}\fint_{B_r}\int_{B_r}\frac{|D^{\sigma_0}W(v)|^p}{|x-y|^n}\,dxdy \notag\\
&\le Cr^{(\sigma_0-\sigma)p}\fint_{B_r}\int_{B_r}\left(\fint_{v(y)}^{v(x)}\left(\frac{g(\lambda_*+\tau)}
{g(\lambda_*)}\right)^{\frac{p\delta}{\widetilde\delta}}\,d\tau\right) \frac{\ind_{\{v(x)\neq v(y)\}}\,dxdy}{|x-y|^{n-(\sigma-\sigma_0)p}} \notag \\
&\quad+Cr^{(\sigma_0-\sigma)p}\fint_{B_r}\int_{B_r}\left(\fint^{v(x)}_{v(y)}\left(\frac{g(\lambda_*+\tau)}
{g(\lambda_*)}\right)^{\frac{p\delta}{\widetilde\delta}}\frac{d\tau}{G(\lambda_*+\tau)}\right)\frac{G(|D^{\sigma}w_+|)\,dxdy}
{|x-y|^{n-(\sigma-\sigma_0)p}} \notag\\
&=:I'+I''.
\end{align}

Notice $\delta p/\tilde\delta=(q-\delta)/(q-1)<1<\delta$. Thus, we exploit \eqref{gt}, \eqref{ind} and the fact $\sigma_0<\sigma$ to get
\begin{align}\label{8-1-5}
I'&\le  Cr^{(\sigma_0-\sigma)p}\fint_{B_r}\int_{B_r}\left[\ind_{\{v(x)>0\}}+\left(\frac{g(v(x))}
{g(\lambda_*)}\right)^{\delta}+\left(\frac{g(v(y))}
{g(\lambda_*)}\right)^{\delta}\right] \frac{dxdy}{|x-y|^{n-(\sigma-\sigma_0)p}} \notag \\
&\le C\theta_{z,2r}(w)+C\fint_{B_r}\left(\frac{g(v)}{g(\lambda_*)}\right)^{\delta}\,dx.
\end{align}
Next, we evaluate $I''$. First, since $G(T)\asymp Tg(T)$ and $\frac{p\delta}{\widetilde\delta}-1=-\frac{\delta-1}{q-1}$, we obtain
$$
\left(\frac{g(\lambda_*+\tau)}
{g(\lambda_*)}\right)^{\frac{p\delta}{\widetilde\delta}}\frac{1}{G(\lambda_*+\tau)}=C\frac{1}{g(\lambda_*)}\frac{\omega_*(\tau)}{\lambda_*+\tau}.
$$
Consequently, recalling the definition of $\mathcal I_*$ and using Lemma \ref{lem8-4} and $(|x-y|/r)^{(\sigma-\sigma_0)p}\le C$,
\begin{align}\label{8-1-6}
I''&\le \frac{Cr^{(\sigma_0-\sigma)p}}{g(\lambda_*)}\fint_{B_r}\int_{B_r}G(|D^{\sigma}w_+|)\mathcal I_*(v(x),v(y)) \frac{dxdy}{|x-y|^{n-(\sigma-\sigma_0)p}} \notag \\
&\le \frac{C}{g(\lambda_*)}\fint_{B_r}\int_{B_r}G(|D^{\sigma}w_+|)\mathcal I_*(v(x),v(y)) \frac{dxdy}{|x-y|^n} \notag \\
&\le \frac{C}{g(\lambda_*)}\fint_{B_{2r}}\int_{B_{2r}}G(|D^{\sigma}w_+|)\mathcal I_*(v(x),v(y)) (\eta(x)\wedge\eta(y))^q\frac{dxdy}{|x-y|^n} \notag \\
&\le C\left[\theta_{z,2r}(w)+\fint_{B_{2r}}\left(\frac{g(v)}{g(\lambda_*)}\right)^{\delta}\,dx+\frac{r^\sigma}{g(\lambda_*)}\fint_{B_{2r}} \mathfrak{f}^+_{z,2r}(w;x)\,dx \right].
\end{align}
At this point, it follows from \eqref{8-1-1}-\eqref{8-1-6} and $p/p^*_{\sigma_0}<1, \theta_{z,2r}(w)\le1$ that
\begin{align}\label{8-1-7}
\left(\fint_{B_{r}}\left(\frac{g(v)}{g(\lambda_*)}\right)^{\delta}\,dx\right)^\frac{p}{p^*_{\sigma_0}}&\le C_0\left[\theta^\frac{p}{p^*_{\sigma_0}}_{z,2r}(w)+\fint_{B_{2r}}\left(\frac{g(v)}{g(\lambda_*)}\right)^{\delta}\,dx+\frac{r^\sigma}{g(\lambda_*)}
\fint_{B_{2r}} \mathfrak{f}^+_{z,2r}(w;x)\,dx \right],
\end{align}
where $C_0>0$ depends only on \emph{structural data} and $\|u\|_{L^\infty(B_R(x_0))}$.

In the sequel, we shall take special $\kappa_\lambda\ge1$ to remove $\lambda_*$ and $\theta_{z,2r}(w)$ in \eqref{8-1-7}.
Recall the choice of $\lambda_*$ in Lemma \ref{lem8-2} satisfying
$$
\frac{1}{g(\lambda_*)}=\kappa_\lambda\theta^\frac{1}{\delta}_{z,2r}(w)\mathfrak{A}_r^{-1}\Longleftrightarrow g(\lambda_*)=\frac{\mathfrak{A}_r}{\kappa_\lambda\theta^{\delta^{-1}}_{z,2r}(w)}.
$$
As a result, it follows from this and \eqref{8-1-7} that
$$
\kappa^{\delta p/p^*_{\sigma_0}}_\lambda\theta^\frac{p}{p^*_{\sigma_0}}_{z,2r}(w)\le C_0\theta^\frac{p}{p^*_{\sigma_0}}_{z,2r}(w)+C_0\kappa^{\delta}_\lambda\theta_{z,2r}(w)\left(\frac{\mathfrak{A}_{2r}}{\mathfrak{A}_r}\right)
^\delta+C_0\kappa_\lambda \theta^{\delta^{-1}}_{z,2r}(w)\frac{r^\sigma\fint_{B_{2r}} \mathfrak{f}^+_{z,2r}(w;x)\,dx}{\mathfrak{A}_r}
$$
with $\mathfrak{A}_{2r}=\left(\fint_{B_{2r}}g(v)^{\delta}\,dx\right)^{\delta^{-1}}$. Now fix a $\kappa_\lambda\ge1$ such that $\kappa^{\delta p/p^*_{\sigma_0}}_\lambda\ge2C_0$. Then,
$$
\frac{1}{2}\kappa^{\delta p/p^*_{\sigma_0}}_\lambda\theta^\frac{p}{p^*_{\sigma_0}}_{z,2r}(w)\le C_0\kappa^{\delta}_\lambda\theta_{z,2r}(w)\left(\frac{\mathfrak{A}_{2r}}{\mathfrak{A}_r}\right)
^\delta+C_0\kappa_\lambda \theta^{\delta^{-1}}_{z,2r}(w)\frac{r^\sigma\fint_{B_{2r}} \mathfrak{f}^+_{z,2r}(w;x)\,dx}{\mathfrak{A}_r}
$$
and moreover
$$
\theta^\frac{p}{p^*_{\sigma_0}}_{z,2r}(w)\le C\theta_{z,2r}(w)\left(\frac{\mathfrak{A}_{2r}}{\mathfrak{A}_r}\right)
^\delta\vee  C\theta^{\delta^{-1}}_{z,2r}(w)\frac{r^\sigma\fint_{B_{2r}} \mathfrak{f}^+_{z,2r}(w;x)\,dx}{\mathfrak{A}_r}.
$$
That is,
\begin{align}\label{8-1-8}
\left(\fint_{B_{r}}g(v)^{\delta}\,dx\right)^{\delta^{-1}}\le C \theta^{\beta_1}_{z,2r}(w) \left(\fint_{B_{2r}}g(v)^{\delta}\,dx\right)^{\delta^{-1}}+C\theta^{\beta_2}_{z,2r}(w)r^\sigma\fint_{B_{2r}} \mathfrak{f}^+_{z,2r}(w;x)\,dx,
\end{align}
where $\beta_1,\beta_2$ are in Proposition \ref{pro8-1}, and $C>0$ depends only on \emph{structural data} and $\|u\|_{L^\infty(B_R(x_0))}$.

In the end, we need to justify
\begin{align}\label{8-1-9}
g_{z,r}\left(\frac{w_+}{r^\sigma}\right)\le Cg_{z,{2r}}\left(\frac{w_+}{(2r)^\sigma}\right)
\end{align}
for $C>0$ independent of $w,r$. In fact, recall $w_+=(u-k)_+\le\|u\|_{L^\infty(B_R(x_0))}$. For $s\le t$ ($\sigma=s$), owing to H\"older continuity of $a$ in \eqref{eq:a-regular} and $tq\le sp+\alpha$ in \eqref{t1},
\begin{align*}
r^{-(t-s)q}a^-_{z,r}\left(\frac{w_+}{r^\sigma}\right)^{q-1}&=r^{-(t-s)q}[a^-_{z,2r}+a^-_{z,r}-a^-_{z,2r}]\left(\frac{w_+}{r^s}\right)^{q-1} \\
&\le r^{-(t-s)q}a^-_{z,2r}\left(\frac{w_+}{r^s}\right)^{q-1}+4[a]_\alpha r^{\alpha-(t-s)q-s(q-p)}w_+^{q-p}\left(\frac{w_+}{r^s}\right)^{p-1} \\
&\le C\left(\left(\frac{w_+}{(2r)^s}\right)^{p-1}+(2r)^{-(t-s)q}a^-_{z,2r}\left(\frac{w_+}{(2r)
^s}\right)^{q-1}\right) \\
&=Cg_{z,2r}\left(\frac{w_+}{(2r)^\sigma}\right),
\end{align*}
where $C>0$ depends on $p,q,s,t,[a]_\alpha,\|u\|_{L^\infty(B_R(x_0))}$. Hence \eqref{8-1-9} is valid via the definition of $g_{z,r},g_{z,2r}$. For $s>t$, this case is similar and easier. Therefore, the desired result follows from \eqref{8-1-8} and \eqref{8-1-9}.
\end{proof}

Next, our purpose is to apply Proposition \ref{pro8-1} and perform an iteration scheme to establish an upper bound estimate (Proposition \ref{pro8-2}). Let us first lay out the setup of the iteration. Let $D\Subset B_R(x_0)$ be a ball, and $B_{4L}(z)\subset D$ with $0<L\le1$. Set for $j=0,1,2,\cdots$
$$
r_j:=2^{-j}L, \ \ B_j:=B_{r_j}(z), \ \ g_j:=g_{z,r_j}, \ \ w_j:=(u-l_j)_+
$$
and
\begin{equation}\label{i1}
l_{j+1}-l_j=r^\sigma_jg^{-1}_j\left(\frac{1}{\varepsilon}\left(\fint_{B_j}g^\delta_j \left(\frac{(u-l_j)_+}{r^\sigma_j} \right)\,dx \right)^\frac{1}{\delta} \right)
\end{equation}
with $l_0=0$. Here $0<\varepsilon<1$ is a number to be fixed. Observing
$$
g_j\left(\frac{l_{j+1}-l_j}{r^\sigma_j}\right)=\frac{1}{\varepsilon}\left(\fint_{B_j}g^\delta_j \left(\frac{(u-l_j)_+}{r^\sigma_j} \right)\,dx \right)^\frac{1}{\delta},
$$
we deduce
\begin{equation}\label{i2}
\frac{|B_j\cap \{u>l_{j+1}\}|}{|B_j|}=\fint_{B_j}\frac{g^\delta_j \big((l_{j+1}-l_j)/r^\sigma_j\big)}{g^\delta_j \big((l_{j+1}-l_j)/r^\sigma_j\big)}\ind_{\{u>l_{j+1}\}}\,dx\le \varepsilon^\delta.
\end{equation}
To implement the iteration procedure, we will apply Proposition \ref{pro8-1} with the level $k:=l_j$, the inner ball $B_j$ and outer ball $B_{j-1}$. Thus we can write
\begin{align*}%\label{i1}
\mathfrak{f}^+_{z,r_{j-1}}(w_j;x)&=\left(\int_{\R^n\setminus D}+\int_{D\setminus B_{j-1}}\right)\left[\frac{w_{j}^{p-1}(y)}{|y-z|^{n+sp}}+a(x,y)\frac{w_j^{q-1}(y)}{|y-z|^{n+tq}}\right]\,dy \\
&=:\mathfrak{f}^+_{z,D}(w_j;x)+\mathfrak{a}_j(x).
\end{align*}
Denote
\begin{equation}\label{i3}
Q:=\frac{\mathrm{diam}(D)}{L}>1 \quad\text{and}\quad  \mathcal I_D:=L^\sigma g^{-1}_0\left( \left(\fint_Dg^\delta_0 \left(\frac{u_+}{L^\sigma} \right)\,dx \right)^\frac{1}{\delta} \right).
\end{equation}

Now we are in a position to treat the integral over the annulus $\mathfrak{a}_j(x)$.

\begin{lemma}\label{lem8-5}
Let $0<\kappa\le \frac{1}{2}\min\left\{\frac{sp}{p-1},\frac{tq}{q-1}\right\}$ and \eqref{eq:a-regular}, \eqref{pq} hold. For $j\ge2$, there holds that
$$
r^\sigma_{j-1}g^{-1}_{j-1}\left(r^\sigma_{j-1}\fint_{B_{j-1}}\mathfrak{a}_j(x)\,dx\right)\le C\varepsilon^\frac{\delta}{q-1}\sum^j_{i=2}2^{-\kappa i}\big(l_{j-i+1}-l_{j-i})+CQ^\frac{n}{p-1}2^{-\kappa j} \mathcal I_D,
$$
where $C>0$ depends only on \emph{structural data} and $\|u\|_{L^\infty(B_{R}(x_0))}$. $Q$ and $ \mathcal I_D$ are given by \eqref{i3}.
\end{lemma}

\begin{proof}
We present the details for $s\le t$; the case $s>t$ is similar and even easier. Note $\sigma=s$ for $s\le t$. Decompose the integration domain of $\mathfrak{a}_j(x)$
$$
D\setminus B_{j-1}=(D\setminus B_0)\cup\bigcup^j_{i=2}\left(B_{j-i}\setminus B_{j-i+1}\right).
$$
For $y\in B_{j-i}\setminus B_{j-i+1}$, $2^{-1}r_{j-i}=r_{j-i+1}\le |y-z|<r_{j-i}$. In the case $s\le t$, $\eqref{eq:a-regular}_1$ gives
$$
a(x,y)=a^-_{z,r_{j-i}}+\big(a(x,y)-a^-_{z,r_{j-i}}\big)\le a^-_{z,r_{j-i}}+4[a]_\alpha r^\alpha_{j-i} \quad\text{for } x,y\in B_{j-i}.
$$
Then, for $x\in B_{j-1}$, we exploit $\eqref{t1}_1$, $r_{j-i}\le1$ and $w_j\le u_+\le \|u\|_{L^\infty(B_{R}(x_0))}=:M$ to get
\begin{align*}
\int_{B_{j-i}\setminus B_{j-i+1}}a(x,y)\frac{w_j^{q-1}(y)}{|y-z|^{n+tq}}\,dy&\le C\fint_{B_{j-i}}\big( a^-_{z,r_{j-i}}+ r^\alpha_{j-i}\big)\frac{w_j^{q-1}(y)}{r^{tq}_{j-i}}\,dy  \\
&=C\fint_{B_{j-i}} \left(a^-_{z,r_{j-i}}\frac{w_j^{q-1}(y)}{r^{tq}_{j-i}}+ r^{\alpha+sp-tq}_{j-i}w_j^{q-p}(y)\frac{w_j^{p-1}(y)}{r^{sp}_{j-i}}\right)\,dy  \\
&\le C\fint_{B_{j-i}}h_{z,r_{j-i}}(w_j(y))\,dy.
\end{align*}
%For the case $s>t$, we need to use the balance condition $tq\le sp$ and the boundedness of $a$. The result above still holds true.

Note the relation
\begin{equation}\label{8-5-0}
r^{-\sigma}g_{z,r}(\tau/r^\sigma)=r^{-sp}\tau^{p-1}+r^{-tq}a^-_{z,r}\tau^{q-1}=h_{z,r}(\tau)
\end{equation}
holds for both $\sigma=s$ and $\sigma=t$. From the last display, we further get
\begin{align}\label{8-5-1}
&\quad r^\sigma_{j-1}\fint_{B_{j-1}}\int_{B_{j-i}\setminus B_{j-i+1}}\left[\frac{w_{j}^{p-1}(y)}{|y-z|^{n+sp}}+a(x,y)\frac{w_j^{q-1}(y)}{|y-z|^{n+tq}}\right]\,dy  \notag\\
&\le Cr^\sigma_{j-1}\fint_{B_{j-i}}\left(\frac{w_{j}^{p-1}(y)}{r^{sp}_{j-i}}+ a^-_{z,r_{j-i}}\frac{w_j^{q-1}(y)}{r^{tq}_{j-i}}\right)\,dy \notag\\
&=C2^{-i\sigma}\fint_{B_{j-i}}g_{z,r_{j-i}}\left(\frac{w_j}{r^\sigma_{j-i}}\right)\,dy,
\end{align}
where we used $r_{j-1}/r_{j-i}=2^{1-i}$. Moreover, by $l_{j-i}\le l_{j-i+1}\le l_j$,
$$
(u-l_j)_+\le(u-l_{j-i})_+ \quad\text{and}\quad B_{j-i}\cap \{u>l_{j}\}\subset B_{j-i}\cap \{u>l_{j-i+1}\}.
$$
Hence, via \eqref{i1} and \eqref{i2},
\begin{align}\label{8-5-2}
\fint_{B_{j-i}}g_{z,r_{j-i}}\left(\frac{w_j}{r^\sigma_{j-i}}\right)\,dy&\le \left(\fint_{B_{j-i}}g_{z,r_{j-i}}\left(\frac{w_{j-i}}{r^\sigma_{j-i}}\right)\,dy\right)^\frac{1}{\delta}\left(\frac{|B_{j-i}\cap \{u>l_{j}\}|}{|B_{j-i}|}\right)^{1-\frac{1}{\delta}}  \notag\\
&\le \varepsilon g_{j-i}\left(\frac{l_{j-i+1}-l_{j-i}}{r^\sigma_{j-i}}\right)\varepsilon^{\delta\left(1-\frac{1}{\delta}\right)}  \nonumber\\
&= \varepsilon^\delta g_{j-i}\left(\frac{l_{j-i+1}-l_{j-i}}{r^\sigma_{j-i}}\right).
\end{align}
Combining \eqref{8-5-1} and \eqref{8-5-2} and summing, we have
\begin{align}\label{8-5-3}
&\quad C\varepsilon^\delta \sum^j_{i=2}2^{-i\sigma}g_{j-i}\left(\frac{l_{j-i+1}-l_{j-i}}{r^\sigma_{j-i}}\right) \notag\\
&=C\varepsilon^\delta \sum^j_{i=2}\left(2^{-spi}\left(\frac{l_{j-i+1}-l_{j-i}}{r^\sigma_{j-1}}\right)^{p-1}+ 2^{-tqi}a^-_{z,r_{j-i}}r^{-(t-s)q}_{j-1}\left(\frac{l_{j-i+1}-l_{j-i}}{r^\sigma_{j-1}}\right)^{q-1}\right)  \notag\\
&\le C\varepsilon^\delta \left[\left(\frac{\sum^j_{i=2}2^{-\kappa i}(l_{j-i+1}-l_{j-i})}{r^\sigma_{j-1}}\right)^{p-1}+
a^-_{z,r_{j-1}}r^{-(t-s)q}_{j-1}\left(\frac{\sum^j_{i=2}2^{-\kappa i}(l_{j-i+1}-l_{j-i})}{r^\sigma_{j-1}}\right)^{q-1}\right]  \notag\\
&=C\varepsilon^\delta  g_{j-1}\left(\frac{\sum^j_{i=2}2^{-\kappa i}(l_{j-i+1}-l_{j-i})}{r^\sigma_{j-1}}\right)
\end{align}
where we utilized the facts $a^-_{z,r_{j-i}}\le a^-_{z,r_{j-1}}, r_{j-i}=2^{i-1}r_{j-1}$ and, by the choice of $\kappa\le \frac{sp}{2(p-1)}$,
\begin{align*}
\sum^j_{i=2}2^{-spi}(l_{j-i+1}-l_{j-i})^{p-1}&=\sum^j_{i=2}2^{-[sp-\kappa(p-1)]i}[2^{-\kappa i}(l_{j-i+1}-l_{j-i})]^{p-1} \\
&\le\sum^j_{i=2}2^{-[sp-\kappa(p-1)]i}\left[\sum^j_{k=2}2^{-\kappa k}(l_{j-k+1}-l_{j-k})\right]^{p-1} \\
&\le \left[\sum^j_{i=2}2^{-\kappa i}(l_{j-i+1}-l_{j-i})\right]^{p-1}.
\end{align*}

Finally, let us consider the integral over $D\setminus B_0$. For the $p$-term,
\begin{align*}
\int_{D\setminus B_0}\frac{w_{j}^{p-1}(y)}{|y-z|^{n+sp}}\,dy&\le \int_{D}\frac{u_+^{p-1}(y)}{L^{n+sp}}\,dy \\
&\le C\left(\frac{\mathrm{diam}(D)}{L}\right)^nL^{-sp}\fint_{D}u_+^{p-1}\,dy\le CQ^nL^{-sp}\left(\fint_{D}u_+^{(p-1)\delta}\,dy\right)^\frac{1}{\delta}.
\end{align*}
For $x\in B_{j-1},y\in D\setminus B_0$, in view of \eqref{eq:a-regular} we have
$$
a(x,y)=a^-_{z,L}+\big(a(x,y)-a^-_{z,L}\big)\le a^-_{z,L}+[a]_\alpha \big(L^\alpha+2|y-z|^\alpha\big)\le a^-_{z,L}+3[a]_\alpha |y-z|^\alpha.
$$
Thereby, owing to \eqref{t1},
$$
|y-z|^\alpha\frac{w_{j}^{q-1}(y)}{|y-z|^{n+tq}}\le M^{q-p}|y-z|^{\alpha+sp-tq} \frac{w_{j}^{p-1}(y)}{|y-z|^{n+sp}}\le2^{\alpha+sp-tq} M^{q-p} \frac{w_{j}^{p-1}(y)}{|y-z|^{n+sp}}.
$$
It follows that
\begin{align*}
\int_{D\setminus B_0}a(x,y)\frac{w_{j}^{q-1}(y)}{|y-z|^{n+tq}}\,dy&\le \int_{D\setminus B_0}a^-_{z,L}\frac{w_{j}^{q-1}(y)}{|y-z|^{n+tq}}\,dy   +C\int_{D\setminus B_0}\frac{w_{j}^{p-1}(y)}{|y-z|^{n+sp}}\,dy \\
&\le CQ^n\left[L^{-sp}\left(\fint_{D}u_+^{(p-1)\delta}\,dy\right)^\frac{1}{\delta}+L^{-tq}\left(\fint_{D}(a^-_{z,L})^\delta u_+^{(q-1)\delta}\,dy\right)^\frac{1}{\delta}\right].
\end{align*}
Furthermore, recalling $g_0=g_{z,L}$ and the definition of $\mathcal I_D$, we obtain
\begin{align*}
&\quad r^\sigma_{j-1}\fint_{B_{j-1}}\int_{D\setminus B_0}\bigg(\frac{w_{j}^{p-1}(y)}{|y-z|^{n+sp}}+a(x,y)
\frac{w_{j}^{q-1}(y)}{|y-z|^{n+tq}}\bigg)\,dydx  \\
&\le CQ^nr^\sigma_{j-1}\left[L^{-\sigma}\left(\fint_{D}\left(\frac{u_+}{L^\sigma}\right)^{(p-1)\delta}\,dy\right)^\frac{1}{\delta}+
L^{-(t-s)q-\sigma}\left(\fint_{D}(a^-_{z,L})^\delta \left(\frac{u_+}{L^\sigma}\right)^{(q-1)\delta}\,dy\right)^\frac{1}{\delta}\right]  \\
&\le CQ^n\left(\frac{r_{j-1}}{L}\right)^\sigma\left(\fint_{D} g^\delta_{z,L}\left(\frac{u_+}{L^\sigma}\right)\,dy\right)^\frac{1}{\delta}  \\
&\le CQ^n\left(\frac{r_{j-1}}{L}\right)^\sigma g_0\left(\frac{\mathcal I_D}{L^\sigma}\right).
\end{align*}
By \eqref{8-5-0}, $a^-_{z,L}\le a^-_{z,r_{j-1}}$ and the choice of $\kappa$, we derive
\begin{align*}
\left(\frac{r_{j-1}}{L}\right)^\sigma g_0\left(\frac{\mathcal I_D}{L^\sigma}\right)&=\left(\frac{r_{j-1}}{L}\right)^{sp}r_{j-1}^{\sigma-sp} \mathcal I_D^{p-1}+a^-_{z,L}\left(\frac{r_{j-1}}{L}\right)^{tq}r_{j-1}^{\sigma-tq} \mathcal I_D^{q-1}  \\
&\le C\left[ r_{j-1}^{\sigma-sp} \big(2^{-\kappa j}\mathcal I_D\big)^{p-1}+a^-_{z,r_{j-1}}r_{j-1}^{\sigma-tq} \big(2^{-\kappa j}\mathcal I_D\big)^{q-1} \right]
=Cg_{j-1}\left(\frac{2^{-\kappa j}\mathcal I_D}{r_{j-1}^\sigma}\right).
\end{align*}
Namely,
\begin{equation}\label{8-5-4}
r^\sigma_{j-1}\fint_{B_{j-1}}\int_{D\setminus B_0}\bigg(\frac{w_{j}^{p-1}(y)}{|y-z|^{n+sp}}+a(x,y)\frac{w_{j}^{q-1}(y)}{|y-z|^{n+tq}}\bigg)\,dydx
\le CQ^ng_{j-1}\left(\frac{2^{-\kappa j}\mathcal I_D}{r_{j-1}^\sigma}\right).
\end{equation}

In summary, merging \eqref{8-5-3} and \eqref{8-5-4} gives
\begin{equation}\label{8-5-5}
r^\sigma_{j-1}\fint_{B_{j-1}}\mathfrak{a}_j(x)\,dx \le C\varepsilon^\delta  g_{j-1}\left(\sum^j_{i=2}\frac{2^{-\kappa i}(l_{j-i+1}-l_{j-i})}{r^\sigma_{j-1}}\right)+CQ^ng_{j-1}\left(\frac{2^{-\kappa j}\mathcal I_D}{r_{j-1}^\sigma}\right).
\end{equation}
Now applying the inverse function $g^{-1}_{j-1}$ to both sides of \eqref{8-5-5}, we may justify the desired result.
\end{proof}

Next, combining Lemma \ref{lem8-5} and Proposition \ref{pro8-1}, we are ready to establish a crucial recursive inequality indicating the pointwise estimate. Let
\begin{equation}\label{dj}
d^D_{j}(z):=h^{-1}_{z,r_{j}}\left(\fint_{B_{j}}\mathfrak{f}^+_{z,D}(u;x)\,dx\right).
\end{equation}

\begin{lemma}\label{lem8-6}
Let $0<\varepsilon<1$ and \eqref{eq:a-regular}, \eqref{pq} be in force. For $j\ge1$, there holds that
$$
l_{j+1}-l_j\le C\varepsilon^{\eta_1}(l_{j}-l_{j-1})+C\varepsilon^{\eta_2}\sum^j_{i=2}2^{-\kappa i}(l_{j-i+1}-l_{j-i})+C_\varepsilon d_{j-1}^D(z)+C_\varepsilon Q^\frac{n}{p-1}2^{-\kappa j} \mathcal I_D,
$$
with $\eta_1=\frac{\delta\beta_1}{q-1}$ and $\eta_2=\frac{\delta(1-p/p^*_{\sigma_0})}{q-1}$. Here $C>0$ depends only on \emph{structural data} and $\|u\|_{L^\infty(B_{R}(x_0))}$; $C_\varepsilon>0$ also depends on $\varepsilon$. $Q$ and $ \mathcal I_D$ are given by \eqref{i3}.
\end{lemma}

\begin{proof}
Let the iteration setting be presented as that before Lemma \ref{lem8-5}. We apply Proposition \ref{pro8-1} with $w_+:=w_j=(u-l_j)_+$,
$B_r(z):=B_j$ and $B_{2r}(z):=B_{j-1}$, and then obtain
\begin{equation}\label{8-6-1}
A_j(w_j)\le C\theta_{j-1}^{\beta_1}(w_j)A_{j-1}(w_j)+C\theta_{j-1}^{\beta_2}(w_j)r_{j-1}^\sigma
\fint_{B_{j-1}}\mathfrak{f}^+_{z,r_{j-1}}(w_j;x)\,dx,
\end{equation}
where
\[
A_j(w_j)=\left(\fint_{B_j}g_j^\delta\left(\frac{w_j}{r_j^\sigma}\right)\,dx\right)^{\frac1\delta}
\quad\text{and}\quad
\theta_{j-1}(w_j)=\frac{|B_{j-1}\cap\{w_j>0\}|}{|B_{j-1}|}.
\]
Through $w_j=(u-l_j)_+$ and \eqref{i2}, we directly get $\theta_{j-1}(w_j)\le\varepsilon^\delta$. Moreover,
from \eqref{i1} and $l_j\ge l_{j-1}$,
\[
A_{j-1}(w_j)\le A_{j-1}((u-l_{j-1})_+)=\varepsilon g_{j-1}\left(\frac{l_j-l_{j-1}}{r_{j-1}^\sigma}\right).
\]
Now for simplicity, $\Delta_{j-1}:=l_j-l_{j-1}$. As a consequence, \eqref{8-6-1} turns into
\begin{align}\label{8-6-2}
g_j\left(\frac{\Delta_j}{r_j^\sigma}\right)
&\le C\varepsilon^{\delta\beta_1}g_{j-1}\left(\frac{\Delta_{j-1}}{r_{j-1}^\sigma}\right)
+C\varepsilon^{\delta\beta_2-1}r_{j-1}^\sigma\fint_{B_{j-1}}\mathfrak{f}^+_{z,r_{j-1}}(w_j;x)\,dx   \notag\\
&=C\varepsilon^{\delta\beta_1}g_{j-1}\left(\frac{\Delta_{j-1}}{r_{j-1}^\sigma}\right)
+C\varepsilon^{\delta\beta_2-1}r_{j-1}^\sigma\left(\fint_{B_{j-1}}\mathfrak{f}^+_{z,D}(w_j;x)\,dx+\fint_{B_{j-1}}\mathfrak{a}_j(x)\,dx\right)   \notag\\
&\le C\varepsilon^{\delta\beta_1}g_{j-1}\left(\frac{\Delta_{j-1}}{r_{j-1}^\sigma}\right)
+C\varepsilon^{\delta\beta_2-1}r_{j-1}^\sigma\fint_{B_{j-1}}\mathfrak{f}^+_{z,D}(u;x)\,dx    \notag\\
&\quad+C\varepsilon^{\delta+\delta\beta_2-1}g_{j-1}\left(\sum_{i=2}^{j}\frac{2^{-\kappa i}\Delta_{j-i}}{r_{j-1}^\sigma}\right)
+C\varepsilon^{\delta\beta_2-1}Q^ng_{j-1}\left(\frac{2^{-\kappa j}\mathcal I_D}{r_{j-1}^\sigma}\right),
\end{align}
where we exploited $w_j\le u_+$ and \eqref{8-5-5}.

Notice that $r_j\le r_{j-1}$ indicates $a^-_{z,r_{j-1}}\le a^-_{z,r_j}$ and further by \eqref{8-5-0}
\begin{equation}\label{8-6-3}
g_{j-1}\left(\tau/r_{j-1}^\sigma\right)\le g_j\left(\tau/r_j^\sigma\right) \quad\text{for }\tau\ge0.
\end{equation}
Then \eqref{8-6-3} gives
\begin{equation}\label{8-6-4}
r_j^\sigma g_j^{-1}(T)\le r_{j-1}^\sigma g_{j-1}^{-1}(T)  \quad\text{for any } T\ge0.
\end{equation}
It yields from \eqref{8-6-2}, \eqref{8-6-3} that
\begin{align}\label{8-6-5}
g_j\left(\frac{\Delta_j}{r_j^\sigma}\right)&\le C\varepsilon^{\delta\beta_1}g_j\left(\frac{\Delta_{j-1}}{r_j^\sigma}\right)
+C\varepsilon^{\delta\beta_2-1}r_{j-1}^\sigma\fint_{B_{j-1}}\mathfrak{f}^+_{z,D}(u;x)\,dx \notag\\
&\quad+C\varepsilon^{\delta+\delta\beta_2-1}g_j\left(\sum_{i=2}^{j}\frac{2^{-\kappa i}\Delta_{j-i}}{r_j^\sigma}\right)
+C Q^n\varepsilon^{\delta\beta_2-1}g_j\left(\frac{2^{-\kappa j}\mathcal I_D}{r_j^\sigma}\right).
\end{align}
Observe
\[
\delta\beta_2+\delta-1=\delta\left(\frac1\delta-\frac{p}{p^*_{\sigma_0}}\right)+\delta-1
=\delta\left(1-\frac{p}{p^*_{\sigma_0}}\right)>0     \quad\text{and}\quad    \delta\beta_2-1<0.
\]
Taking $g_j^{-1}$ on both sides of \eqref{8-6-5}, and recalling \eqref{8-6-4}, $\varepsilon\in(0,1)$, $Q\ge1$, we arrive at
\begin{align}\label{8-6-6}
\Delta_j&\le C\varepsilon^{\frac{\delta\beta_1}{q-1}}\Delta_{j-1}+C\varepsilon^{\frac{\delta\beta_2-1}{p-1}}r_{j-1}^\sigma
g_{j-1}^{-1}\left(r_{j-1}^\sigma\fint_{B_{j-1}}\mathfrak{f}^+_{z,D}(u;x)\,dx\right)     \notag\\
&\quad+C\varepsilon^{\frac{\delta+\delta\beta_2-1}{q-1}}\sum_{i=2}^{j}2^{-\kappa i}\Delta_{j-i}
+C Q^{\frac{n}{p-1}}\varepsilon^{\frac{\delta\beta_2-1}{p-1}}2^{-\kappa j}\mathcal I_D.
\end{align}
Moreover, we have
\begin{align}\label{8-6-7}
 r_{j-1}^\sigma g_{j-1}^{-1}\left(r_{j-1}^\sigma\fint_{B_{j-1}}\mathfrak{f}^+_{z,D}(u;x)\,dx\right)  =h^{-1}_{z,r_{j-1}}\left(\fint_{B_{j-1}}\mathfrak{f}^+_{z,D}(u;x)\,dx\right)=d^D_{j-1}(z),
\end{align}
since $h_{z,r}(\tau)=r^{-\sigma}g_{z,r}(\tau/r^\sigma)$ and if $r_{j-1}^\sigma g^{-1}_{j-1}(r_{j-1}^\sigma\tau)=A$, then
\[
\tau=r_{j-1}^{-\sigma}g_{j-1}\left(\frac{A}{r_{j-1}^\sigma}\right)
=h_{z,r_{j-1}}(A).
\]
Finally, the desired result follows from \eqref{8-6-6} and \eqref{8-6-7}. %For $j=1$, the sum term in Lemma \ref{lem8-6} is empty.
\end{proof}

With the help of Lemma \ref{lem8-6}, we can show the following pointwise estimate.

\begin{proposition}\label{pro8-2}
Let $d^D_j(z)$ be as in \eqref{dj}. Let us assume that we are in the setting of Lemma \ref{lem8-6}. Then at every Lebesgue point $z$ we have
$$
u_+(z)\le CQ^\frac{n}{p-1}\mathcal I_D+C\sum^\infty_{j=0}d^D_j(z),
$$
where $C>0$ depends only upon \emph{structural data} and $\|u\|_{L^\infty(B_{R}(x_0))}$. Here $Q$ and $ \mathcal I_D$ are given by \eqref{i3}.
\end{proposition}

\begin{proof}
The inequality in Lemma \ref{lem8-6} implies, for any $N\ge2$,
\begin{align*}
l_N&=l_1+\sum^{N-1}_{j=1}(l_{j+1}-l_j)\\
&\le l_1+C\varepsilon^{\eta_1}l_{N-1}+C\varepsilon^{\eta_2}\sum^{N-1}_{j=1}\sum^j_{i=2}2^{-\kappa i}(l_{j-i+1}-l_{j-i})   \\
&\quad+C_\varepsilon \sum^{N-1}_{j=1} d_{j-1}^D(z)+C_\varepsilon Q^\frac{n}{p-1}\mathcal I_D\sum^{N-1}_{j=1}2^{-\kappa j}
\end{align*}
with $\eta_1,\eta_2>0$. Exchanging the sum order derives
\[
\sum_{j=1}^{N-1}\sum_{i=2}^{j}2^{-\kappa i}(l_{j-i+1}-l_{j-i})\le C l_N.
\]
Then we have
\[
l_N\le l_1+C\big(\varepsilon^{\eta_1}+\varepsilon^{\eta_2}\big)l_N+C_\varepsilon\left(Q^{\frac{n}{p-1}}\mathcal I_D+\sum_{j=1}^{N-1}d_{j-1}^{D}(z)\right)
\]
with $C,C_\varepsilon>0$ independent of $N$. Taking small $\varepsilon\in(0,1)$ satisfies $C\big(\varepsilon^{\eta_1}+\varepsilon^{\eta_2}\big)\le\frac1 2$. Thus,
\[
l_N\le 2l_1+C\left(Q^{\frac{n}{p-1}}\mathcal I_D+\sum_{j=1}^{N-1}d_{j-1}^{D}(z)\right).
\]
Observe that $r_0=L$, $B_L(z)\subset D$ and then
\begin{align*}
l_1&=L^\sigma g_0^{-1}\left(\frac1\varepsilon
\left(\fint_{B_L(z)} g_0^\delta\left(\frac{u_+}{L^\sigma}\right)\,dx\right)^{\frac1\delta}\right) \\
%&\le CL^\sigma g_0^{-1}\left(\left(\fint_{B_L(z)} g_0^\delta\left(\frac{u_+}{L^\sigma}\right)\,dx\right)^{\frac1\delta}\right)\\
&\le CL^\sigma g_0^{-1}\left(
\left(\frac{|D|}{|B_L|}\fint_D g_0^\delta\left(\frac{u_+}{L^\sigma}\right)\,dx\right)^{\frac1\delta}\right)  \\
&\le C\left(\frac{\mathrm{diam}(D)}{L}\right)^{\frac{n}{\delta(p-1)}}L^\sigma
 g_0^{-1}\left(\left(\fint_D g_0^\delta\left(\frac{u_+}{L^\sigma}\right)\,dx\right)^{\frac1\delta}\right)
\le CQ^{\frac{n}{p-1}}\mathcal I_D,
\end{align*}
where we used $Q\ge1$ and $\delta>1$. That is,
\[
l_N\le C\left(Q^{\frac{n}{p-1}}\mathcal I_D+\sum_{j=0}^{\infty}d_j^D(z)\right).
\]
From \eqref{i2} with $\varepsilon<1$, we know $\inf_{B_{N+1}}u\le l_N$. By sending $N\to\infty$, we deduce the expected result.
\end{proof}

Now with Proposition \ref{pro8-2} and Lemma \ref{lem:hole-filling} at hand, we shall show the supremum estimate with Wolff potential in Theorem \ref{thmw}.

\begin{proof}[\textbf{Proof of Theorem \ref{thmw}}]
 Fix a reference ball $B_{2R}(x_0)$, and set
\[
R \le\rho<r\le\frac{3R}{2}   \quad\text{and}\quad    L=\frac{r-\rho}{256}.  %\;\textcolor{red}{(16)}.
\]
Let $z\in B_\rho(x_0)$ and $D:=B_r(x_0)$. Then $B_{4L}(z)\subset D$ and Proposition \ref{pro8-2} applies. At this time, the quantity $Q$ in Proposition \ref{pro8-2} is $Q=\frac{2r}{L}=\frac{512r}{r-\rho}>1$.

\smallskip

\noindent \textbf{Step 1.} We first transform
\[
\sum_{j=0}^{\infty}d_j^D(z)=\sum_{j=0}^{\infty}h_{z,r_j}^{-1}\left(\fint_{B_j}\mathfrak{f}^+_{z,B_r(x_0)}(u;x)\,dx\right)
\]
into Wolff potential with $B_j:=B_{r_j}(z)=B_{2^{-j}L}(z)$. For $y\notin B_r(x_0)$ and $z\in B_\rho(x_0)$,
\[
|y-z|\ge r-\rho   \quad\text{and}\quad   |y-x_0|\le\frac{2R}{r-\rho}|y-z|.
\]
Thus,
$$
\frac{1}{|y-z|^{n+\alpha}}\le\left(\frac{2R}{r-\rho}\right)^{n+\alpha}\frac{1}{|y-x_0|^{n+\alpha}}   \quad\text{for } \alpha\in\{sp,tq\}.
$$
and further
\begin{align}\label{8-7-1}
\mathfrak{f}^+_{z,B_r(x_0)}(u;x)&=\int_{B_r^c(x_0)}\left[\frac{u_+^{p-1}(y)}{|y-z|^{n+sp}}
+a(x,y)\frac{u_+^{q-1}(y)}{|y-z|^{n+tq}}\right]\,dy   \notag\\
&\le C\left(\frac{R}{r-\rho}\right)^{m_0}\int_{B_{R}^c(x_0)}\left[\frac{u_+^{p-1}(y)}{|y-x_0|^{n+sp}}
+a(x,y)\frac{u_+^{q-1}(y)}{|y-x_0|^{n+tq}}\right]\,dy    \notag\\
&=C\left(\frac{R}{r-\rho}\right)^{m_0}\mathfrak{f}_{R}(u_+;x),
\end{align}
where $m_0=n+\max\{sp,tq\}$.

According to \eqref{8-7-1} and the definition of $d_j^{B_r(x_0)}(z)$, it holds that
\begin{align*}
d_j^{B_r(x_0)}(z)&\le h_{z,r_j}^{-1}\left(C\left(\frac R{r-\rho}\right)^{m_0}\fint_{B_j}\mathfrak{f}_{R}(u_+;x)\,dx\right)    \\
&\le C\left(\frac R{r-\rho}\right)^{\frac{m_0}{p-1}}h_{z,r_j}^{-1}\left(\fint_{B_j}\mathfrak{f}_{ R}(u_+;x)\,dx\right).
\end{align*}
For $j\ge0$ and $\varrho\in[r_j,2r_j]=[r_j,r_{j-1}]$, there holds that $a^-_{z,r_j}\ge a^-_{z,\varrho}$ and then
\[
h_{z,r_j}(\tau)\ge \frac{\tau^{p-1}}{(\varrho/2)^{sp}}+a^-_{z,\varrho}\frac{\tau^{q-1}}{(\varrho/2)^{tq}}\ge2^{\min\{sp,tq\}} h_{z,\varrho}(\tau),
\]
as well as
\[
 \fint_{B_j}f\,dx\le\frac{|B_\varrho|}{|B_j|}\fint_{B_\varrho(z)}f\,dx \le2^n\fint_{B_\varrho(z)}f\,dx
\]
with a function $f\ge0$. Here let $r_{-1}=2L$. %Recall $h^{-1}(b\tau)\ge b^{\frac1{p-1}}h^{-1}(\tau)$ for $0<b\le1$.
Hence, we get
\[
h_{z,r_j}^{-1}\left(\fint_{B_j}f\,dx\right)\le Ch_{z,\varrho}^{-1}\left(\fint_{B_j}f\,dx\right)\le Ch_{z,\varrho}^{-1}\left(\fint_{B_\varrho(z)}f\,dx\right)
\]
and further
\[
h_{z,r_j}^{-1}\left(\fint_{B_j}f\,dx\right)\le C
\int^{r_{j-1}}_{r_j}h_{z,\varrho}^{-1}\left(\fint_{B_\varrho(z)}f\,dx\right)\frac{d\varrho}{\varrho}.
\]
As a result,
\begin{align*}
\sum_{j=0}^{\infty}d_j^{B_r(x_0)}(z) &\le C\left(\frac R{r-\rho}\right)^{\frac{m_0}{p-1}}
\int^{2L}_0h_{z,\varrho}^{-1}\left(\fint_{B_\varrho(z)}\mathfrak{f}_{R}(u_+;x)\,dx\right)\frac{d\varrho}{\varrho}  \\
&\le C\left(\frac R{r-\rho}\right)^{\frac{m_0}{p-1}}
\int^{\frac R{256}}_0h_{z,\varrho}^{-1}\left(\fint_{B_\varrho(z)}\mathfrak{f}_{R}(u_+;x)\,dx\right)\frac{d\varrho}{\varrho}  \\
&\le C\left(\frac R{r-\rho}\right)^{\frac{m_0}{p-1}} \sup_{z\in B_{3R/2}(x_0)}\mathbf W^{\mathfrak{f}_{R}(u_+)}(z,R/256)=:C\left(\frac R{r-\rho}\right)^{\frac{m_0}{p-1}}\mathcal{T}_w,
\end{align*}
where $2L=\frac{r-\rho}{128}<\frac{R}{256}$.

\smallskip

\noindent\textbf{Step 2.} Let us deal with $\mathcal I_D=L^\sigma g_0^{-1}\left(\left(\fint_{B_r(x_0)}
g_0^\delta(u_+/L^\sigma)\,dx\right)^{\frac1\delta}\right)$. Here $g_0=g_{z,r_0}=g_{z,L}$. Minkowski's inequality gives % in a similar way to Lemma \ref{lem:modular-interpolation}
\begin{align*}
\left(\fint_D g_0^\delta\left(\frac{u_+}{L^\sigma}\right)\,dx\right)^{\frac1\delta}
&\le a_p L^{-\sigma(p-1)}\left(\fint_D u_+^{\delta(p-1)}\,dx\right)^{\frac{p-1}{\delta(p-1)}}
+a_q L^{-\sigma(q-1)}\left(\fint_D u_+^{\delta(q-1)}\,dx\right)^{\frac{q-1}{\delta(q-1)}}  \\
&\le g_0\left(L^{-\sigma}\left[\left(\fint_Du_+^{\delta(p-1)}\,dx\right)^{\frac1{\delta(p-1)}}
+\left(\fint_Du_+^{\delta(q-1)}\,dx\right)^{\frac1{\delta(q-1)}}\right]\right),
\end{align*}
where $a_p>0,a_q\ge0$ are just the abbreviation of constant coefficients of $g_0$. Set $\beta\in\{(p-1)\delta,(q-1)\delta\}$. For any $\ell>0$, if $\beta\le \ell$, we get
\[
\left(\fint_Du_+^\beta\right)^{\frac1\beta}\le\left(\fint_Du_+^\ell\right)^{\frac1\ell}.
\]
If $\beta>\ell$, utilizing the boundedness of $u$ and Young's inequality derives
\begin{align*}
\left(\fint_Du_+^\beta\right)^{\frac1\beta}
\le\|u\|_{L^\infty(B_r(x_0))}^{1-\frac \ell\beta}\left(\fint_Du_+^\ell\right)^{\frac1\beta}  \le\frac\varepsilon2\|u_+\|_{L^\infty(B_r(x_0))}+C\varepsilon^{-\frac{\beta-\ell}{\ell}}\left(\fint_Du_+^\ell\right)^{\frac1\ell}.
\end{align*}
for any $0<\varepsilon\le1$.

At this stage, there holds
\[
\left(\fint_{B_r(x_0)} g_0^\delta\left(\frac{u_+}{L^\sigma}\right)\,dx\right)^{\frac1\delta}
\le g_0\left(L^{-\sigma}\left[\varepsilon\|u_+\|_{L^\infty(B_r(x_0))}
+C(\varepsilon^{-\mu}+1)\left(\fint_{B_r(x_0)}u_+^\ell\,dx\right)^{\frac1\ell}\right]\right),
\]
which together with $\frac R2\le r\le R$ directly implies
\begin{align*}
L^\sigma g_0^{-1}\left(\left(\fint_{B_r(x_0)} g_0^\delta\left(\frac{u_+}{L^\sigma}\right)\,dx\right)^{\frac1\delta}\right)
\le\varepsilon\|u_+\|_{L^\infty(B_r(x_0))}
+C(1+\varepsilon^{-\mu})\left(\fint_{B_{2R}(x_0)}u_+^\ell\,dx\right)^{\frac1\ell},
\end{align*}
where $\mu=\max\left\{\frac{(p-\ell)\delta-\ell}{\ell},\frac{(q-\ell)\delta-\ell}{\ell}\right\}$ and $C>0$ depends only on $\ell,n,p,q$.

\smallskip

\noindent\textbf{Step 3.} With the help of Lemma \ref{lem:hole-filling} (hole-filling lemma), we conclude the sup-estimate with Wolff potential. Combining the results obtained in Steps 1-2 with Proposition \ref{pro8-2}, for any $z\in B_\rho(x_0)\subset B_{\frac{3R}2}(x_0)$. We get
\begin{align*}
u_+(z)&\le C\left(\frac R{r-\rho}\right)^{\frac n{p-1}}\left[\varepsilon\|u_+\|_{L^\infty(B_r(x_0))} +C_\varepsilon\left(\fint_{B_{2R}(x_0)}u_+^\ell\,dx\right)^{\frac1\ell}\right]+C\left(\frac R{r-\rho}\right)^{\frac{m_0}{p-1}}\mathcal T_w   \\
&\le C\left(\frac R{r-\rho}\right)^{\frac{m_0}{p-1}}\left[\varepsilon\|u_+\|_{L^\infty(B_r(x_0))}
+C_\varepsilon\left(\fint_{B_{2R}(x_0)}u_+^\ell\,dx\right)^{\frac1\ell}+\mathcal T_w\right].
\end{align*}
Now take $\varepsilon=\frac1{2C}\left(\frac R{r-\rho}\right)^{-\frac{m_0}{p-1}}\in(0,1)$ and set $\phi(\tau)=\|u_+\|_{L^\infty(B_\tau(x_0))}$. The last inequality becomes
\[
\phi(\rho)\le\frac12\phi(r)+C\left(\frac R{r-\rho}\right)^{\frac{m_0(1+\mu)}{p-1}}\left[\left(\fint_{B_{2R}(x_0)}u_+^\ell\,dx\right)^{\frac1\ell}+\mathcal  T_w\right].
\]
Finally, Lemma \ref{lem:hole-filling} implies
\[
\phi\left(R\right)\le C\left[\left(\fint_{B_{2R}(x_0)}u_+^\ell\,dx\right)^{\frac1\ell}+\mathcal T_w\right],
\]
which is \eqref{sw}. Here $C>0$ depends only on \emph{structural data} and $\ell,\|u\|_{L^\infty(B_{2R}(x_0))}$.
\end{proof}

\smallskip

Finally, we end this section by giving the proof of Remark \ref{1.9}.

\begin{proof}[\textbf{Proof of Remark \ref{1.9}}]
For any $z\in B_\frac{3R}{2}(x_0)$ and $0<r<\frac{R}{256}$,
\begin{align*}
\fint_{B_r(z)}f\,dx&\lesssim\left(\frac{R}{r}\right)^\frac{n}{\gamma}\left(\fint_{B_{R/256}(z)}f^\gamma\,dx\right)^\frac{1}{\gamma} \\
&\lesssim\left(\frac{R}{r}\right)^\frac{n}{\gamma}\left(\fint_{B_{2R}(x_0)}f^\gamma\,dx\right)^\frac{1}{\gamma}=:\left(\frac{R}{r}\right)^
\frac{n}{\gamma}M_\gamma
\end{align*}
with $f(x):=\mathfrak{f}_{R}(|u|;x)$, and then
\begin{align*}
h^{-1}_{R,r}\left(\fint_{B_r(z)}f\,dx\right)&\le Ch^{-1}_{R,r}\left(\left(\frac{R}{r}\right)^
\frac{n}{\gamma}M_\gamma\right) \\
&\asymp\min\left\{\left(r^{sp}\left(\frac{R}{r}\right)^\frac{n}{\gamma}M_\gamma\right)^\frac{1}{p-1}, \left(\frac{r^{tq}}{a^-_R}\left(\frac{R}{r}\right)^\frac{n}{\gamma}M_\gamma\right)^\frac{1}{q-1}\right\} \\
&=\min\left\{(R^{sp}M_\gamma)^\frac{1}{p-1}\left(\frac{r}{R}\right)^\frac{sp-n/\gamma}{p-1}, \left(\frac{R^{tq}}{a^-_R}M_\gamma\right)^\frac{1}{q-1}\left(\frac{R}{r}\right)^\frac{tq-n/\gamma}{q-1}\right\},
\end{align*}
where
\begin{equation*}\label{hR}
 h_{R,r}(\tau):=\frac{\tau^{p-1}}{r^{sp}}+a_R^-\frac{\tau^{q-1}}{r^{tq}}  \quad\text{with } a_R^-=a_{x_0,2R}^-.
\end{equation*}
Thus, by $sp-\frac{n}{\gamma},tq-\frac{n}{\gamma}>0$ and $B_r(z)\subset B_{2R}(x_0)$,
\begin{align*}
\mathbf W^{\mathfrak{f}_{R}(|u|)}(z,R/256)&\le\int^\frac{R}{256}_0h^{-1}_{R,r}\left(\fint_{B_r(z)}f\,dx\right)\frac{dr}{r}\\
&\lesssim\min\left\{(R^{sp}M_\gamma)^\frac{1}{p-1}, \left(\frac{R^{tq}M_\gamma}{a^-_R}\right)^\frac{1}{q-1}\right\}\asymp h^{-1}_{2R}(M_\gamma),
\end{align*}
which implies \eqref{r1}. Here $h_{2R}(\tau)\equiv h_{x_0,2R}(\tau)$.
\end{proof}

\section{Harnack inequality with Wolff potential}
\label{sec7}

In this part, by means of the supremum estimate \eqref{sw} and the expansion of positivity, we are going to establish the weak Harnack inequality for bounded weak supersolutions of \eqref{main}. As a consequence, we deduce the Harnack estimate in \autoref{thmharnack} and also \autoref{thmweak}.

First, we need the following technical lemma.

\begin{lemma}\label{lem7-1}
 Let $\overline{h}_r(\tau)=\dfrac{\tau^{p-1}}{r^{sp}}+A\dfrac{\tau^{q-1}}{r^{tq}}$ with $A\ge0,\tau\ge0$. If $0<r\le\rho$, then
\begin{equation}\label{7-1-1}
\overline{h}_r^{-1}(X)\le\left(\frac r\rho\right)^{\mu_0}\overline{h}_\rho^{-1}(X)  \quad\text{for }X\ge0,
\end{equation}
and further
\[
\int_0^{\rho/256}\overline{h}_r^{-1}(X)\frac{dr}{r}\le C\overline{h}_\rho^{-1}(X),
\]
where $\mu_0=\min\left\{\dfrac{sp}{p-1},\dfrac{tq}{q-1}\right\}$.
\end{lemma}%\frac1{\mu_0 256^{\mu_0}}

\begin{proof}
 Let $\tau_0=\overline{h}_\rho^{-1}(X)$. By $\frac r\rho\le1$,
\begin{align*}
\overline{h}_r\left(\left(\frac r\rho\right)^{\mu_0}\tau_0\right)
&=\frac{(r/\rho)^{\mu_0(p-1)}\tau_0^{p-1}}{r^{sp}}+A\frac{(r/\rho)^{\mu_0(q-1)}\tau_0^{q-1}}{r^{tq}}\\
&\ge\frac{\tau_0^{p-1}}{\rho^{sp}}+A\frac{\tau_0^{q-1}}{\rho^{tq}}=\overline{h}_\rho(\tau_0)=X,
\end{align*}
which immediately implies \eqref{7-1-1}. Now employing \eqref{7-1-1}, it holds
\[
\int_0^{\rho/256}\overline{h}_r^{-1}(X)\frac{dr}{r}\le\int_0^{\rho/256}\left(\frac r\rho\right)^{\mu_0}\overline{h}_\rho^{-1}(X)\frac{dr}{r}
=\frac1{\mu_0 256^{\mu_0}}\overline{h}_\rho^{-1}(X).
\]
\end{proof}

For any ball $B_b(z)$, let $a_{z,b}^-=\inf_{B_b(z)\times B_b(z)}a(x,y)$ and
\[
h_{b,r}^z(\tau)=\frac{\tau^{p-1}}{r^{sp}}+a_{z,b}^-\frac{\tau^{q-1}}{r^{tq}}.
\]
Denote $B_R\equiv B_R(x_0)$ and
\begin{align}\label{7-0-0}
\mathcal{T}(u_-;x_0,R):=\sup_{z\in B_{\frac{3R}4}}\mathbf{W}^{\mathfrak{f}_R(u_-)}\left(z,\frac R{512}\right)
=\sup_{z\in B_{\frac{3R}4}}\int_0^{\frac R{512}}h_{z,r}^{-1}\left(\fint_{B_r(z)}\mathfrak{f}_R(u_-;x)\,dx\right)\frac{dr}{r},
\end{align}
where $h_{z,r}(\tau)=\frac{\tau^{p-1}}{r^{sp}}+a_{z,r}^-\frac{\tau^{q-1}}{r^{tq}}$.
Next, invoking Theorem \ref{thmw} we may conclude the forthcoming measure-to-point improvement of weak supersolutions to \eqref{main}. For simplicity, in the rest of this section let $M:=\|u\|_{L^\infty(B_R(x_0))}$.

\begin{lemma}\label{lem7-2}
Let conditions \eqref{eq:a-regular} and \eqref{pq} be in force. Assume that $u$ is a locally bounded weak supersolution of \eqref{main} with $u\ge0$ a.e. in $B_R$.
If there exist two small numbers $\eta_*\in(0,1), C\ge1$, depending only on \emph{structural data} and $M$, such that
\[
|B_R\cap\{u<k\}|\le\eta_*|B_R|
\]
for $k\in(0,M]$, then we infer
$$
\inf_{B_{2R/3}}u\ge k/2-C\mathcal{T}(u_-;x_0,R).
$$
\end{lemma}

%\begin{remark}\label{r7-2}
%From above, if there is a number $\kappa_*\in (0,1)$, depending on \emph{structural data} and $M$, such that $\mathcal{T}(u_-;x_0,R)\le\kappa_*k$, then we can get $\inf_{B_{2R/3}}u\ge k/2$.
%\end{remark}

\begin{proof}
 Let $E_k=B_R\cap\{u<k\}$ and $\eta=\frac{|E_k|}{|B_R|}$. Set
\[
v=k-u,\quad\rho=\theta R\quad\text{and}\quad b=2\rho
\]
with $\theta\in(0,\frac1{24}]$ a number to be fixed. Because $u$ is a weak supersolution of \eqref{main}, $v$ is a weak subsolution. For any $z\in B_{2R/3}$, we get $B_b(z)\subset B_R$ and then $|v|\le2M$ in $B_b(z)$. Thus, applying Theorem \ref{thmw} with $\ell=1$, we can see
\[
\sup_{B_{b/2}(z)}v\le C\left(\fint_{B_b(z)}v_+\,dx+\mathcal{T}_w^+(v;z,b)\right),
\]
where $C\ge1$ depends on \emph{structural data} and $M$,
\[
\mathcal{T}_w^+(v;z,b):=\sup_{\zeta\in B_{3b/4}(z)}\int_0^{\frac b{512}}h_{\zeta,r}^{-1}\left(\fint_{B_r(\zeta)}f_v^+(x)\,dx\right)\frac{dr}{r}
\]
with
$$
f_v^+(x):=\int_{B^c_\rho(z)}\left(\frac{v_+^{p-1}(y)}{|y-z|^{n+sp}}+a(x,y)\frac{v_+^{q-1}(y)}{|y-z|^{n+tq}}\right)\,dy.
$$
Furthermore, the last inequality could become
\begin{equation}\label{7-2-1}
k-\inf_{B_\rho(z)}u\le C\left(k\eta\theta^{-n}+\mathcal{T}_w^+(v;z,b)\right).
\end{equation}

Next, we will analyze the Wolff potential term $\mathcal{T}_w^+(v;z,b)$. Note
\begin{align}\label{7-2-2}
f_v^+(x)&=\left(\int_{B_R^c}+\int_{B_R\setminus B_\rho(z)}\right)\left[\frac{v_+^{p-1}(y)}{|y-z|^{n+sp}}+a(x,y)\frac{v_+^{q-1}(y)}{|y-z|^{n+tq}}\right]\,dy =:I_1+I_2
\end{align}
with $x\in B_b(z)$. Let us first consider $I_2$. For the case $s\le t$, it follows from $\eqref{eq:a-regular}_1$ that, for $x\in B_b(z)$ and $y\in B_\rho^c(z)$,
\begin{align*}
a(x,y)&=a_{z,b}^-+a(x,y)-a_{z,b}^-\\
&\le a_{z,b}^-+C[a]_\alpha(b^\alpha+|y-z|^\alpha)\le a_{z,b}^-+C[a]_\alpha|y-z|^\alpha.
\end{align*}
Hence, via $u\ge0$ a.e. in $B_R$, $tq\le sp+\alpha$, $\rho\le1$ and $k\le M$,
\begin{align}\label{7-2-3}
I_2&\le\int_{B_R\setminus B_\rho(z)}\left[\frac{k^{p-1}}{|y-z|^{n+sp}}+(a_{z,b}^-+C[a]_\alpha|y-z|^\alpha)\frac{k^{q-1}}{|y-z|^{n+tq}}\right]\mathbf1_{E_k}\,dy\notag\\
&\le C|E_k|\left(k^{p-1}\rho^{-n-sp}+a_{z,b}^-k^{q-1}\rho^{-n-tq}+[a]_\alpha k^{q-p}k^{p-1}\rho^{-n-sp}\rho^{sp-tq+\alpha}\right)\notag\\
&\le C|E_k|\rho^{-n}\left(k^{p-1}\rho^{-sp}+a_{z,b}^-k^{q-1}\rho^{-tq}\right)\notag\\
&=C\eta\theta^{-n}h_{b,\rho}^z(k),
\end{align}
where the constant $C\ge1$ depends only on \emph{structural data} and $M$. For the case $s>t$, we could also get this result through conditions $\eqref{eq:a-regular}_2$ and $\eqref{pq}_2$. %$a(x,y)\le\|a\|_{L^\infty}$ in $\mathbb R^n\times\mathbb R^n$ and $tq\le sp$.

As for $I_1$, we should observe that
\[
(k-u(y))_+^{m-1}\le C(m)\left(k^{m-1}+u_-^{m-1}(y)\right)\qquad m\in\{p,q\},
\]
\[
a(x,y)\le a_{z,b}^-+C[a]_\alpha|y-z|^\alpha\qquad\text{for }x\in B_b(z),\ y\in B_R^c(x_0),
\]
and
\[
3^{-1}|y-x_0|\le|y-z|\le5/3|y-x_0|\qquad\text{for }z\in B_{2R/3}(x_0),\ y\notin B_R(x_0).
\]
Then for $s\le t$, recalling the definition of $\mathfrak{f}_R(u_-;x)$ and $\alpha<tq$, $\rho=\theta R$, we have
\begin{align}\label{7-2-4}
I_1&\le C\int_{B_R^c}\left(\frac{u_-^{p-1}(y)}{|y-x_0|^{n+sp}}+a(x,y)\frac{u_-^{q-1}(y)}{|y-x_0|^{n+tq}}\right)dy \nonumber\\
&\quad+C\int_{B_R^c}\left(\frac{k^{p-1}}{|y-z|^{n+sp}}+a(x,y)\frac{k^{q-1}}{|y-z|^{n+tq}}\right)dy\notag\\
&\le C\mathfrak{f}_R(u_-;x)+C\int_{B_R^c}\left(\frac{k^{p-1}}{|y-z|^{n+sp}}+\frac{a_{z,b}^-k^{q-1}}{|y-z|^{n+tq}}+\frac{[a]_\alpha k^{q-1}}{|y-z|^{n+tq-\alpha}}\right)dy, %\notag\\
%&=:C\mathfrak{f}_R(u_-;x)+CI'_1,
\end{align}
and moreover
\begin{align}\label{7-2-4-1}
&\quad \int_{B_R^c}\left(\frac{k^{p-1}}{|y-z|^{n+sp}}+\frac{a_{z,b}^-k^{q-1}}{|y-z|^{n+tq}}+\frac{[a]_\alpha k^{q-1}}{|y-z|^{n+tq-\alpha}}\right)dy \notag\\
&\le C\int_{B_R^c}\left(\frac{k^{p-1}}{|y-x_0|^{n+sp}}+\frac{a_{z,b}^-k^{q-1}}{|y-x_0|^{n+tq}}+\frac{[a]_\alpha k^{q-1}}{|y-x_0|^{n+tq-\alpha}}\right)dy \notag\\
%&=C\left(k^{p-1}R^{-sp}+a_{z,b}^-k^{q-1}R^{-tq}+[a]_\alpha k^{q-1}R^{\alpha-tq}\right)\notag\\
&=C\left(\theta^{sp}k^{p-1}\rho^{-sp}+\theta^{tq}a_{z,b}^-k^{q-1}\rho^{-tq}+\theta^{sp}[a]_\alpha k^{q-1}\rho^{-sp}R^{sp+\alpha-tq}\right)\notag\\
&\le C\theta^\beta\left(k^{p-1}\rho^{-sp}+a_{z,b}^-k^{q-1}\rho^{-tq}\right)=C\theta^\beta h_{b,\rho}^z(k),
\end{align}
where $\beta:=\min\{sp,tq\}$, $C\ge1$ depends only on \emph{structural data} and $M$, and in the penultimate line we have utilized
\[
k^{q-p}R^{sp+\alpha-tq}\le M^{q-p}\qquad\text{by }tq\le sp+\alpha,\ R\le1\text{ and }k\le M.
\]
For the case $s>t$, we may arrive at $I_1\le C\mathfrak{f}_R(u_-;x)+C\theta^\beta h_{b,\rho}^z(k)$ as well by the boundedness of $a(\cdot)$ and $tq\le sp$. At this point, merging displays \eqref{7-2-2}-\eqref{7-2-4-1} obtains
\[
f_v^+(x)\le C_0(\eta\theta^{-n}+\theta^\beta)h_{b,\rho}^z(k)+C_0\mathfrak{f}_R(u_-;x)
\]
with $C_0\ge1$ depending only on \emph{structural data} and $M$.

Now for any $\zeta\in B_{3b/4}(z)$, we can find
\begin{align}\label{7-2-5}
&\quad\int_0^{\frac b{512}}h_{\zeta,r}^{-1}\left(\fint_{B_r(\zeta)}f_v^+(x)\,dx\right)\frac{dr}{r}\notag\\
&\le\int_0^{\frac b{512}}h_{\zeta,r}^{-1}\left(\fint_{B_r(\zeta)}\left(C_0\mu h_{b,\rho}^z(k)+C_0\mathfrak{f}_R(u_-;x)\right)dx\right)\frac{dr}{r}\notag\\
&\le2^{\frac1{p-1}}\int_0^{\frac\rho{256}}h_{\zeta,r}^{-1}\left(C_0\mu h_{b,\rho}^z(k)\right)\frac{dr}{r}+2^{\frac1{p-1}}\int_0^{\frac\rho{256}}h_{\zeta,r}^{-1}\left(C_0\fint_{B_r(\zeta)}
\mathfrak{f}_R(u_-;x)\,dx\right)\frac{dr}{r}\notag\\
&\le 2^{\frac1{p-1}}(C_0\mu)^\frac{1}{q-1}\int_0^{\frac\rho{256}}h_{\zeta,r}^{-1}\left( h_{b,\rho}^z(k)\right)\frac{dr}{r} +(2C_0)^{\frac1{p-1}}\int_0^{\frac\rho{256}}h_{\zeta,r}^{-1}\left(\fint_{B_r(\zeta)}
\mathfrak{f}_R(u_-;x)\,dx\right)\frac{dr}{r}
\end{align}
with $\mu:=\eta\theta^{-n}+\theta^\beta$ and $b=2\rho$, provided $C_0\mu\le1$. In fact, we shall choose carefully parameters $\theta$ and $\eta$ such that $C_0\mu\le1$ is true later. It follows from $B_r(\zeta)\subset B_b(z)$ and $a^-_{z,b}\le a^-_{\zeta,r}$ that $h_{b,r}^z(\cdot)\le h_{\zeta,r}(\cdot)$ and then $h_{\zeta,r}^{-1}(\tau)\le (h_{b,r}^z)^{-1}(\tau)$. Thereby, based on Lemma \ref{lem7-1}, there holds
\begin{align}\label{7-2-6}
\int_0^{\rho/256}h_{\zeta,r}^{-1}(h_{b,\rho}^z(k))\frac{dr}{r}\le\int_0^{\rho/256}(h_{b,r}^z)^{-1}(h_{b,\rho}^z(k))\frac{dr}{r} \le C(h_{b,\rho}^z)^{-1}(h_{b,\rho}^z(k))
=Ck.
\end{align}
%Due to $B_b(z)\subset B_R(x_0)$, $a_R^-\le a_{z,b}^-$ and so
%\[h_{b,r}^z(\cdot)\ge h_{R,r}(\cdot),\quad(h_{b,r}^z)^{-1}(\tau)\le h_{R,r}^{-1}(\tau).\]
Noticing $\zeta\in B_{3b/4}(z)$, we get $\frac b{512}=\frac\rho{256}<\frac R{512}$ and
\[
|\zeta-x_0|\le|\zeta-z|+|z-x_0|\le\frac{3b}{4}+\frac{2R}{3}<\frac{3R}{4}.
\]
Hence, we arrive at
\begin{align}\label{7-2-7}
&\quad\sup_{\zeta\in B_{3b/4}(z)}\int_0^{b/512}h_{\zeta,r}^{-1}\left(\fint_{B_r(\zeta)}\mathfrak{f}_R(u_-;x)\,dx\right)\frac{dr}{r}\notag\\
&\le\sup_{\zeta\in B_{3R/4}(x_0)}\int_0^{R/512}h_{\zeta,r}^{-1}\left(\fint_{B_r(\zeta)}\mathfrak{f}_R(u_-;x)\,dx\right)\frac{dr}{r}=\mathcal T(u_-;x_0,R).
\end{align}
It follows from \eqref{7-2-5}-\eqref{7-2-7} that
\begin{align}\label{7-2-8}
\mathcal T_w^+(v;z,b)
&=\sup_{\zeta\in B_{3b/4}(z)}\int_0^{b/512}h_{\zeta,r}^{-1}\left(\fint_{B_r(\zeta)}f_v^+(x)\,dx\right)\frac{dr}{r}\le\widetilde C_0\mu^{\frac1{q-1}}k+\widetilde C_0\mathcal T(u_-;x_0,R),
\end{align}
where $\widetilde C_0\ge1$ depends on \emph{structural data} and $M$. Combining \eqref{7-2-1} and \eqref{7-2-8} yields
\begin{align}\label{7-2-9}
k-\inf_{B_\rho(z)}u
&\le C\left(k\eta\theta^{-n}+\widetilde C_0\mu^{\frac1{q-1}}k+\widetilde C_0\mathcal T(u_-;x_0,R)\right)\notag\\
&=:C_1(\eta\theta^{-n}+\mu^{\frac1{q-1}})k+C_1\mathcal T(u_-;x_0,R),
\end{align}
where $C_1\ge1$ depends only on \emph{structural data} and $M$.

To assure $C_0\mu\le1$ above, we first choose $e_0\in(0,1)$ such that
\[
C_0e_0\le1\quad\text{and}\quad C_1\left(e_0+e_0^{\frac1{q-1}}\right)\le\frac14.
\]
Take $\theta\in(0,\frac1{24}]$ such that $\theta^\beta\le\frac{e_0}{2}$. Then we proceed to select $\eta_*<1$ such that \(
\theta^{-n}\eta_*\le e_0/2\). %\quad\text{and}\quad C_1\kappa_*\le\frac14.
Thus we may find $\mu=\eta\theta^{-n}+\theta^\beta\le\eta_*\theta^{-n}+\theta^\beta\le e_0$ and so $C_0\mu\le C_0e_0\le1$.
Thus \eqref{7-2-9} becomes
\[
k-\inf_{B_\rho(z)}u\le C_1\left(e_0+e_0^{\frac1{q-1}}\right)k+C_1\mathcal T(u_-;x_0,R)\le\frac k2+C_1\mathcal T(u_-;x_0,R),
\]
namely,
$$
\inf_{B_\rho(z)}u\ge\frac k2-C_1\mathcal T(u_-;x_0,R).
$$
 This together with the covering argument implies the desired result.
\end{proof}

Now we are ready to get a weak Harnack-type estimate of weak supersolutions to \eqref{main}.

\begin{proposition}\label{lem7-3}
Let conditions \eqref{eq:a-regular} and \eqref{pq} be in force. Assume that $u$ is a locally bounded weak supersolution of \eqref{main} with $u\ge0$ a.e. in $B_R$.
Then it holds that
\begin{equation}\label{7-3-0-0}
\fint_{B_R}h_R(u)\,dx\le Ch_R\left(\inf_{B_{R/2}}u+\mathcal T(u_-;x_0,R)\right),
\end{equation}
where $\mathcal T(u_-;x_0,R))$ is from \eqref{7-0-0} and $C\ge1$ depends only on \emph{structural data} and $M$. Here
$$
h_R(\tau)=\frac{\tau^{p-1}}{R^{sp}}+a^-_R\frac{\tau^{q-1}}{R^{tq}}  \quad\text{with } a^-_R=a^-_{x_0,R}.
$$
\end{proposition}

\begin{proof}
Let $T:=\mathcal T(u_-;x_0,R))$ for simplicity. If $T\ge M=\|u\|_{L^\infty(B_R)}$, the inequality \eqref{7-3-0-0} is directly true. Suppose $T<M$. Set
$$
l=8\left(\inf_{B_{R/2}}u+(1+C)T\right)
$$
with the constant $C$ from Lemma \ref{lem7-2}. We can assume $l>0$; otherwise we let $l=8(\inf_{B_{R/2}}+(1+C)T+\varepsilon)$ and then take the limit as $\varepsilon\to0$. When $l\ge M$, the inequality \eqref{7-3-0-0} is directly true as well.

Now we focus on the case $l<M$. First, if
$$
|B_{{3R}/4}\cap \{u<l/2\}|\le \eta^* |B_{ {3R}/4}|
$$
with $\eta^*$ from Lemma \ref{lem7-2}, then applying Lemma \ref{lem7-2} with $k:=l/2, R:=3R/4$, there holds
$$
\inf_{B_{R/2}}u\ge \frac{l}{4}-CT>\inf_{B_{R/2}}u.
$$
Contradiction. Hence, we must have
\begin{equation}\label{measure}
\frac{|B_{{3R}/4}\cap \{u<l/2\}|}{|B_R|}>\eta_*\frac{|B_{{3R}/4}|}{|B_R|}=\left(\frac{3}{4}\right)^n\eta_*.
\end{equation}

According to the improved Caccioppoli inequality (Lemma \ref{cac}), for $\rho:=\frac{3R}{4}$, $r:=\frac{901R}{1200}$, we have
\begin{align}\label{7-3-1}
&\quad\int_{B_{3R/4}}(l-u(x))_+\int_{B_R}\left[\frac{(u(y)-l)_+^{p-1}}{|y-x|^{n+sp}}+a(x,y)\frac{(u(y)-l)_+^{q-1}}{|y-x|^{n+tq}}\right]dy
dx\notag\\
&\le C\Bigg[\int_{B_{r}}\left(\frac{(l-u)_+^p}{r^{sp}}+a_R^-\frac{(l-u)_+^q}{r^{tq}}\right)dx\notag\\
&\qquad+\int_{B_{r}}(l-u(x))_+\int_{B_{3R/4}^c}\left(\frac{(u(y)-l)_-^{p-1}}{|y-x_0|^{n+sp}}+a(x,y)\frac{(u(y)-l)_-^{q-1}}
{|y-x_0|^{n+tq}}\right)\,dydx\Bigg]\notag\\
&\le Clh_R(l)|B_R|+Cl\int_{B_{r}}\int_{B_{3R/4}^c}\left[\frac{(u(y)-l)_-^{p-1}}{|y-x_0|^{n+sp}}+a(x,y)\frac{(u(y)-l)_-^{q-1}}
{|y-x_0|^{n+tq}}\right]\,dydx,
\end{align}
where we used the fact $u\ge0$ a.e. in $B_R$. Note
\[
(u(y)-l)_-^{m-1}\le C(m)(u_-^{m-1}(y)+l^{m-1}),\quad m\in\{p,q\},
\]
and for $x\in B_{r}$, $y\in B_{3R/4}^c$,
\[
a(x,y)=a_R^-+a(x,y)-a_R^-\le a_R^-+C[a]_\alpha|y-x_0|^\alpha.
\]
Then for the case $s\le t$, via $u\ge0$ a.e. in $B_R$ again, H\"older continuity of $a(\cdot)$ and $\alpha<tq\le sp+\alpha$, we derive
\begin{align}\label{7-3-2}
&\quad\int_{B_{r}}\int_{B_{\frac{3R}4}^c}\left[\frac{(u(y)-l)_-^{p-1}}{|y-x_0|^{n+sp}}+a(x,y)\frac{(u(y)-l)_-^{q-1}}{|y-x_0|^{n+tq}}\right]\,dydx\notag\\
&\le C\int_{B_{r}}\int_{B_{\frac{3R}4}^c}\left[\frac{l^{p-1}}{|y-x_0|^{n+sp}}+a(x,y)\frac{l^{q-1}}{|y-x_0|^{n+tq}}\right]\,dydx\notag\\
&\quad+C\int_{B_{r}}\int_{B_R^c}\left[\frac{u_-^{p-1}(y)}{|y-x_0|^{n+sp}}+a(x,y)\frac{u_-^{q-1}(y)}{|y-x_0|^{n+tq}}\right]\,dydx\notag\\
&\le C\int_{B_{r}}\int_{B_{\frac{3R}4}^c}\left[\frac{l^{p-1}}{|y-x_0|^{n+sp}}+a_R^-\frac{l^{q-1}}{|y-x_0|^{n+tq}}+[a]_\alpha\frac{l^{q-1}}
{|y-x_0|^{n+tq-\alpha}}\right]\,dydx+C\int_{B_{r}}\mathfrak{f}_R(u_-;x)\,dx\notag\\
%&=C|B_R|\left(l^{p-1}R^{-sp}+a_R^-l^{q-1}R^{-tq}+[a]_\alpha l^{q-1}R^{\alpha-tq}\right)+C\int_{B_{r}}\mathfrak{f}_R(u_-;x)\,dx\notag\\
&\le C|B_R|\left(l^{p-1}R^{-sp}+a_R^-l^{q-1}R^{-tq}\right)+C\int_{B_{r}}\mathfrak{f}_R(u_-;x)\,dx.
\end{align}
This estimate could be obtained for $s>t$ as well, because we just apply $\eqref{eq:a-regular}_2$ and $\eqref{pq}_2$. Consequently, it yields from \eqref{7-3-1} and \eqref{7-3-2} that
\begin{align}\label{7-3-3}
&\quad\int_{B_{3R/4}}(l-u(x))_+\int_{B_R}\left[\frac{(u(y)-l)_+^{p-1}}{|y-x|^{n+sp}}+a(x,y)\frac{(u(y)-l)_+^{q-1}}{|y-x|^{n+tq}}\right]dy
dx\notag\\
&\le Clh_R(l)|B_R|+Cl\int_{B_{r}}\mathfrak{f}_R(u_-;x)\,dx.
\end{align}

We proceed to treat the integral $\int_{B_{r}}\mathfrak{f}_R(u_-;x)\,dx$. Observe that for $\varrho\in[\frac{R}{600},\frac R{512}]$, $a^-_{z,\varrho}\le a^-_{z,\frac{R}{600}}$ and then
$$
h_{z,\varrho}(\cdot)\le h_{z,\frac{R}{600}}(\cdot), \quad h_{z,\frac{R}{600}}^{-1}(\tau)\le h_{z,\varrho}^{-1}(\tau).
$$
For each $z\in B_{3R/4}(x_0)$ and $\varrho\in[\frac{R}{600},\frac R{512}]$,
\begin{align*}
h_{z,\frac{R}{600}}^{-1}\left(\fint_{B_{\frac R{600}}(z)}\mathfrak{f}_R(u_-;x)\,dx\right)
\le h_{z,\varrho}^{-1}\left(\fint_{B_{\frac R{600}}(z)}\mathfrak{f}_R(u_-;x)\,dx\right)
\le Ch_{z,\varrho}^{-1}\left(\fint_{B_\varrho(z)}\mathfrak{f}_R(u_-;x)\,dx\right).
\end{align*}
Hence, we have
\begin{align*}
\log\frac{75}{64}\,h_{z,\frac{R}{600}}^{-1}\left(\fint_{B_\frac{R}{600}(z)}\mathfrak{f}_R(u_-;x)\,dx\right)
&=\int_{\frac{R}{600}}^{\frac{R}{512}}h_{z,\frac{R}{600}}^{-1}\left(\fint_{B_\frac{R}{600}(z)}\mathfrak{f}_R^-(u;x)\,dx\right)
\frac{d\varrho}{\varrho}\\
&\le C\int_{\frac{R}{600}}^{\frac R{512}}h_{z,\varrho}^{-1}\left(\fint_{B_\varrho(z)}\mathfrak{f}_R(u_-;x)\,dx\right)\frac{d\varrho}{\varrho}\\
&\le C\mathbf W^{\mathfrak{f}_R(u_-)}\left(z,\frac R{512}\right)\le C  T,
\end{align*}
namely,
\begin{align}\label{lin}
\fint_{B_\frac{R}{600}(z)}\mathfrak{f}_R(u_-;x)\,dx\le Ch_{z,\frac{R}{600}}( T).
\end{align}
For the case $s\le t$, owing to $B_{\frac{R}{600}}(z)\subset B_R$ and so $a^-_{z,\frac{R}{600}}\le a^-_R+4[a]_\alpha R^\alpha$, this gives
\begin{align}\label{shi}
h_{z,\frac{R}{600}}(T)&\le 600^{\max\{sp,tq\}}\left[\frac{T^{p-1}}{R^{sp}}+(a^-_R+4[a]_\alpha R^\alpha)\frac{T^{q-1}}{R^{tq}}\right] \notag\\
&=600^{\max\{sp,tq\}}\left[\frac{T^{p-1}}{R^{sp}}\left(1+4[a]_\alpha R^{\alpha+sp-tq}T^{q-p}\right)+a^-_R\frac{T^{q-1}}{R^{tq}}\right] \le Ch_R(T),
\end{align}
where we exploited the conditions $tq\le sp+\alpha, R\le1$ and $T< M$. In the situation $s>t$, we may obtain such estimate by the conditions $a(x,y)\le \|a\|_{L^\infty}$ and $tq\le sp$. Thus, it follows from \eqref{lin} and \eqref{shi} that
\begin{align*}
\int_{B_\frac{R}{600}(z)}\mathfrak{f}_R(u_-;x)\,dx\le  C|B_R|h_R(T).
\end{align*}
Finally, with the aid of the covering argument, we arrive at
\begin{equation}\label{7-3-4}
\int_{B_\frac{901R}{1200}}\mathfrak f_R(u_-;x)\,dx\le C|B_R|h_R(T).
\end{equation}

Now let us evaluate the lower bound of the left-hand side of \eqref{7-3-3}. For $x\in B_{3R/4}\cap\{u<l/2\}$ and $y\in B_{R}\cap\{u\ge 2l\}$,
\[
(l-u(x))_+\ge \frac l2,\quad(u(y)-l)_+\ge\frac {u(y)}2  \quad\text{and}\quad a(x,y)\ge a_R^-.
\]
Thus,
\begin{align}\label{7-3-5}
&\quad\int_{B_{\frac{3R}4}}(l-u(x))_+\int_{B_R}\left[\frac{(u(y)-l)_+^{p-1}}{|x-y|^{n+sp}}+a(x,y)\frac{(u(y)-l)_+^{q-1}}{|x-y|^{n+tq}}\right]dy
\,dx\notag\\
&\ge Cl\left|B_{\frac{3R}4}\cap\{u<l/2\}\right|\int_{B_R\cap\{u\ge2l\}}\left(\frac{u(y)^{p-1}}{R^{n+sp}}+a_R^-
\frac{u(y)^{q-1}}{R^{n+tq}}\right)\,dy.
\end{align}
At this moment, merging inequalities \eqref{7-3-3}-\eqref{7-3-5} leads to
\begin{align*}
\frac{\left|B_{\frac{3R}4}\cap\{u<l/2\}\right|}{|B_R|}\int_{B_R\cap\{u\ge2l\}}h_R(u)\,dy&\le C h_R(l)|B_R|+ Ch_R(T)|B_R|\le Ch_R(l)|B_R|
\end{align*}
and further via \eqref{measure}
\[
\int_{B_R\cap\{u\ge2l\}}h_R(u)\,dy\le Ch_R(l)|B_R|,
\]
where $C\ge1$ depends only on \emph{structural data} and $M$. On the other hand, it is easy to find
$$
\frac{1}{|B_R|}\int_{B_R\cap\{u<2l\}}h_R(u)\,dy\le 2^qh_R(l)
$$
and then
$$
\fint_{B_R}h_R(u)\,dy\le Ch_R(l).
$$
The last inequality indicates the weak Harnack estimate \eqref{7-3-0-0}.
\end{proof}

In the sequel, based on Proposition \ref{lem7-3}, we show the more concise weak Harnack inequality.

\smallskip

\begin{proof}[\textbf{Proof of Theorem \ref{thmweak}}]
Fix a reference ball $B_{2R}:=B_{2R}(x_0)$. Let $u\ge0$ in $B_{2R}$ be a weak supersolution.
H\"older inequality, the definition of $h_{x_0,2R}$ and Proposition \ref{lem7-3} gives
$$
h_{x_0,2R}\left(\left( \fint_{B_{2R}}u^{p-1}\,dx \right)^\frac1{p-1}\right)\le \fint_{B_R}h_{x_0,2R}(u)\,dx\le h_{x_0,2R}\left(C\left(\inf_{B_R}u+\mathcal{\widetilde T}_{R,x_0}(u_-)\right)\right),
$$
with $\mathcal{\widetilde T}_{R,x_0}(u_-)=\sup_{z\in B_{3R/2}}\mathbf W^{\mathfrak{f}_R(u_-)}(z,R/256)$. That is,
$$
\left( \fint_{B_{2R}}u^{p-1}\,dx \right)^\frac1{p-1}\le C\left(\inf _{B_R}u+\mathcal{\widetilde T}_{R,x_0}(u_-)\right).
$$
Thus, for any $\ell\in(0,p-1]$,
$$
\left( \fint_{B_{2R}}u^\ell\,dx \right)^\frac1{\ell}\le C\left(\inf_{B_R}u+\mathcal{\widetilde T}_{R,x_0}(u_-)\right),
$$
where the constant $C\ge 1$ depends on \emph{structural data} and $\|u\|_{L^\infty(B_{2R})}$.
\end{proof}

Finally, we can verify the Harnack inequality with Wolff potential through Theorem \ref{thmw} and Theorem \ref{thmweak}.

\smallskip

\begin{proof}[\textbf{Proof of Theorem \ref{thmharnack}}]
Fix a reference ball $B_{2R}:=B_{2R}(x_0)$. Let $u\ge0$ in $B_{2R}$ be a weak solution. We take $\ell=p-1$ in both Theorem \ref{thmw} and Theorem \ref{thmweak}, and then get
\begin{align*}
\sup_{B_R}u&\le C\left(\inf_{B_R}u+\mathcal {\widetilde T}_{R,x_0}(u_+)+\mathcal{ \widetilde{T}}_{R,x_0}(u_-)\right)\\
&\le C\left(\inf_{B_R}u+\mathcal{\widetilde T}_{R,x_0}(|u|)\right).
\end{align*}
Here we just notice $|u|=u_+ +u_-$ and the constant $C\ge 1$ depends on \emph{structural data} and $\|u\|_{L^\infty(B_{2R})}$. Now we complete the proof.
\end{proof}

\section{Pointwise lower bound with Wolff potential}
\label{sec8}

In this section, we prove the pointwise lower bound estimate in Theorem \ref{lower} for globally nonnegative weak solutions to \eqref{main}. This illustrates the optimality of the Wolff potential-type tail term in the Harnack inequality given in Theorem \ref{thmharnack}.

Throughout this section, we assume that the conditions \eqref{eq:a-regular} and \eqref{pq} are in place.

First, we show an important technical lemma. For $P>0,Q\ge0$, let $g(\tau)=P\tau^{p-1}+Q\tau^{q-1}$ and $f(\tau)=g^{-\kappa}(\tau)$ with $\kappa>0$. For $A,B>0$, define
\[
I_\kappa(A,B)=\fint_{\min\{A,B\}}^{\max\{A,B\}}\frac{f(\tau)}{\tau}\,d\tau
\]
where we set $I_\kappa(A,A)=f(A)/A$. It is easy to deduce the following estimate
\begin{equation}\label{9-1}
|f(A)-f(B)|\asymp|A-B|I_\kappa(A,B),
\end{equation}
where the implicit constants may depend only on $p,q$ and $\kappa$. Indeed, we assume $A>B$ without loss of generality. Since
\begin{equation}\label{9-2}
(p-1)g(\tau)\le\tau g'(\tau)\le(q-1)g(\tau),
\end{equation}
then it holds
\begin{align*}
|A-B|I_\kappa(A,B)
&=\int_B^A\frac{g^{-\kappa-1}(\tau)}{\tau/g(\tau)}\,d\tau\\
&\asymp\int_B^A g^{-\kappa-1}(\tau)g'(\tau)\,d\tau
=\frac1\kappa(f(B)-f(A)).
\end{align*}
 This shows \eqref{9-1}.

\begin{lemma}\label{lem9-1}
 For $m\in\{p,q\}$ and $\xi,\zeta\in[0,1]$,
\begin{align}\label{9-1-1}
&\quad J_{m-1}(A-B)(f(A)\xi^q-f(B)\zeta^q)  \notag\\
&\le-c|A-B|^m I_\kappa(A,B)(\xi\wedge\zeta)^q
+C(A^{m-1}f(A)+B^{m-1}f(B))|\xi-\zeta|^m.
\end{align}
Here constants $c,C>0$ depend on $p,q,\kappa$.
\end{lemma}

\begin{proof}
 By symmetry, we suppose $A>B$. When $\xi\le\zeta$, we get
\begin{align*}
J_{m-1}(A-B)(f(A)\xi^q-f(B)\zeta^q)&\le(A-B)^{m-1}(f(A)-f(B))\zeta^q \\
&\le-c(A-B)^m I_\kappa(A,B)\zeta^q
\end{align*}
by means of \eqref{9-1}. So the desired inequality \eqref{9-1-1} is valid. When $\xi>\zeta$, we will distinguish two cases $A\le2B$ and $A>2B$.

\textbf{Case 1.} $A\le2B$. We could readily derive
\begin{equation}\label{9-1-2}
f(A)\asymp f(B)\quad\text{and}\quad I_\kappa(A,B)\asymp f(B)/A,
\end{equation}
where the implicit constants depend at most on $p,q,\kappa$. Using $\xi^q-\zeta^q\le q\xi^{q-1}(\xi-\zeta)$ and Young's inequality, we obtain
\begin{align*}
&\quad J_{m-1}(A-B)(f(A)\xi^q-f(B)\zeta^q)\\
&\le(A-B)^{m-1}\left[(f(A)-f(B))\xi^q+f(B)(\xi^q-\zeta^q)\right]\\
&\le-c(A-B)^m I_\kappa(A,B)\xi^q+q(A-B)^{m-1}f(B)A^{-\frac{m-1}{m}}A^{\frac{m-1}{m}}
\xi^{\frac{q(m-1)}m+\frac{q-m}m}(\xi-\zeta)\\
&\le-c(A-B)^m I_\kappa(A,B)\xi^q+\varepsilon(A-B)^m\frac{f(B)}A\xi^q+C_\varepsilon A^{m-1}f(B)\xi^{q-m}(\xi-\zeta)^m\\
&\le-c(A-B)^m I_\kappa(A,B)\zeta^q+CA^{m-1}f(A)|\xi-\zeta|^m,
\end{align*}
where in the last line we utilized $\xi^{q-m}\le1$ by $\xi\le1$ and $q\ge m$, as well as inequalities \eqref{9-1}, \eqref{9-1-2}.

\textbf{Case 2.} $A>2B$. It is easy to see
\begin{equation}\label{9-1-3}
f(B)-f(A)\ge f(B)-f(2B)\ge C_\kappa f(B)\ge C_\kappa f(A).
\end{equation}
Besides, we have
\begin{equation}\label{9-1-4}
\xi^q-\zeta^q\le C_q\left(\zeta^{q-1}|\xi-\zeta|+|\xi-\zeta|^q\right).
\end{equation}
In fact, if $|\xi-\zeta|\le\zeta$,
\[
\xi^q-\zeta^q\le q\xi^{q-1}(\xi-\zeta)\le q2^{q-1}\zeta^{q-1}(\xi-\zeta);
\]
if $|\xi-\zeta|>\zeta$, then we get $\xi=\zeta+|\xi-\zeta|<2|\xi-\zeta|$ and so
\[
\xi^q-\zeta^q\le\xi^q<2^q|\xi-\zeta|^q.
\]
Young's inequality and \eqref{9-1-3}, \eqref{9-1-4} give
\begin{align*}
f(A)(\xi^q-\zeta^q)
&\le Cf(A)|\xi-\zeta|^q+Cf(A)\zeta^{q-1}|\xi-\zeta|\\
&\le\frac{C_\kappa}{2}f(A)\zeta^q+Cf(A)|\xi-\zeta|^q\\
&\le\frac12(f(B)-f(A))\zeta^q+Cf(A)|\xi-\zeta|^q.
\end{align*}
As a consequence, there holds
\begin{align*}
&\quad J_{m-1}(A-B)(f(A)\xi^q-f(B)\zeta^q)\\
&=(A-B)^{m-1}\left[-(f(B)-f(A))\zeta^q+f(A)(\xi^q-\zeta^q)\right]\\
&\le-\frac12(A-B)^{m-1}(f(B)-f(A))\zeta^q+CA^{m-1}f(A)|\xi-\zeta|^q\\
&\le-c(A-B)^m I_\kappa(A,B)\zeta^q+CA^{m-1}f(A)|\xi-\zeta|^m,
\end{align*}
where we employed \eqref{9-1} and $|\xi-\zeta|^q\le|\xi-\zeta|^m$. This completes the proof.
\end{proof}

Denote
\[
g(\xi):=h_{z,r}(\xi)=\frac{\xi^{p-1}}{r^{sp}}+a_{z,r}^-\frac{\xi^{q-1}}{r^{tq}}
\quad\text{with } a_{z,r}^-=\inf_{B_r(z)\times B_r(z)}a(x,y)
\]
and
\[
\widetilde G(\xi):=\int_0^\xi g(\tau)\,d\tau,\quad
G(\xi)=\xi g(\xi)\asymp\widetilde G(\xi).
\]
Let $\sigma=\min\{s,t\}$. %and $D^\sigma u=D^\sigma u(x,y):=\frac{u(x)-u(y)}{|x-y|^\sigma}$.
Observe that, for $x,y\in B_r(z)$,
\begin{align}\label{9-3}
%&\quad |u(x)-u(y)|^pK_{sp}(x,y)+a(x,y)|u(x)-u(y)|^qK_{tq}(x,y) \notag\\
&\quad \left(\frac{|u(x)-u(y)|^p}{|x-y|^{sp}}+a(x,y)\frac{|u(x)-u(y)|^q}{|x-y|^{tq}}\right)\frac1{|x-y|^n} \notag\\
&=\left(|x-y|^{(\sigma-s)p}\frac{|u(x)-u(y)|^p}{|x-y|^{\sigma p}}+|x-y|^{(\sigma-t)q}a(x,y)\frac{|u(x)-u(y)|^q}{|x-y|^{\sigma q}}\right)|x-y|^{-n} \notag\\
&\ge\left((2r)^{(\sigma-s)p}|D^\sigma u|^p+(2r)^{(\sigma-t)q}a(x,y)|D^\sigma u|^q\right)|x-y|^{-n} \notag\\
&\ge\left((2r)^{(\sigma-s)p}|D^\sigma u|^p+(2r)^{(\sigma-t)q}a_{z,r}^-|D^\sigma u|^q\right)|x-y|^{-n} \notag\\
&\asymp\frac{G(r^\sigma|D^\sigma u|)}{|x-y|^n},
\end{align}
where the definition of $D^\sigma u$ can be seen in \eqref{dsf}, and the implicit constants depend only on $p,q,s,t$.

Next, our aim is to establish an improvement of the modular weak Harnack inequality from Proposition \ref{lem7-3}. Set
\begin{equation}\label{9-4}
N_r:=\sup_{x\in B_{r/2}(z)}\int_{\mathbb R^n\setminus B_{r}(z)}\left(\frac{u_-^{p-1}(y)}{|y-z|^{n+sp}} +a(x,y)\frac{u_-^{q-1}(y)}{|y-z|^{n+tq}}\right)\,dy.
\end{equation}

\begin{proposition}
\label{pro9-2}
Let $0\le u\le M$ in $B_r(z)$, and $u$ be a weak supersolution of \eqref{main} in $B_r(z)$. Suppose $N_r$ is finite and set $d=h^{-1}_{z,r}(N_r)+\epsilon$, $\epsilon>0$. Then there exists $\delta_0>1$, depending only on $n,p,q,s,t$, such that
\begin{equation}\label{9-2-1}
\left(\fint_{B_{r/8}(z)}h_{z,r}(u+d)^{\delta_0}\,dx\right)^\frac{1}{\delta_0}\le C(M+d)h_{z,r}\left(\inf_{B_{r/4}(z)}u+d\right),
\end{equation}
where $C(M+d)\ge1$ depends upon \emph{structural data} and $M+d$.
\end{proposition}

\begin{proof}
We just present the proof for the case $s\le t$, because in the situation $s>t$, the estimate \eqref{9-2-1} follows by repeating the procedure below under the conditions $\eqref{eq:a-regular}_2,\eqref{pq}_2$.

\textbf{Step 1.} We first infer an weighted energy estimate as follows
\begin{align}\label{9-2-2}
&\quad\int_{B_{\rho_1r}(z)}\int_{B_{\rho_1r}(z)}\left(\frac{|v(x)-v(y)|^p}{|x-y|^{n+sp}}+a(x,y)\frac{|v(x)-v(y)|^q}{|x-y|^{n+tq}}\right)
I_\kappa(v(x),v(y))\,dxdy \notag\\
&\le\frac{C(M+d)}{(\rho_2-\rho_1)^{N_0}}\int_{B_{\rho_2r}(z)}g^{1-\kappa}(v(x))\,dx,
\end{align}
with $\frac1{16}\le\rho_1<\rho_2\le\frac12$, $v=u+d$ and $N_0=\max\{q,n+\max\{sp,tq\}\}$, $\kappa>0$, where the positive constant $C(M+d)$ depends on $n,p,q,s,t,\Lambda,\alpha,[a]_\alpha$ and $M+d$.

Take a cut-off function $\eta\in C_0^\infty(B_{\frac{\rho_1+\rho_2}{2}r}(z))$ such that
\[
\eta\equiv1\text{ in }B_{\rho_1r}(z),\quad\eta\equiv0 \ \ \text{ on }B_{\frac{3\rho_1+\rho_2}{4}r}^c(z)\quad\text{and}\quad|\nabla\eta|\le\frac C{(\rho_2-\rho_1)r}.
\]
We omit the center $z$ hereafter. Due to $d>0$, the function
\[
\phi(x)=f(v(x))\eta^q(x)=g^{-\kappa}(v(x))\eta^q(x)
\]
is an admissible test function, so we get
\begin{align}\label{9-2-3}
0&\le\int_{\mathbb R^n}\int_{\mathbb R^n}\Big[J_{p-1}(u(x)-u(y))K_{sp}+a(x,y) J_{q-1}(u(x)-u(y))K_{tq}\Big](\phi(x)-\phi(y))
\,dxdy \notag\\
&=\int_{B_{\rho_2r}}\int_{B_{\rho_2r}}\Big[ J_{p-1}(u(x)-u(y))K_{sp}
+a(x,y)J_{q-1}(u(x)-u(y))K_{tq}\Big](\phi(x)-\phi(y))\,dxdy \notag\\
&\quad+2\int_{B_{\rho_2r}^c}\int_{B_{\rho_2r}}\Big[J_{p-1}(u(x)-u(y))K_{sp}
+a(x,y)J_{q-1}(u(x)-u(y))K_{tq}\Big]\phi(x)\,dxdy\notag\\
&=:I_1+2I_2
\end{align}
with $K_{sp}\equiv K_{sp}(x,y), K_{tq}\equiv K_{tq}(x,y)$. For $I_1$, applying Lemma \ref{lem9-1} derives
\begin{align}\label{9-2-4}
I_1&\le-c\int_{B_{\rho_2r}}\int_{B_{\rho_2r}}\Bigg[\bigg(\frac{|v(x)-v(y)|^pI_\kappa(v(x)-v(y))}{|x-y|^{n+sp}} \notag\\
&\hspace{35mm}+a(x,y)\frac{|v(x)-v(y)|^qI_\kappa(v(x)-v(y))}{|x-y|^{n+tq}}\bigg)(\eta(x)\wedge\eta(y))^q\Bigg]\,dxdy \notag\\
&\quad+C\int_{B_{\rho_2r}}\int_{B_{\rho_2r}}f(v(x))\left(\frac{v(x)^{p-1}|\eta(x)-\eta(y)|^p}{|x-y|^{n+sp}}+a(x,y)\frac{v(x)^{q-1}
|\eta(x)-\eta(y)|^q}{|x-y|^{n+tq}}\right)\,dxdy \notag\\
&\le-c\int_{B_{\rho_1r}}\int_{B_{\rho_1r}}\left(\frac{|v(x)-v(y)|^p}{|x-y|^{n+sp}}+a(x,y)\frac{|v(x)-v(y)|^q}{|x-y|^{n+tq}}\right) I_\kappa(v(x),v(y))\,dxdy+CI_{11},
\end{align}
where $I_{11}$ means the second double integral. We proceed to handle $I_{11}$. For $x,y\in B_{\rho_2r}\subset B_r$, via $\eqref{eq:a-regular}_1$, we have
\[
a(x,y)=a_{z,r}^-+a(x,y)-a_{z,r}^-\le a_{z,r}^-+2[a]_\alpha r^\alpha
\]
and moreover, by $tq\le sp+\alpha,r\le1$,
\[
r^{\alpha-tq}v(x)^{q-1}=v(x)^{q-p}\frac{v(x)^{p-1}}{r^{tq-\alpha}}\le(M+d)^{q-p}\frac{v(x)^{p-1}}{r^{sp}}.
\]
Thereby, recalling properties of $\eta$ and the definition of $g(\xi)$ yields
\begin{align}\label{9-2-5}
I_{11}&\le C\int_{B_{\rho_2r}}\int_{B_{\rho_2r}}f(v(x))\left[\frac1{(\rho_2-\rho_1)^pr^p}\frac{v(x)^{p-1}}{|x-y|^{n+sp-p}}
+\frac{a(x,y)}{(\rho_2-\rho_1)^qr^q}\frac{v(x)^{q-1}}{|x-y|^{n+tq-q}}\right]\,dxdy \notag\\
&\le\frac C{(\rho_2-\rho_1)^q}\int_{B_{\rho_2r}}\int_{B_{\rho_2r}}\left(\frac{v(x)^{p-1}}{r^p|x-y|^{n+sp-p}}
+(a_{z,r}^-+[a]_\alpha r^\alpha)\frac{v(x)^{q-1}}{r^q|x-y|^{n+tq-q}}\right)f(v(x))\,dxdy \notag\\
&\le\frac C{(\rho_2-\rho_1)^q}\int_{B_{\rho_2r}}\left(\frac{v(x)^{p-1}}{r^{sp}}+a_{z,r}^-\frac{v(x)^{q-1}}{r^{tq}}+[a]_\alpha\frac{v(x)^{q-1}}
{r^{tq-\alpha}}\right)f(v(x))\,dx \notag\\
&\le\frac{C(M+d)}{(\rho_2-\rho_1)^q}\int_{B_{\rho_2r}}\left(\frac{v(x)^{p-1}}{r^{sp}}+a_{z,r}^-\frac{v(x)^{q-1}}{r^{tq}}\right)f(v(x))
\,dx \notag\\
&=\frac{C(M+d)}{(\rho_2-\rho_1)^q}\int_{B_{\rho_2r}}g^{1-\kappa}(v(x))\,dx,
\end{align}
where $C(M+d)>0$ depends on $n,p,q,s,t,\Lambda,\alpha,[a]_\alpha$ and $M+d$.

Now let us consider $I_2$. Notice
\[
 J_{m-1}(v(x)-v(y))\le C_m(v(x)^{m-1}+v_-(y)^{m-1})
\le C_m(v(x)^{m-1}+u_-(y)^{m-1})\quad\text{for }m\in\{p,q\}.
\]
Then we obtain
\begin{align}\label{9-2-6}
I_2&\le C\int_{B_{\rho_2r}^c}\int_{B_{\frac{3\rho_1+\rho_2}{4}r}}\left(\frac{v(x)^{p-1}}{|x-y|^{n+sp}}+a(x,y)\frac{v(x)^{q-1}}{|x-y|^{n+tq}}
\right)f(v(x))\,dxdy\notag\\
&\quad+C\int_{B_{\rho_2r}^c}\int_{B_{\frac{3\rho_1+\rho_2}{4}r}}\left(\frac{u_-(y)^{p-1}}{|x-y|^{n+sp}}+a(x,y)\frac{u_-(y)^{q-1}}
{|x-y|^{n+tq}}\right)f(v(x))\,dxdy\notag\\
&=:C(I_{21}+I_{22}).
\end{align}
For $x\in B_{\frac{3\rho_1+\rho_2}{4}r}$ and $y\in B_{\rho_2r}^c$, $\eqref{eq:a-regular}_1$ gives
\begin{align*}
a(x,y)=a_{z,r}^-+a(x,y)-a_{z,r}^-\le a_{z,r}^-+[a]_\alpha(2r+2|y-z|)^\alpha
\le a_{z,r}^-+C(\alpha,[a]_\alpha)|y-z|^\alpha
\end{align*}
and
\[
|y-z|\le|y-x|\left(1+\frac{|z-x|}{|y-x|}\right)\le\frac2{\rho_2-\rho_1}|y-x|.
\]
Thus via $\eqref{pq}$, it holds
\begin{align}\label{9-2-7}
I_{21}&\le\frac C{(\rho_2-\rho_1)^N}\int_{B_{\rho_2r}^c}\int_{B_{\overline\rho r}}\left(\frac{v(x)^{p-1}}{|y-z|^{n+sp}}+a(x,y)\frac{v(x)^{q-1}}
{|y-z|^{n+tq}}\right)f(v(x))\,dxdy\notag\\
&\le\frac C{(\rho_2-\rho_1)^N}\int_{B_{\rho_2r}^c}\int_{B_{\overline\rho r}}\left(\frac{v(x)^{p-1}}{|y-z|^{n+sp}}+a_{z,r}^-\frac{v(x)^{q-1}}
{|y-z|^{n+tq}}+\frac{v(x)^{q-1}}{|y-z|^{n+tq-\alpha}}\right) f(v(x))\,dxdy \notag\\
&\le\frac C{(\rho_2-\rho_1)^N}\int_{B_{\rho_2r}}\left(\frac{v(x)^{p-1}}{r^{sp}}+\frac{v(x)^{q-1}}{r^{tq-\alpha}}+a_{z,r}^-\frac{v(x)^{q-1}}{r^{tq}}
\right)f(v(x))\,dx\notag\\
&\le\frac{C(M+d)}{(\rho_2-\rho_1)^N}\int_{B_{\rho_2r}}g^{1-\kappa}(v(x))\,dx
\end{align}
with $\overline\rho:=\frac{3\rho_1+\rho_2}{4},N:=n+\max\{sp,tq\}$, and $C(M+d)>0$ depending on $n,p,q,s,t,\Lambda,\alpha,[a]_\alpha$ and $M+d$. For $I_{22}$, noting $u\ge0$ in $B_r$,
\begin{align}\label{9-2-8}
I_{22}&\le\frac C{(\rho_2-\rho_1)^N}\int_{B_r^c}\int_{B_{\frac{3\rho_1+\rho_2}{4}r}}\left(\frac{u_-^{p-1}(y)}{|y-z|^{n+sp}}+a(x,y)\frac{u_-^{q-1}(y)}
{|y-z|^{n+tq}}\right)f(v(x))\,dxdy\notag\\
&\le\frac C{(\rho_2-\rho_1)^N}\int_{B_{\rho_2r}}N_r f(v(x))\,dx\notag\\
&\le\frac C{(\rho_2-\rho_1)^N}\int_{B_{\rho_2r}}g^{1-\kappa}(v(x))\,dx,
\end{align}
because $N_r\le g(d)\le g(v(x))$ for $x\in B_r(z)$ with $N_r$ from \eqref{9-4}.
Finally, combining inequalities \eqref{9-2-3}--\eqref{9-2-8} implies the claim \eqref{9-2-2}. %In the situation $s>t$, the estimate (1) follows by repeating the procedure above under the conditions that $a(x,y)\le\|a\|_{L^\infty}$ and $tq\le sp$.\hfill$\square$

\textbf{Step 2.} According to the energy estimate \eqref{9-2-2}, we are going to apply the fractional Sobolev theorem to deduce
\begin{equation}\label{9-2-9}
\left(\fint_{B_{\rho_1r}}g^{\delta_0}(v)\,dx\right)^{\frac1{\delta_0}}
\le\frac{C(M+d)}{(\rho_2-\rho_1)^{N_0/b_0}}\left(\fint_{B_{\rho_2r}}g^{b_0}(v)\,dx\right)^{\frac1{b_0}},
\quad\frac18\le\rho_1<\rho_2\le\frac14,
\end{equation}
where the numbers $\delta_0,b_0>0$ will be fixed later, and $C(M+d)>0$ depends on $n,p,q,s,t,\Lambda,\alpha,[a]_\alpha$ and $M+d$.

Take $\sigma_0\in\left(0,\min\left\{\sigma,\frac np\right\}\right)$ and let
\[
\beta=\frac n{n-\sigma_0p}>1.
\]
Select $\kappa_0\in(0,1-\frac1\beta)$ and set
\[
b_0=1-\kappa_0,\quad\delta_0=b_0\beta>1.
\]
Making use of Jensen's inequality and \eqref{9-2}, we can see
\begin{align*}
|D^\sigma g^{\frac{b_0}p}(v)|^p
&=\frac{|v(x)-v(y)|^p}{|x-y|^{\sigma p}}\left|\frac{b_0}p\fint_{v(y)}^{v(x)}g^{\frac{b_0}p-1}(\tau)g'(\tau)\,d\tau\right|^p\\
&\le\left(\frac{b_0(q-1)}p\right)^p|D^\sigma v|^p\left|\fint_{v(y)}^{v(x)}\frac{g^{\frac{b_0}p}(\tau)}\tau\,d\tau\right|^p\\
&\le\left(\frac{b_0(q-1)}p\right)^p|D^\sigma v|^p\fint_{v(y)}^{v(x)}\frac{g^{b_0}(\tau)}{\tau^p}\,d\tau.
\end{align*}
For every $A\ge0$, $\tau>0$,
\[
\left(\frac A\tau\right)^p\le1+\frac{G(A)}{G(\tau)}.
\]
Hence, it follows from those two displays above and the definition of $I_\kappa$ that
\begin{align*}
r^{\sigma p}|D^\sigma g^{\frac{b_0}p}(v)|^p
&\le C\fint_{v(y)}^{v(x)}\left(1+\frac{G(r^\sigma|D^\sigma v|)}{G(\tau)}\right)g^{b_0}(\tau)\,d\tau\\
&\le C\left(g^{b_0}(v(x))+g^{b_0}(v(y))\right)
+C G(r^\sigma|D^\sigma v|)\fint_{v(y)}^{v(x)}\frac{g^{-\kappa_0}(\tau)}\tau\,d\tau \\
&=C\left(g^{b_0}(v(x))+g^{b_0}(v(y))\right)+CG(r^\sigma|D^\sigma v|)I_{\kappa_0}(v(x),v(y)).
\end{align*}
At this moment, we may get
\begin{align*}
&\quad r^{p\sigma_0}\int_{B_{\rho_1r}}\int_{B_{\rho_1r}}\frac{\left|g^{\frac{b_0}p}(v(x))-g^{\frac{b_0}p}(v(y))\right|^p}{|x-y|^{n+\sigma_0p}}
\,dxdy\\
&=\int_{B_{\rho_1r}}\int_{B_{\rho_1r}}\frac{r^{\sigma p}|D^\sigma g^{\frac{b_0}p}(v)|^p}{|x-y|^n}\left(\frac{|x-y|}r\right)^{(\sigma-\sigma_0)p}\,dxdy\\
&\le C\int_{B_{\rho_1r}}\int_{B_{\rho_1r}}\frac{g^{b_0}(v(x))+g^{b_0}(v(y))}{|x-y|^n}\left(\frac{|x-y|}r\right)^{(\sigma-\sigma_0)p}\,dxdy\\
&\quad+C\int_{B_{\rho_1r}}\int_{B_{\rho_1r}}\frac{G(r^\sigma|D^\sigma v|)I_{\kappa_0}(v(x),v(y))}{|x-y|^n}\left(\frac{|x-y|}r\right)^{(\sigma-\sigma_0)p}\,dxdy\\
&\le C\rho_1^{(\sigma-\sigma_0)p}\int_{B_{\rho_1r}}g^{b_0}(v)\,dx
+C\rho_1^{(\sigma-\sigma_0)p}\int_{B_{\rho_1r}}\int_{B_{\rho_1r}}\frac{G(r^\sigma|D^\sigma v|)I_{\kappa_0}(v(x),v(y))}{|x-y|^n}\,dxdy.
\end{align*}

Merging \eqref{9-3} and \eqref{9-2-2} gives
\[
\int_{B_{\rho_1r}}\int_{B_{\rho_1r}}\frac{G(r^\sigma|D^\sigma v|)I_{\kappa_0}(v(x),v(y))}{|x-y|^n}\,dx dy
\le\frac{C(M+d)}{(\rho_2-\rho_1)^{N_0}}\int_{B_{\rho_2r}}g^{b_0}(v)\,dx.
\]
Then,
\begin{equation}\label{9-2-10}
r^{\sigma_0p}\left[g^{\frac{b_0}p}(v)\right]^p_{W^{\sigma_0,p}(B_{\rho_1r})}
\le\frac{C(M+d)}{(\rho_2-\rho_1)^{N_0}}\int_{B_{\rho_2r}}g^{b_0}(v)\,dx.
\end{equation}
Since $g^{\frac{b_0}p}(v)$ is bounded in $B_r$, $g^{\frac{b_0}p}(v)$ belongs to $L^p(B_{\rho_1r})$ and so $g^{\frac{b_0}p}(v)\in W^{\sigma_0,p}(B_{\rho_1r})$.
Now we employ the fractional Sobolev inequality to have
\begin{align}\label{9-2-11}
\left(\fint_{B_{\rho_1r}}|g^{\frac{b_0}p}(v)|^{p\beta}\,dx\right)^{\frac1\beta}
\le C\left(\fint_{B_{\rho_1r}}|g^{\frac{b_0}p}(v)|^p\,dx
+\frac{(\rho_1r)^{\sigma_0p}}{|B_{\rho_1r}|}\left[g^{\frac{b_0}p}(v)\right]^p_{W^{\sigma_0,p}(B_{\rho_1r})}\right).
\end{align}
It yields from \eqref{9-2-10}, \eqref{9-2-11} that
\begin{align}\label{9-2-12}
\left(\fint_{B_{\rho_1r}}g^{\delta_0}(v)\,dx\right)^{\frac1\beta}
&\le C\left(\fint_{B_{\rho_1r}}g^{b_0}(v)\,dx+\fint_{B_{\rho_1r}}\int_{B_{\rho_1r}}\frac{\Big|g^{\frac{b_0}p}(v(x))-g^{\frac{b_0}p}(v(y))\Big
|^p}{|x-y|^{n+\sigma_0p}}\,dxdy\right) \notag\\
&\le\frac{C(M+d)}{(\rho_2-\rho_1)^{N_0}}\fint_{B_{\rho_2r}}g^{b_0}(v)\,dx,
\end{align}
where we need notice
\[
\frac{|B_{\rho_2r}|}{|B_{\rho_1r}|}=\left(\frac{\rho_2}{\rho_1}\right)^n\le2^n   \quad\text{for }\frac18\le\rho_1<\rho_2\le\frac14.
\]
Eventually, taking the power of $\frac1{b_0}$ on both sides of \eqref{9-2-12} obtains \eqref{9-2-9}.

\textbf{Step 3.} Set
\[
d_r=g^{-1}(N_r)\qquad\text{and}\qquad d_*=\inf_{B_{r/4}}u+d.
\]
We apply Proposition \ref{lem7-3} to $v=u+d$ in $B_{r/2}(z)$, and have
\begin{equation}\label{9-2-13}
\fint_{B_{\frac r2}(z)}h_{z,\frac r2}(v)\,dx
\le C(M+d)h_{z,\frac r2}\bigl(d_*+\mathcal T(v_-)\bigr)
\end{equation}
with
\[
\mathcal T(v_-)=\sup_{\zeta\in B_{3r/8}(z)}\int_0^{\frac r{1024}}
h_{\zeta,\rho}^{-1}\left(\fint_{B_\rho(\zeta)}f_{\frac r2}(v_-;x)\,dx\right)\frac{d\rho}{\rho}
\]
and
\[
f_{\frac r2}(v_-;x)=\int_{B^c_{\frac r2}(z)}\left(\frac{v_-(y)^{p-1}}{|y-z|^{n+sp}}
 +a(x,y)\frac{v_-(y)^{q-1}}{|y-z|^{n+tq}}\right)\,dy.
\]

Let us analyze the tail term. Since $v_-\le u_-$ and $u_-=0$ in $B_r(z)$, the density $f_{\frac r2}(v_-)$ will be bounded as
\[
f_{\frac r2}(v_-;x)\le\int_{B_r^c(z)}\left(\frac{u_-(y)^{p-1}}{|y-z|^{n+sp}}
 +a(x,y)\frac{u_-(y)^{q-1}}{|y-z|^{n+tq}}\right)\,dy\le N_r
\]
for $x\in B_{r/2}(z)$. It is easy to find $B_\rho(\zeta)\subset B_{r/2}(z)$ and $a^-_{z,r}\le a^-_{\zeta,\rho}$ for $\zeta\in B_{\frac{3r}8}(z)$ and $\rho\in(0,\frac r{1024}]$. Thus,
\begin{align*}
h_{\zeta,\rho}\left(\left(\frac\rho r\right)^{\mu_0}\tau\right)=\left(\frac r\rho \right)^{sp-\mu_0(p-1)}\frac{\tau^{p-1}}{r^{sp}}
 +\left(\frac r\rho \right)^{tq-\mu_0(q-1)}a^-_{\zeta,\rho}\frac{\tau^{q-1}}{r^{tq}}\ge h_{z,r}(\tau)
\end{align*}
with $\mu_0=\min\{sp/(p-1),tq/(q-1)\}$. Now we take $\tau=g^{-1}(N_r)=h^{-1}_{z,r}(N_r)$ and so we get
\begin{align*}
h_{\zeta,\rho}^{-1}(N_r)
&\le h_{\zeta,\rho}^{-1}\left(h_{\zeta,\rho}\left(\left(\frac\rho r\right)^{\mu_0}g^{-1}(N_r)\right)\right)=\left(\frac\rho r\right)^{\mu_0}g^{-1}(N_r).
\end{align*}
Consequently, there holds
\begin{align*}
\mathcal T(v_-)&\le\sup_{\zeta\in B_{\frac{3r}8}(z)}\int_0^{\frac r{1024}}h_{\zeta,\rho}^{-1}(N_r)\frac{d\rho}{\rho}\le d_r\int_0^{\frac r{1024}}\left(\frac\rho r\right)^{\mu_0}\frac{d\rho}{\rho}=Cd_r
\end{align*}
with $d_r=g^{-1}(N_r)$. Due to $d_r\le d\le d_*$, combining \eqref{9-2-13} and the last inequality, we derive
\begin{equation}\label{9-2-14}
\fint_{B_{\frac r2}(z)}h_{z,\frac r2}(v)\,dx\le C(M+d)h_{z,\frac r2}(d_*).
\end{equation}

Thanks to
\[
g(\tau)=h_{z,r}(\tau)\le\frac{\tau^{p-1}}{r^{sp}}+a^-_{z,\frac r2}\frac{\tau^{q-1}}{r^{tq}}
=:\widehat g(\tau)\asymp h_{z,\frac r2}(\tau),
\]
for $v\ge d_*$ we can justify
\begin{align}\label{9-2-15}
\frac{g(v)}{g(d_*)}
&=\frac{(v/d_*)^{p-1}+a^-_{z,r}r^{sp-tq}(v/d_*)^{q-1}}{1+a^-_{z,r}r^{sp-tq}d_*^{q-p}} \notag\\
&\le\frac{(v/d_*)^{p-1}+a^-_{z,\frac r2}r^{sp-tq}(v/d_*)^{q-1}}{1+a^-_{z,\frac r2}r^{sp-tq}d_*^{q-p}}=\frac{\widehat g(v)}{\widehat g(d_*)}\le\frac{h_{z,\frac r2}(v)}{h_{z,\frac r2}(d_*)}.
\end{align}
It follows from \eqref{9-2-14}, \eqref{9-2-15} that
\[
\fint_{B_{\frac r4}(z)}g(v)\,dx\le C(M+d)g(d_*).
\]
Finally, taking $\rho_1=\frac18$, $\rho_2=\frac14$ in \eqref{9-2-9} and using H\"older inequality, we get
\begin{align*}
\left(\fint_{B_{\frac r8}}g^{\delta_0}(v)\,dx\right)^{\frac1{\delta_0}}
&\le C(M+d)\left(\fint_{B_{\frac r4}}g^{b_0}(v)\,dx\right)^{\frac1{b_0}}\\
&\le C(M+d)\fint_{B_{\frac r4}}g(v)\,dx\le C(M+d)g(d_*),
\end{align*}
as desired.
\end{proof}

We now take the measure data into account, and establish a source-mass estimate with the help of Proposition \ref{pro9-2}.

\begin{lemma}\label{lem9-3}
 Let $u$ fulfill the assumptions of Proposition \ref{pro9-2}, and assume $\mathcal L u=\mu\ge0$ in $B_r(z)$ as a Radon measure. Then
\[
\frac{\mu(B_{r/32}(z))}{|B_r|}\le C(M+d_r)h_{z,r}\left(\inf_{B_{r/4}(z)}u+d_r\right),
\]
where $d_r=h_{z,r}^{-1}(N_r)$ and $C(M+d_r)>0$ depends on \emph{structural data} and $M+d_r$.
\end{lemma}

\begin{proof}
 We only give the proof of this lemma for $s\le t$, because the case $s>t$ is even easier by means of $\eqref{eq:a-regular}_2$ and $\eqref{pq}_2$. Let $d=d_r+\epsilon$ and $d_*=\inf_{B_{r/4}}u+d$. Take $\kappa\in(0,1)$ such that
\[
1+\kappa(q-1)\le\delta_0
\]
with $\delta_0$ from Proposition \ref{pro9-2}. Take a cut-off function $\eta\in C_0^\infty(B_{r/16}(z))$ satisfying $0\le\eta\le1$, $\eta\equiv1$ in $B_{r/32}(z)$, $\eta=0$ on $B_{3r/64}^c(z)$ and $|\nabla\eta|\le\frac Cr$. Then we get
\begin{align}\label{9-3-1}
\int_{B_r}\eta\,d\mu &=\int_{B_{r/16}}\int_{B_{r/16}}\Big[J_{p-1}(u(x)-u(y))\overline K_p+ J_{q-1}(u(x)-u(y))\overline K_q\Big](\eta(x)-\eta(y))\,dxdy\notag\\
&\quad+2\int_{B_{r/16}^c}\int_{B_{r/16}}\Big[J_{p-1}(u(x)-u(y))\eta(x)\overline K_p+J_{q-1}(u(x)-u(y))\eta(x)\overline K_q\Big]\,dxdy\notag\\
&=:I_1+2I_2,
\end{align}
with $\overline K_p:=K_{sp}(x,y)$ and $\overline K_q:=a(x,y)K_{tq}(x,y)$. Here and in what follows, we drop the center $z$ of balls.

Now set $v=u+d$. We first deal with $I_1$. An application of H\"older inequality gives
\begin{align}\label{9-3-2}
I_1&\le\sum_{m\in\{p,q\}}\int_{B_{r/16}}\int_{B_{r/16}}|v(x)-v(y)|^{m-1}|\eta(x)-\eta(y)|\overline K_m\,dx\,dy\notag\\
&\le\sum_{m\in\{p,q\}}\left(\int_{B_{r/16}}\int_{B_{r/16}}|v(x)-v(y)|^m I_\kappa(v(x),v(y))\overline K_m\,dxdy\right)^{\frac{m-1}m}\notag\\
&\qquad\times\left(\int_{B_{r/16}}\int_{B_{r/16}}|\eta(x)-\eta(y)|^m I_\kappa(v(x),v(y))^{1-m}\overline K_m\,dx dy\right)^{\frac1m}\notag\\
&=: \sum_{m\in\{p,q\}}E_m^{\frac{m-1}m}S_m^{\frac1m}.
\end{align}
We consider $S_m$. Let $V=\max\{v(x),v(y)\}$ for simplicity. Then
\[
I_\kappa(v(x),v(y))\ge g^{-\kappa}(V)/V.
\]
Recalling $|\nabla\eta|\le\frac Cr$ and $\eqref{eq:a-regular}_1$, we evaluate
\begin{align*}
S_q&\le\frac C{r^q}\int_{B_{r/16}}\int_{B_{r/16}}\left(\frac{g^{-\kappa}(V)}V\right)^{1-q}\frac{a(x,y)}{|x-y|^{n+tq-q}}\,dx dy\\
&\le\frac C{r^q}\int_{B_{r/16}}\int_{B_{r/16}}a(x,y)\frac{(v(x)g^\kappa(v(x)))^{q-1}+(v(y)g^\kappa(v(y)))^{q-1}}{|x-y|^{n+tq-q}}\,dxdy\\
&\le\frac C{r^q}\int_{B_{r/16}}\int_{B_{r/16}}(a_{z,r}^-+[a]_\alpha r^\alpha)\frac{(v(x)g^\kappa(v(x)))^{q-1}}{|x-y|^{n+tq-q}}\,dxdy\\
&\le\frac C{r^{tq}}\int_{B_{r/16}}(a_{z,r}^-+r^\alpha)(v(x)g^\kappa(v(x)))^{q-1}\,dx.
\end{align*}
Furthermore, we exploit the fact that $tq\le sp+\alpha$, $r\le1$ and $0\le u\le M$ in $B_r$ to infer
\begin{align*}
S_q&\le C\int_{B_{r/16}}\left(a_{z,r}^-\frac{v^{q-1}}{r^{tq}}\right)g^{\kappa(q-1)}(v)\,dx
+C\int_{B_{r/16}}(r^{\alpha-tq+sp}v^{q-p})\frac{v^{p-1}}{r^{sp}}g^{\kappa(q-1)}(v)\,dx\\
&\le C\int_{B_{r/16}}g^{1+\kappa(q-1)}(v)\,dx+C(M+d)\int_{B_{r/16}}g^{1+\kappa(q-1)}(v)\,dx\\
&\le C(M+d)\int_{B_{r/16}}g^{1+\kappa(q-1)}(v)\,dx.
\end{align*}
Analogously,
\[
S_p\le C\int_{B_{r/16}}g^{1+\kappa(p-1)}(v)\,dx.
\]
Noting $1+\kappa(p-1)\le1+\kappa(q-1)\le\delta_0$, we can utilize H\"older inequality and \eqref{9-2-1} to derive
\begin{align*}
\int_{B_{r/16}}g^{1+\kappa(m-1)}(v)\,dx
\le|B_{r/16}|\left(\fint_{B_{r/16}}g^{\delta_0}(v)\,dx\right)^{\frac{1+\kappa(m-1)}{\delta_0}}
&\le C(M+d)|B_r| g(d_*)^{1+\kappa(m-1)}.
\end{align*}
 Namely,
\begin{equation}\label{9-3-3}
S_m\le C(M+d)|B_r| g(d_*)^{1+\kappa(m-1)} \quad\text{for }  m\in\{p,q\}.
\end{equation}

Next, we concentrate on $E_m$. The inequality \eqref{9-2-2} will be invoked to estimate $E_m$. Choose a cut-off function $\widetilde\eta\in C_0^\infty(B_{3r/32})$ such that $0\le\widetilde\eta\le1$, $\widetilde\eta\equiv1$ in $B_{r/16}$ and $|\nabla\widetilde\eta|\le\frac Cr$. Then we take $\widetilde\phi=g^{-\kappa}(v)\widetilde\eta^q$ as an admissible test function, so that we may apply \eqref{9-2-2} to get
\begin{align*}
&\quad\int_{B_{r/16}}\int_{B_{r/16}}\left(\frac{|v(x)-v(y)|^p}{|x-y|^{n+sp}}+a(x,y)\frac{|v(x)-v(y)|^q}{|x-y|^{n+tq}}\right)
I_\kappa(v(x),v(y))\,dxdy \\
&\le C(M+d)\int_{B_{r/8}}g^{1-\kappa}(v)\,dx.
\end{align*}
That is,
\[
E_p+E_q\le C(M+d)\int_{B_{r/8}}g^{1-\kappa}(v)\,dx.
\]
In view of $0<1-\kappa<1\le\delta_0$, employing H\"older inequality and \eqref{9-2-1} yields
\begin{align*}
\int_{B_{r/8}}g^{1-\kappa}(v)\,dx
\le|B_{r/8}|\left(\fint_{B_{r/8}}g^{\delta_0}(v)\,dx\right)^{\frac{1-\kappa}{\delta_0}}
\le C(M+d)|B_r| g^{1-\kappa}(d_*)
\end{align*}
and thus
\begin{equation}\label{9-3-4}
E_m\le C(M+d)|B_r| g^{1-\kappa}(d_*)   \quad\text{for } m\in\{p,q\}.
\end{equation}
It follows from \eqref{9-3-2}--\eqref{9-3-4} that
\begin{align}\label{9-3-5}
I_1&\le\sum_{m\in\{p,q\}}\left(C(M+d)|B_r| g^{1-\kappa}(d_*)\right)^{\frac{m-1}m}\left(C(M+d)|B_r| g(d_*)^{1+\kappa(m-1)}\right)^{\frac1m} \nonumber\\
&\le C(M+d)|B_r| g(d_*).
\end{align}

Finally, let us treat $I_2$. Because of $\operatorname{supp}\eta\subset B_{3r/64}$ and
\[
 J_{m-1}(v(x)-v(y))\le(v(x)+v_-(y))^{m-1}\le C_m(v^{m-1}(x)+u_-^{m-1}(y)),
\]
we find that
\begin{align*}
I_2&=\int_{B_{r/16}^c}\int_{B_{3r/64}}\left[ J_{p-1}(v(x)-v(y))K_{sp}(x,y)+a(x,y) J_{q-1}(v(x)-v(y))K_{tq}(x,y)\right]\,dxdy\\
&\le C\int_{B_{r/16}^c}\int_{B_{3r/64}}\left(\frac{v^{p-1}(x)+u_-^{p-1}(y)}{|x-y|^{n+sp}}+a(x,y)\frac{v^{q-1}(x)+u_-^{q-1}(y)}{|x-y|^{n+tq}}
\right)\,dxdy.
\end{align*}
The subsequent treatment of the last double integral is almost identical to that of \eqref{9-2-6}. So we directly present the estimates below,
\begin{align*}
\int_{B_{r/16}^c}\int_{B_{3r/64}}\left(\frac{v^{p-1}(x)}{|x-y|^{n+sp}}+a(x,y)\frac{v^{q-1}(x)}{|x-y|^{n+tq}}\right)\,dx dy
&\le C(M+d)\int_{B_{r/8}}g(v)\,dx  \\
&\le C(M+d)|B_r| g(d_*),
\end{align*}
where in the last inequality \eqref{9-2-1} was used, and
\begin{align*}
\int_{B_{\frac r{16}}^c}\int_{B_{\frac{3r}{64}}}\left(\frac{u_-^{p-1}(y)}{|x-y|^{n+sp}}+a(x,y)\frac{u_-^{q-1}(y)}{|x-y|^{n+tq}}\right)\,dx dy\le C|B_r| N_r\le C|B_r| g(d)\le C|B_r| g(d_*).
\end{align*}
Hence,
\begin{equation}\label{9-3-6}
I_2\le C(M+d)|B_r| g(d_*).
\end{equation}

Combining \eqref{9-3-5}, \eqref{9-3-6} with \eqref{9-3-1}, we arrive at
\[
\mu(B_{r/32})\le\int_{B_r}\eta\,d\mu\le C(M+d)|B_r| g(d_*).
\]
Observe that all $C(M+d)>0$ above and $g(d_*)$ are uniform for $\epsilon\in(0,1)$, with the permitted dependence on $M+d_r+1$. Thus we may send $\epsilon\to0$ in the last inequality so that we verify the desired result.
\end{proof}

By applying Lemma \ref{lem9-3} iteratively, we get the following Wolff potential-type estimate for supersolutions.

\begin{proposition}\label{pro9-4}
 Suppose $u\ge0$ in $\mathbb R^n$ is a supersolution with $\mathcal L u=\mu\ge0$ in $B_{r_0}(z)$. Assume also $u\le M$ in $B_{r_0}(z)$ and $r_0\le1$. Then at each Lebesgue point $z$ of $u$, it holds that
\begin{equation}\label{9-4-0}
\int_0^{r_0/32}h_{z,r}^{-1}\left(\frac{\mu(B_r)}{|B_r|}\right)\,\frac{dr}{r}\le C(M)u(z),
\end{equation}
where $C(M)\ge1$ depends only on \emph{structural data} and $M$.
\end{proposition}

\begin{proof}
 We only give the proof of this lemma for $s\le t$, because the case $s>t$ is even easier by means of $tq\le sp$ and $a(\cdot)\le \|a\|_{L^\infty}$. For $j=0,1,2,\cdots$, let $r_j=\dfrac{r_0}{32^j}$, $B_j=B_{r_j}(z)$, $g_j(\cdot)=h_{z,r_j}(\cdot)$ and
\[
m_j=\inf_{B_j}u,\quad\Delta_j=m_{j+1}-m_j>0,\quad m_\infty=\lim_{j\to\infty}m_j\le M.
\]
Observe that $m_\infty=\lim_{j\to\infty}m_j\le u(z)$ at a Lebesgue point $z$ of $u$.

Now apply Lemma \ref{lem9-3} to $v_j:=u-m_j$ in $B_j$. Then we have
\begin{equation}\label{9-4-1}
\frac{\mu(B_{r_j/32})}{|B_{r_j}|}\le C(M+T_j)g_j\left(\inf_{B_{r_j/4}}v_j+T_j\right),
\end{equation}
where $T_j:=g_j^{-1}(N_{r_j})$ with
\[
N_{r_j}=\sup_{B_{r_j/2}}\int_{B_{r_j}^c}\left(\frac{(v_j)_-^{p-1}(y)}{|y-z|^{n+sp}}+a(x,y)\frac{(v_j)_-^{q-1}(y)}{|y-z|^{n+tq}}\right)\,dy.
\]
We first analyze the term $N_{r_j}$. For $x\in B_{r_j/2}$ and $y\in B_j^c$, by $\eqref{eq:a-regular}_1$,
\begin{align}\label{9-4-2}
a(x,y)=a_{z,r_j}^-+a(x,y)-a_{z,r_j}^-\le a_{z,r_j}^-+[a]_\alpha(2r_j+2|y-z|)^\alpha
\le a_{z,r_j}^-+4[a]_\alpha|y-z|^\alpha.
\end{align}Since $u$ is globally nonnegative and $u\le M$ in $B_{r_0}(z)$, there holds that $(v_j)_-(y)=(u(y)-m_j)_-\le m_j\le M$ and then
\begin{align*}
N_{r_j}&\le\sup_{x\in B_{r_j/2}}\int_{B_j^c}\left(\frac{M^{p-1}}{|y-z|^{n+sp}}+a(x,y)\frac{M^{q-1}}{|y-z|^{n+tq}}\right)\,dy\\
&\le\int_{B_j^c}\left(\frac{M^{p-1}}{|y-z|^{n+sp}}+(a_{z,r_j}^-+4[a]_\alpha|y-z|^\alpha)\frac{M^{q-1}}{|y-z|^{n+tq}}\right)\,dy\\
&=C\left(\frac{M^{p-1}}{r_j^{sp}}+a_{z,r_j}^-\frac{M^{q-1}}{r_j^{tq}}\right)+C\frac{M^{q-1}}{r_j^{tq-\alpha}}\\
&\le \bar C(M)\left(\frac{M^{p-1}}{r_j^{sp}}+a_{z,r_j}^-\frac{M^{q-1}}{r_j^{tq}}\right)
=\bar C(M)g_j(M),
\end{align*}
where we used $\eqref{pq}_1$ and $r_j\le1$.
Thus, we can find
\[
T_j\le g_j^{-1}(\bar C(M)g_j(M))\le \bar C(M)^{\frac1{p-1}}M=:C(M)M
\]
for any $j\ge0$. Moreover, the constant $C(M+T_j)$ in \eqref{9-4-1} remains uniform in $j$, i.e., $C(M+T_j)\le C(M)$ for any $j\ge0$. Notice $g_{j+1}(\cdot)\ge g_j(\cdot)$ by $r_{j+1}\le r_j$ and $a_{z,r_{j+1}}^-\ge a_{z,r_j}^-$. Then, \eqref{9-4-1} could become
\begin{align}\label{9-4-3}
g_{j+1}^{-1}\left(\frac{\mu(B_{j+1})}{|B_{r_{j+1}}|}\right)
&\le g_j^{-1}\left(C(M)g_j\left(\inf_{B_{r_j/4}}v_j+T_j\right)\right)\notag\\
&\le C(M)\left(\inf_{B_{r_j/4}}v_j+T_j\right)\notag \\
&\le C(M)\left(\inf_{B_{j+1}}u-\inf_{B_j}u+T_j\right)
=C(M)(\Delta_j+T_j),
\end{align}
where $C(M)\ge1$ depends on $n,p,q,s,t,\Lambda,\alpha,[a]_\alpha$ and $M$.

In the sequel, let us handle the term $T_j$ in the last display. According to the definition of $T_j$, we first evaluate the nonlocal integral in $N_{r_j}$ as
\begin{align*}
&\quad \int_{B_{r_j}^c}\left(\frac{(v_j)_-^{p-1}(y)}{|y-z|^{n+sp}}+a(x,y)\frac{(v_j)_-^{q-1}(y)}{|y-z|^{n+tq}}\right)\,dy \\
&=\left(\int_{B_{r_0}^c}+\sum_{i=0}^{j-1}\int_{B_{r_i}\setminus B_{r_{i+1}}}\right)
\left[\frac{(v_j)_-^{p-1}(y)}{|y-z|^{n+sp}}+a(x,y)\frac{(v_j)_-^{q-1}(y)}{|y-z|^{n+tq}}\right]\,dy.
\end{align*}
We present some simple facts that
\[
(v_j)_-(y)=(u(y)-m_j)_-\le m_j-m_i  \quad\text{on the annulus }B_i\setminus B_{i+1},
\]
and
\[
a(x,y)\le a_{z,r_i}^-+4[a]_\alpha r_i^\alpha  \quad\text{for }x\in B_{r_j/2}\text{ and }y\in B_{r_i}.
\]
Thereby, exploiting $r_i\le1$, $r_i^{\alpha-tq}\le r_i^{-sp}$ with $tq\le sp+\alpha$, and $(m_j-m_i)^{q-p}\le(2M)^{q-p}$, we derive
\begin{align*}
&\quad\int_{B_i\setminus B_{i+1}}\left(\frac{(v_j)_-^{p-1}(y)}{|y-z|^{n+sp}}+a(x,y)\frac{(v_j)_-^{q-1}(y)}{|y-z|^{n+tq}}\right)\,dy \\
&\le C\left[\frac{(m_j-m_i)^{p-1}}{r_j^{sp}}+a_{z,r_i}^-\frac{(m_j-m_i)^{q-1}}{r_i^{tq}}+[a]_\alpha\frac{(m_j-m_i)^{q-1}}{r_i^{tq-\alpha}}\right]\\
&\le C(M)g_i(m_j-m_i)
\end{align*}
for $x\in B_{r_j/2}$. As \eqref{9-4-2}, for $x\in B_{r_j/2}$ and $y\in B_{r_0}^c$, we also have $a(x,y)\le a_{z,r_0}^-+4[a]_\alpha|y-z|^\alpha$.
Due to $u\ge0$ in $\mathbb R^n$, $(u-m_j)_-\le m_j$ on $B_{r_0}^c$. So employing $\eqref{pq}_1$, $r_0\le1$ and $m_j\le M$ again, we estimate
\begin{align*}
&\quad\int_{B_{r_0}^c}\left(\frac{(v_j)_-^{p-1}(y)}{|y-z|^{n+sp}}+a(x,y)\frac{(v_j)_-^{q-1}(y)}{|y-z|^{n+tq}}\right)\,dy\\
&\le\int_{B_{r_0}^c}\left[\frac{m_j^{p-1}}{|y-z|^{n+sp}}+(a_{z,r_0}^-+4[a]_\alpha|y-z|^\alpha)\frac{m_j^{q-1}}{|y-z|^{n+tq}}\right]\,dy\\
&\le C\left(\frac{m_j^{p-1}}{r_0^{sp}}+a_{z,r_0}^-\frac{m_j^{q-1}}{r_0^{tq}}+[a]_\alpha\frac{m_j^{q-1}}{r_0^{tq-\alpha}}\right)\\
&\le C(M)g_0(m_j).
\end{align*}

As stated above, we verify
\[
N_{r_j}\le C(M)\left[g_0(m_j)+\sum_{i=0}^{j-1}g_i(m_j-m_i)\right]
\]
with $C(M)\ge1$ depending on $n,p,q,s,t,\Lambda,\alpha,[a]_\alpha$ and $M$. For $i<j$, remember $r_j<r_i$ and $a_{z,r_i}^-\le a_{z,r_j}^-$. Take $\nu\in\big(0,\frac12\min\{\frac{sp}{p-1},\frac{tq}{q-1}\}\big]$. Then after basic manipulations,
\begin{align*}
g_i(\tau)&=\frac{\tau^{p-1}}{r_i^{sp}}+a_{z,r_i}^-\frac{\tau^{q-1}}{r_i^{tq}} \\
&\le\lambda^{-\eta(j-i)}
\left[\frac{(\lambda^{-\nu(j-i)}\tau)^{p-1}}{r_j^{sp}}+a_{z,r_j}^-\frac{(\lambda^{-\nu(j-i)}\tau)^{q-1}}{r_j^{tq}}\right]
=\lambda^{-\eta(j-i)}g_j(\lambda^{-\nu(j-i)}\tau)
\end{align*}
with $\lambda=32$ and $\eta=\min\{sp-\nu(p-1),tq-\nu(q-1)\}>0$. Consequently, by letting
\[
A_j=\lambda^{-\nu j}m_j+\sum_{i=0}^{j-1}\lambda^{-\nu(j-i)}(m_j-m_i),
\]
we obtain
\begin{align*}
N_{r_j}&\le C(M)\left[\lambda^{-\eta j}g_j(\lambda^{-\nu j}m_j)+\sum_{i=0}^{j-1}\lambda^{-\eta(j-i)}g_j(\lambda^{-\nu(j-i)}(m_j-m_i))\right]\\
&\le C(M)\left(\lambda^{-\eta j}+\sum_{i=0}^{j-1}\lambda^{-\eta(j-i)}\right)g_j(A_j)\\
&\le C(M)g_j(A_j)\\
&\le g_j(C(M)^{\frac1{p-1}}A_j),
\end{align*}
and further
\begin{align*}
T_j\le g_j^{-1}\left(g_j(C(M)^{\frac1{p-1}}A_j)\right)=
C(M)\left[\lambda^{-\nu j}m_j+\sum_{i=0}^{j-1}\lambda^{-\nu(j-i)}(m_j-m_i)\right].
\end{align*}
Summing this inequality over all $j\ge0$,
\begin{align*}
\sum_{j=0}^{\infty}T_j
&\le C(M)\sum_{j=0}^{\infty}\lambda^{-\nu j}m_j+C(M)\sum_{j=1}^{\infty}\sum_{i=0}^{j-1}\lambda^{-\nu(j-i)}(m_j-m_i)\\
&\le C(M)m_\infty+C(M)\sum_{k=1}^{\infty}\lambda^{-\nu k}\sum_{j= k}^{\infty}(m_j-m_{j-k}) \\
&=C(M)m_\infty+C(M)\sum_{k=1}^{\infty}\lambda^{-\nu k}\sum_{j= k}^{\infty}\sum_{l=j-k}^{j-1}\Delta_l\\
&\le C(M)m_\infty+C(M)\sum_{k=1}^{\infty}k\lambda^{-\nu k}\sum_{l=0}^{\infty}\Delta_l\\
&\le C(M)m_\infty\left(1+\sum_{k=1}^{\infty}k\lambda^{-\nu k}\right)\\
&\le C(M)m_\infty.
\end{align*}
At this stage, summing \eqref{9-4-3} over all $j$ gives
\[
\sum_{j=1}^{\infty}g_j^{-1}\left(\frac{\mu(B_j)}{|B_{r_j}|}\right)\le C(M)m_\infty.
\]

Finally, observe that for $r\in[r_{j+1},r_j]$
\[
h_{z,r}(\cdot)\ge h_{z,r_j}(\cdot)\quad\text{and}\quad\frac{\mu(B_r)}{|B_r|}\le\lambda^n\frac{\mu(B_j)}{|B_{r_j}|}.
\]
Hence,
\[
\int_{r_{j+1}}^{r_j}h_{z,r}^{-1}\left(\frac{\mu(B_r)}{|B_{r}|}\right)\,\frac{dr}{r}\le Cg_j^{-1}\left(\frac{\mu(B_j)}{|B_{r_j}|}\right).
\]
Sum for $j\ge1$ and note $r_1=\frac{r_0}{32}$. This shows \eqref{9-4-0}.
\end{proof}

In the sequel, with the aid of Propositions \ref{pro8-2} and \ref{pro9-2}, we justify the pointwise upper bound in Theorem \ref{lower}.

\smallskip

\begin{proof}[\textbf{Proof of the upper bound in Theorem \ref{lower}}]
Fix a reference ball $B_{2R}(x_0)$. Hereafter, for convenience, we will omit the center, if $x_0$ is the center of balls. Let $M:=\|u\|_{L^\infty(B_{2R})}$. For any $z\in B_{\frac {3R}2}$, set
\[
D=B_{\frac R{16}}(z),\quad L=\frac R{512},  \quad\text{and}\quad r_j=2^{-j}L.
\]
Then $B_{4L}(z)\subset D$ and $Q=\frac{\mathrm{diam}(D)}{L}=64$. Thus according to Proposition \ref{pro8-2} and the definitions of $\mathcal{I}_D,d_j^D(z)$ there, we get
\begin{align}\label{u-1}
u(z)&\le CL^\sigma g_{z,L}^{-1}\left(\left(\fint_Dg_{z,L}^{\widetilde\delta}\left(\frac u{L^\sigma}\right)dx\right)^{\frac1{\widetilde\delta}}\right)
+C\sum_{j=0}^{\infty}h_{z,r_j}^{-1}\left(\fint_{B_{r_j}(z)}\mathfrak{f}_{z,D}(u;x)\,dx\right)
\end{align}
with $g_{z,L}(\cdot)$ coming from \eqref{gzr} and
\[
\mathfrak{f}_{z,D}(u;x)=\int_{D^c}\left[\frac{u(y)^{p-1}}{|y-z|^{n+sp}}+a(x,y)\frac{u(y)^{q-1}}{|y-z|^{n+tq}}\right]dy.
\]
Here $\widetilde\delta$ is a fixed constant in the interval $(1,\min\{\delta_0,\delta\}]$, where $\delta,\delta_0$ is from \eqref{sigma} and Proposition \ref{pro9-2} respectively. Observe an important fact that if $B_r(x)\subset B_{2R}$, by means of \eqref{eq:a-regular}, \eqref{pq} and $u^{q-p}\le M^{q-p}$ in $B_{2R}$,
\begin{equation}\label{u-2}
h_{x_0,2R}(\tau)\le h_{x,r}(\tau)\le C\left(\frac{R}{r},M\right)h_{x_0,2R}(\tau)
\end{equation}
for $0\le \tau\le M$.

Now we consider $\mathfrak{f}_{z,D}(u;x)$. It holds
\begin{align}\label{u-3}
\mathfrak{f}_{z,D}(u;x)&= \left(\int_{B_{2R}^c}+\int_{B_{2R}\setminus D}\right)
\left[\frac{u(y)^{p-1}}{|y-z|^{n+sp}}+a(x,y)\frac{u(y)^{q-1}}{|y-z|^{n+tq}}\right]dy \notag\\
&\le C\int_{B_{2R}^c} \left[\frac{u(y)^{p-1}}{|y-x_0|^{n+sp}}+a(x,y)\frac{u(y)^{q-1}}{|y-x_0|^{n+tq}}\right]dy \notag\\
&\quad +C\fint_{B_{2R}}\left(\frac{u(y)^{p-1}}{R^{sp}}+a_{x_0,2R}^-\frac{u(y)^{q-1}}{R^{tq}}\right)dy \notag\\
&=C\mathfrak{f}_{2R}(u;x)+C\fint_{B_{2R}}h_{x_0,2R}(u)\,dy,
\end{align}
where we have used the conditions \eqref{eq:a-regular}, \eqref{pq} as well as $u^{q-p}\le M^{q-p}$. We want to prove the claim
\begin{equation}\label{u-4}
\fint_{B_{2R}}h_{x_0,2R}(u)\,dy\le Ch_{x_0,2R}\left(\inf_{B_R}u\right)
\end{equation}
with $C\ge1$ depending only on \emph{structural data} and $M$. Note that this follows immediately from Proposition \ref{lem7-3} applied with radius $2R$ and the globally nonnegativity of $u$. %Take $x'\in B_R(x_0)$ as a Lebesgue point of $u$. By \eqref{u-2} and H\"older inequality,
%$$
%\fint_{B_{R/8}(x')}h_{x_0,2R}(u)\,dy\le \fint_{B_{R/8}(x')}h_{x',R}(u)\,dy\le \left( \fint_{B_{R/8}(x')}h_{x',R}(u)^{\widetilde{\delta}}\,dy\right)^\frac{1}{\widetilde{\delta}}
%$$
%Applying Proposition \ref{pro9-2} to $u$ in $B_R(x')$, \eqref{u-2} and the last inequality yield
%\begin{align}\label{u-5}
%\fint_{B_{R/8}(x')}h_{x_0,2R}(u)\,dy\le Ch_{x',R}\left(\inf_{B_{R/4}(x')}u\right)\le Ch_{x',R}(u(x'))\le  Ch_{x_0,2R}(u(x')).
%\end{align}
%Define
%$$
%\mathcal{A}=\frac{1}{|B_{2R}|}\int_{B_{2R}\setminus B_{R/8}(x')}h_{x_0,2R}(u)\,dy.
%$$
%For $x\in B_{\frac{R}{4096}}(x')$, it is easy to see
%\begin{align*}
%\widetilde{f}&:=\int_{B_{R/8}^c(x')} \left[\frac{u(y)^{p-1}}{|y-x'|^{n+sp}}+a(x,y)\frac{u(y)^{q-1}}{|y-x'|^{n+tq}}\right]dy \\
%&\ge c\int_{B_{2R}\setminus B_{R/8}(x')} \left(\frac{u(y)^{p-1}}{R^{n+sp}}+a^-_{x_0,2R}\frac{u(y)^{q-1}}{R^{n+tq}}\right)dy =c\mathcal{A}.
%\end{align*}
%Let $r'=\frac{R}{8192}$ and $r\in[r',2r']$. We now exploit the lower bound estimate in Theorem \ref{lower} to deduce
%$$
%\log2\, h^{-1}_{x',r'}(c\mathcal{A})\le \int^{\frac{R}{16\times 256}}_{r'}h^{-1}_{x',r}\left(\fint_{B_r(x')}\widetilde{f}\,dy \right)\frac{dr}{r}\le Cu(x')
%$$
%and further by \eqref{u-2}
%\begin{equation}\label{u-6}
%\mathcal{A}\le Ch_{x',r'}(u(x'))\le Ch_{x_0,2R}(u(x')).
%\end{equation}
%Thus, from \eqref{u-5} and \eqref{u-6}, we get
%\begin{equation}\label{u-7}
%\fint_{B_{2R}}h_{x_0,2R}(u)\,dy\le Ch_{x_0,2R}(u(x')).
%\end{equation}
%The inequality \eqref{u-4} could follow by sending $u(x')$ to $\inf_{B_R}u$.

Next, merging \eqref{u-3} and \eqref{u-4} yields
$$
\mathfrak{f}_{z,D}(u;x)\le C\mathfrak{f}_{2R}(u;x)+Ch_{x_0,2R}\left(\inf_{B_R}u\right).
$$
For simplicity, set
$$
K=\inf_{B_R}u, \ \ \beta'=\min\{sp,tq\} \quad\text{and } \ \beta=\frac{\beta'}{q-1}.
$$
We may calculate
\begin{align*}
h_{z,r_j}^{-1}\left(\fint_{B_{r_j}(z)}\mathfrak{f}_{z,D}(u;x)\,dx\right)
\le Ch_{z,r_j}^{-1}\left(\fint_{B_{r_j}(z)}\mathfrak{f}_{2R}(u;x)\,dx\right)+Ch_{z,r_j}^{-1}\left(h_{x_0,2R}(K)\right)
\end{align*}
with
\begin{align*}
h_{z,r_j}^{-1}\left(h_{x_0,2R}(K)\right)\le h_{z,r_j}^{-1}\left(\left( \frac{r_j}{R} \right)^{\beta'}h_{z,r_j}(K)\right) \le C\left( \frac{r_j}{R} \right)^{\beta}K,
\end{align*}
where we employed the relation $a^-_{x_0,2R}\le a^-_{z,r_j}$ and $r_j/R\le1$. Therefore, for $r\in[r_j,2r_j]$, it follows from $a^-_{z,r}\le a^-_{z,r_j}$ that
\begin{align*}
h_{z,r_j}^{-1}\left(\fint_{B_{r_j}(z)}\mathfrak{f}_{z,D}(u;x)\,dx\right)
&\le C\int^{2r_j}_{r_j}h_{z,r_j}^{-1}\left(\fint_{B_{r_j}(z)}\mathfrak{f}_{2R}(u;x)\,dx\right)\frac{dr}{r}+CK \int^{2r_j}_{r_j}\left(\frac{r_j}{R}\right)^\beta\,\frac{dr}{r} \\
&\le C\int^{2r_j}_{r_j}h_{z,r}^{-1}\left(\fint_{B_{r}(z)}\mathfrak{f}_{2R}(u;x)\,dx\right)\frac{dr}{r}+CK \int^{2r_j}_{r_j}\left(\frac{r}{R}\right)^\beta\,\frac{dr}{r}.
\end{align*}
Noting $2L=\frac R{256}$,
\begin{align}\label{u-8}
\sum_{j=0}^{\infty}h_{z,r_j}^{-1}\left(\fint_{B_{r_j}(z)}\mathfrak{f}_{z,D}(u;x)\,dx\right)
&\le C\int_0^{\frac R{256}}h_{z,r}^{-1}\left(\fint_{B_r(z)}\mathfrak{f}_{2R}(u;x)\,dx\right)\frac{dr}{r}+CK \int^{\frac R{256}}_0\left(\frac{r}{R}\right)^\beta\,\frac{dr}{r} \notag\\
&=C\mathbf W^{\mathfrak{f}_{2R}(u)}(z,R/256)+CK.
\end{align}

In what follows, we treat the initial modular average in \eqref{u-1}. By the definition of $g_{z,L}(\cdot)$, we find
\begin{equation}\label{u-9}
g_{z,L}\left(\frac\tau{L^\sigma}\right)=L^\sigma h_{z,L}(\tau).
\end{equation}
So by setting $\tau=h_{z,L}^{-1}(A)$,
\[
L^\sigma A=g_{z,L}\left(\frac\tau{L^\sigma}\right)\ \Rightarrow\ g_{z,L}^{-1}(L^\sigma A)=\frac\tau{L^\sigma},
\]
that is,
\begin{equation}\label{u-10}
h_{z,L}^{-1}(A)=L^\sigma g_{z,L}^{-1}(L^\sigma A).
\end{equation}
Combining \eqref{u-9} and \eqref{u-10}, we have
\begin{align*}%\label{u-4}
L^\sigma g_{z,L}^{-1}\left(\left(\fint_Dg_{z,L}^{\widetilde\delta}\left(\frac u{L^\sigma}\right)dx\right)^{\frac1{\widetilde\delta}}\right)&= L^\sigma g_{z,L}^{-1}\left(L^\sigma\left(\fint_Dh_{z,L}^{\widetilde\delta}(u)\,dx\right)^{\frac1{\widetilde\delta}}\right)
 \notag\\
&=h_{z,L}^{-1}\left(\left(\fint_Dh_{z,L}^{\widetilde\delta}(u)\,dx\right)^{\frac1{\widetilde\delta}}\right)
\end{align*}
with $D=B_{R/16}(z)$. Invoking Proposition \ref{pro9-2} in $B_{R/2}(z)$ and \eqref{u-2} derives
\begin{align*}
\left(\fint_{B_{R/16}(z)}h_{z,L}^{\widetilde{\delta}}(u)\,dx\right)^{\frac1{\widetilde{\delta}}}&\le C
\left(\fint_{B_{R/16}(z)}h_{z,R/2}^{\widetilde{\delta}}(u)\,dx\right)^{\frac1{\widetilde{\delta}}}\\
 &\le Ch_{z,R/2}\left(\inf_{B_{R/8}(z)}u\right)\le Ch_{x_0,2R}\left(\inf_{B_{R/8}(z)}u\right).
\end{align*}
Moreover, by \eqref{u-4} we can find
\begin{align*}
  h_{x_0,2R}\left(\inf_{B_{R/8}(z)}u\right)&\le \fint_{B_{R/8}(z)}h_{x_0,2R}(u)\,dx \\
 & \le C\fint_{B_{2R}}h_{x_0,2R}(u)\,dx\le Ch_{x_0,2R}\left(\inf_{B_R}u\right).
\end{align*}
Hence,
$$
h_{z,L}^{-1}\left(\left(\fint_Dh_{z,L}^{\widetilde\delta}(u)\,dx\right)^{\frac1{\widetilde\delta}}\right)\le Ch_{z,L}^{-1}\left(h_{x_0,2R}\left(\inf_{B_R}u\right)\right).
$$
Since $L<2R$ and $a^-_{x_0,2R}\le a^-_{z,L}$,
$$
h_{z,L}(\tau)\ge h_{x_0,2R}(\tau) \quad\text{and then}\quad h^{-1}_{z,L}(\tau)\le h^{-1}_{x_0,2R}(\tau).
$$
Thereby, we obtain
\begin{align}\label{u-11}
L^\sigma g_{z,L}^{-1}\left(\left(\fint_Dg_{z,L}^{\widetilde\delta}\left(\frac u{L^\sigma}\right)dx\right)^{\frac1{\widetilde\delta}}\right)
\le C\inf_{B_R}u.
\end{align}

Now it follows from \eqref{u-1}, \eqref{u-8} and \eqref{u-11} that
\begin{equation*}%\label{u-12}
u(z)\le C\inf_{B_R}u+C\mathbf W^{\mathfrak{f}_{2R}(u)}(z,R/256)\qquad\text{for }z\in B_{3R/2}(x_0),
\end{equation*}
where $C\ge1$ depends only on \emph{structural data} and $M$. Finally, noticing the obvious fact that $\mathbf W^{\mathfrak{f}_{2R}(u)}(z,R/256)\le \mathbf W^{\mathfrak{f}_{R}(u)}(z,R/256)$ by the definition of the density $\mathfrak{f}_{r}(u)$, we finish the proof.
\end{proof}

\smallskip

In the end of this section, we exploit Proposition \ref{pro9-4} to prove the pointwise lower bound estimate in Theorem \ref{lower}. The key point is to obtain a new double phase equation with Lebesgue measure data through truncating the weak solution $u$ to \eqref{main}.

\smallskip

\begin{proof}[\textbf{Proof of the lower bound in Theorem \ref{lower}}]
Take a cutoff function $\eta\in C_0^\infty(B_{15R/8}(x_0))$ with $0\le\eta\le1$ and $\eta\equiv1$ in $B_{7R/4}(x_0)$. Set $v=\eta u$. Then by $u\ge0$ in $\mathbb R^n$ and $u\le M_0:=\|u\|_{L^\infty(B_{2R}(x_0))}$ in $B_{2R}(x_0)$, we can discover $0\le v\le M_0$ in $\mathbb R^n$, $v=u$ in $B_{7R/4}(x_0)$ and $v=0$ on $B_{2R}^c(x_0)$.

In what follows, the center $x_0$ will be dropped for convenience. For $x\in B_{7R/4}(x_0)$, define $f(x)=f_p(x)+f_q(x)$ and
\begin{align*}
f_m(x)&=\int_{B_{2R}}\left[J_{m-1}(u(x)-\eta(y)u(y))-J_{m-1}(u(x)-u(y))\right]K_m(x,y)\,dy\\
&\quad+\int_{B_{2R}^c}\left[2u(x)^{m-1}-J_{m-1}(u(x)-u(y))\right]K_m(x,y)\,dy\\
&=:I_{m1}(x)+I_{m2}(x)
\end{align*}
with $m\in\{p,q\}$, $K_p(x,y)=K_{sp}(x,y)$ and $K_q(x,y)=a(x,y)K_{tq}(x,y)$. Let us analyze basic properties of $f_m$. For $x\in B_{7R/4}$ and $y\in B_{2R}$, via $u(y)\ge0$, $0\le\eta\le1$ and monotonicity of $J_{m-1}$,
\[
J_{m-1}(u(x)-\eta(y)u(y))-J_{m-1}(u(x)-u(y))\ge0.
\]
For $x\in B_{7R/4}$ and $y\in B_{2R}^c$, thanks to $u(x),u(y)\ge0$, there holds
\[
2u(x)^{m-1}-J_{m-1}(u(x)-u(y))\ge c_m u(y)^{m-1}
\]
with the constant $c_m\in(0,1]$. In fact, if $u(y)\le u(x)$, the left side is at least $u(x)^{m-1}$; if $u(y)>u(x)$, using the basic inequality gets
\[
u(y)^{m-1}\le2^{(m-2)_+}\left(u(x)^{m-1}+(u(y)-u(x))^{m-1}\right).
\]
As a consequence,
\[
f_m(x)\ge c_m\int_{B_{2R}^c}u(y)^{m-1}K_m(x,y)\,dy
\]
and then
\begin{align*}
f(x)&\ge c(p,q)\int_{B_{2R}^c}\left[u(y)^{p-1}K_{sp}(x,y)+a(x,y)u(y)^{q-1}K_{tq}(x,y)\right]\,dy =:c_*F_{B_{2R}}(x)\ge0.
\end{align*}

Now we construct a new nonlocal double phase operator $\widetilde {\mathcal L}$ with the same features of the original $\mathcal L$. Denote
\[
\omega_{B_{2R}}(x,y)=1+\ind_{B_{2R}}(x)\ind_{B_{2R}^c}(y)+\ind_{B_{2R}^c}(x)\ind_{B_{2R}}(y)
\]
and
\[
\widetilde K_{sp}(x,y)=\omega_{B_{2R}}(x,y)K_{sp}(x,y),\quad
\widetilde K_{tq}(x,y)=\omega_{B_{2R}}(x,y)K_{tq}(x,y).
\]
Obviously, $\omega_{B_{2R}}(x,y)=\omega_{B_{2R}}(y,x)$, $1\le\omega_{B_{2R}}(x,y)\le2$ and for $x\in B_{2R}$
\begin{equation}\label{LT1}
\widetilde K_{lm}(x,y)=\begin{cases}
K_{lm}(x,y),&y\in B_{2R}\\[2mm]
2K_{lm}(x,y),&y\in B_{2R}^c
\end{cases}
\end{equation}
with $lm\in\{sp,tq\}$. Thus the new kernels $\widetilde K_{sp},\widetilde K_{tq}$ possess the same properties of $K_{sp},K_{tq}$. Define an operator $\widetilde{\mathcal L}$ by
\begin{align*}
\widetilde{\mathcal L}w(x)=\int_{\mathbb R^n}\Big[J_{p-1}(w(x)-w(y))\widetilde K_{sp}(x,y)+a(x,y)J_{q-1}(w(x)-w(y))\widetilde K_{tq}(x,y)\Big]\,dxdy.
\end{align*}
Hence for $x\in B_{7R/4}$, we can formally compute
\begin{align}\label{LT2}
\widetilde{\mathcal L}v(x)&=\widetilde{\mathcal L}v(x)-\mathcal L u(x)\notag\\
&=\int_{\mathbb R^n}\left[J_{p-1}(u(x)-v(y))\widetilde K_{sp}(x,y)-J_{p-1}(u(x)-u(y))K_{sp}(x,y)\right]\,dx dy\notag\\
&\quad+\int_{\mathbb R^n}a(x,y)\left[J_{q-1}(u(x)-v(y))\widetilde K_{tq}(x,y)-J_{q-1}(u(x)-u(y))K_{tq}(x,y)\right]\,dxdy\notag \\
&=f(x)\ge c_*F_{B_{2R}}(x)\ge0,
\end{align}
where we divided $\mathbb R^n$ into $B_{2R}\cup(\mathbb R^n\setminus B_{2R})$ and used \eqref{LT1} together with the definitions of $f$ and $v$.

Next, let us show the function $f(x)$ is locally integrable in $B_{7R/4}$. Through the definition of $f(x)$, we just need examine two integrals $I_{m1},I_{m2}$. Fix a set $K\Subset B_{7R/4}$ arbitrarily. For $I_{m1}$, when $y\in B_{7R/4}$ the integrand is $0$; when $y\in B_{2R}\setminus B_{7R/4}$, the integrand is controlled by $C\frac{M_0^{p-1}}{|x-y|^{n+sp}}$ or $C\frac{M_0^{q-1}}{|x-y|^{n+tq}}$, and moreover
\[
|x-y|\ge\operatorname{dist}(K,B_{7R/4}^c)>0
\]
for $x\in K$ and $y\in B_{2R}\setminus B_{7R/4}$. So $\int_K I_{m1}(x)\,dx<\infty$. As for $I_{m2}(x)$ with $x\in K$, through
\[
|2u(x)^{m-1} - J_{m-1}(u(x)-u(y))| \le 2 M_0^{m-1} + |u(x)-u(y)|^{m-1}
\]
and then
\[
\int_K |I_{q 2}(x)| \,dx \le C \int_K \int_{B_{2R}^c} a(x,y) \frac{M_0^{q-1} + |u(x)-u(y)|^{q-1}}{|x-y|^{n+tq}}\, dy dx,
\]
we can find that by \eqref{eq:a-regular} (along with \(\alpha < tq\) in the case $s\le t$),
\[
M_0^{q-1} \int_K \int_{B_{2R}^c} \frac{a(x,y)}{|x-y|^{n+tq}} \,dy dx < \infty
\]
and that via H\"{o}lder inequality
\begin{align*}
&\quad \int_K \int_{B_{2R}^c} a(x,y) \frac{|u(x)-u(y)|^{q-1}}{|x-y|^{n+tq}} \,dy dx \\
&\le \left( \int_K \int_{B_{2R}^c} \frac{a(x,y)}{|x-y|^{n+tq}} \,dy dx \right)^{\frac{1}{q}} \left( \int_K \int_{B_{2R}^c} \frac{a(x,y) |u(x)-u(y)|^q}{|x-y|^{n+tq}}\, dy dx \right)^{\frac{q-1}{q}} < \infty,
\end{align*}
since \(u\) has finite energy. It is easier to get $\int_K |I_{p2}(x)| \,dx<\infty$. In summary, we have
\[
f \in L_{\rm loc}^1(B_{7R/4}) \quad \text{and} \quad F_{B_{2R}} \in L_{\rm loc}^1(B_{7R/4}).
\]

Hence we could understand the display \eqref{LT2} in the sense of weak solutions. Let \(r_0 = \frac{R}{8}\) and \(z \in B_{\frac{3R}2}(x_0)\) be a Lebesgue point of \(u\). Then, \(B_{r_0}(z) \subset B_{\frac{13R}{8}}(x_0) \subset B_{\frac{7R}{4}}(x_0)\). Therefore, \(v\) satisfies the assumptions of Proposition \ref{pro9-4} with \(\widetilde{\mathcal{L}} v = \mu := f(x)dx \ge 0\) in \(B_{r_0}(z)\). Applying Proposition \ref{pro9-4} gives
\[
C(M_0) v(z) \ge \int_0^{\frac{R}{256}} h_{z,r}^{-1} \left( \frac{\mu(B_r(z))}{|B_r|} \right)\, \frac{dr}{r} \ge \int_0^{\frac{R}{256}} h_{z,r}^{-1} \left( c_* \fint_{B_r(z)} F_{B_{2R}}(x)\, dx \right) \,\frac{dr}{r},
\]
i.e.,
\[
\int_0^{\frac{R}{256}} h_{z,r}^{-1} \left( \fint_{B_r(z)} F_{B_{2R}}(x)\, dx \right)\, \frac{dr}{r} \le C(M_0) u(z).
\]
Here the positive constant \(C(M_0)\) depends only on \(n, p, q, s, t, \Lambda\) and \(M_0\); besides, it depends on $\alpha, [a]_\alpha$ for $s\le t$ or on $\|a\|_{L^\infty}$ for $s>t$. Finally, for $x\in B_{\frac{7R}{4}}(x_0), y\in B^c_{2R}(x_0)$, we may readily find $K_{lm}(x,y)\asymp |y-x_0|^{-n-lm}$ with $lm\in\{sp,tq\}$. Thus, it follows that
\begin{equation}\label{u-12}
\mathbf W^{\mathfrak{f}_{2R}(u)}(z,R/256)\le C u(z)
\end{equation}
for every $z\in B_{3R/2}(x_0)$. 

It remains to show the following estimate
\begin{equation}\label{wpt}
\mathbf W^{\mathfrak{f}_{R}(u)}(z,R/256)\le C\left[\inf_{B_R}u+\mathbf W^{\mathfrak{f}_{2R}(u)}(z,R/256) \right],
\end{equation}
so that we arrive at the desired lower bound in Theorem \ref{lower} through \eqref{u-12} and \eqref{wpt}. 

We have $\mathfrak{f}_{R}(u;x)$,
\begin{align*}
\mathfrak{f}_{R}(u;x)&= \left(\int_{B_{2R}^c}+\int_{B_{2R}\setminus B_R}\right)
\left[\frac{u(y)^{p-1}}{|y-x_0|^{n+sp}}+a(x,y)\frac{u(y)^{q-1}}{|y-x_0|^{n+tq}}\right]dy \notag\\
&\le \mathfrak{f}_{2R}(u;x)+C\fint_{B_{2R}}h_{x_0,2R}(u)\,dy,
\end{align*}
where we have used the conditions \eqref{eq:a-regular}, \eqref{pq} as well as $u^{q-p}\le M^{q-p}$. According to Proposition \ref{lem7-3} with radius $2R$ and the global nonnegativity of $u$, we have
\begin{equation*}%\label{u-4}
\fint_{B_{2R}}h_{x_0,2R}(u)\,dy\le Ch_{x_0,2R}\left(\inf_{B_R}u\right)
\end{equation*}
with $C\ge1$ depending only on \emph{structural data} and $M$. Hence,
$$
\mathfrak{f}_{R}(u;x)\le \mathfrak{f}_{2R}(u;x)+Ch_{x_0,2R}\left(\inf_{B_R}u\right).
$$
Moreover,
\begin{align*}
h_{z,r}^{-1}\left(h_{x_0,2R}\left(\inf_{B_R}u\right)\right)\le h_{z,r}^{-1}\left(\left( \frac{r}{R} \right)^{\beta'}h_{z,r}\left(\inf_{B_R}u\right)\right) \le C\left( \frac{r}{R} \right)^{\frac{\beta'}{q-1}}\inf_{B_R}u
\end{align*}
with $\beta'=\min\{sp,tq\}$. Therefore, we have
\begin{align*}
\mathbf{W}^{\mathfrak{f}_{R}(u)}(z,R/256)
&\le \int_0^{\frac R{256}}h_{z,r}^{-1}\left(\fint_{B_r(z)}\mathfrak{f}_{2R}(u;x)\,dx\right)\frac{dr}{r}+C\inf_{B_R}u \int^{\frac R{256}}_0\left(\frac{r}{R}\right)^\frac{\beta'}{q-1}\,\frac{dr}{r} \notag\\
&=\mathbf W^{\mathfrak{f}_{2R}(u)}(z,R/256)+C\inf_{B_R}u.
\end{align*}
Finally, since $u$ is globally nonnegative, applying \autoref{thmweak} with radius $R/2$ and center
$y=x_0+\frac23(z-x_0)$ yields
\[
\inf_{B_R(x_0)}u
\le C \left(\fint_{B_R(y)}u^{p-1}\,dx\right)^{\frac1{p-1}}
\le C u(z)
\]
for a.e. $z\in B_{3R/2}(x_0)$.
\end{proof}

\section{Harnack inequality in the supercritical regime}
\label{sec:Harnack-nsp}
In this section, we show that the classical elliptic Harnack inequality holds true in the case $sp>n$, proving \autoref{thm:nsp-Harnack}.

The main idea is to obtain an energy estimate for $\log (u+d)$ for any $d \in (0,1]$ and to use Morrey's embedding to show that the oscillation of $\log(u+d)$ is bounded. This implies the Harnack inequality upon sending $d \to 0$. This procedure is very classical in the supercritical case $n < sp$ and goes back to e.g. \cite[Theorem 7.4.1]{PS07}.

\medskip

\begin{proof}[\textbf{Proof of Theorem \ref{thm:nsp-Harnack}}]
 Take a smooth cut-off function $\eta\in C_0^\infty(B_{\frac {3R}2}(x_0))$ such that
\[
0\le\eta\le1,\qquad\eta\equiv1\text{ in }B_{R}(x_0)\qquad\text{and}\qquad|\nabla\eta|\le\frac CR.
\]
For brevity, let $B_R:=B_R(x_0)$ and
\[
g(\tau):=P\tau^{p-1}+Q\tau^{q-1}:=\frac{\tau^{p-1}}{R^{sp}}+a^-_{x_0,R}\frac{\tau^{q-1}}{R^{tq}}=h_{x_0,R}(\tau).
\]
For any $d\in(0,1]$, set
$$
v=u+d \quad\text{and}\quad f(v)=\frac1{g(v)}.
$$
Observe that $v>0$ in $\R^n$, and $v\le \|u\|_{L^\infty(B_{2R})}+1$ in $B_{2R}$. Now we take $\varphi=\eta^qf(v)$ as a test function to obtain
\begin{align*}
0&=\int_{B_{2R}}\int_{B_{2R}}\bigl[J_{p-1}(u(x)-u(y))K_{sp} +a(x,y)J_{q-1}(u(x)-u(y))K_{tq}\bigr](\varphi(x)-\varphi(y))\,dxdy\\
&\quad+2\int_{B_{2R}^c}\int_{B_{2R}}\bigl[J_{p-1}(u(x)-u(y))K_{sp}+a(x,y)J_{q-1}(u(x)-u(y))K_{tq}\bigr]\varphi(x)\,dxdy\\
&=:I_1+2I_2.
\end{align*}
Repeating the proof of the estimate \eqref{9-2-2}, for both cases $s\le t$ and $s>t$, we may arrive at
\begin{equation}\label{H1}
\int_{B_R}\int_{B_R}\left(\frac{|v(x)-v(y)|^{p-1}}{|x-y|^{n+sp}}
 +a(x,y)\frac{|v(x)-v(y)|^{q-1}}{|x-y|^{n+tq}}\right)|f(v(x))-f(v(y))|\,dxdy\le CR^n
\end{equation}
with $C\ge1$ depending on \emph{structural data} and $M:=\|u\|_{L^\infty(B_{2R})}$. %$n,p,q,s,t,\alpha,[a]_\alpha,\|a\|_{L^\infty}$
In fact, it is sufficient to choose $\kappa=1$ in \eqref{9-2-2} and use the inequality \eqref{9-1}.

We next estimate the oscillation of $\log v$ in $B_R$.
First assume that $s\leq t$, $p<q$ and $Q>0$. Set
\[
\ell=\left(\frac{P}{Q}\right)^{\frac1{q-p}},
\qquad U_p=v\wedge\ell,\qquad U_q=v\vee\ell.
\]
By the definition of $\ell$,
\[
g(\tau)\leq
\begin{cases}
2P\tau^{p-1}, & 0<\tau\leq\ell,\\
2Q\tau^{q-1}, & \tau\geq\ell.
\end{cases}
\]
Since $\tau g'(\tau)\geq(p-1)g(\tau)$, we obtain
\[
-f'(\tau)=\frac{g'(\tau)}{g(\tau)^2}
\geq \frac{p-1}{\tau g(\tau)}
\geq
\begin{cases}
\displaystyle\frac{p-1}{2P\tau^p},
    & 0<\tau\leq\ell,\\[2mm]
\displaystyle\frac{p-1}{2Q\tau^q},
    & \tau\geq\ell.
\end{cases}
\]

Let $P_p=P$ and $P_q=Q$. By symmetry, we may assume
that $v(x)>v(y)$. For $m\in\{p,q\}$, the desired
estimate below is trivial if $U_m(x)=U_m(y)$.
Otherwise, it holds
\[
[U_m(y),U_m(x)]\subset[v(y),v(x)].
\]
Moreover, this interval is contained in $(0,\ell]$
if $m=p$ and in $[\ell,\infty)$ if $m=q$.
Consequently, by the previous estimate and
H\"older's inequality,
\begin{align*}
&P_m|v(x)-v(y)|^{m-1}|f(v(x))-f(v(y))|\\
&\quad\geq
\frac{p-1}{2}|U_m(x)-U_m(y)|^{m-1}
\int_{U_m(y)}^{U_m(x)}\tau^{-m}\,d\tau\\
&\quad\geq
\frac{p-1}{2}
\left(\int_{U_m(y)}^{U_m(x)}
\frac{d\tau}{\tau}\right)^m\\
&\quad=
\frac{p-1}{2}
|\log U_m(x)-\log U_m(y)|^m.
\end{align*}

Recalling that $R^{sp}P=1$ and
$R^{tq}Q=a^-_{x_0,R}\leq a(x,y)$ for a.e.
$x,y\in B_R$, we deduce from (6.48) that
\[
R^{sp}[\log U_p]_{W^{s,p}(B_R)}^p
+
R^{tq}[\log U_q]_{W^{t,q}(B_R)}^q
\leq CR^n.
\]
Since $n<sp\leq tq$, the fractional Morrey
inequality yields
\begin{align*}
\osc_{B_R}\log U_p \leq CR^{s-n/p}
[\log U_p]_{W^{s,p}(B_R)}\leq C, \qquad
\osc_{B_R}\log U_q \leq CR^{t-n/q}
[\log U_q]_{W^{t,q}(B_R)}\leq C.
\end{align*}
As $U_pU_q=\ell v$, it follows that
\begin{align}
\label{eq:osc-est}
\osc_{B_R}\log v
\leq
\osc_{B_R}\log U_p
+\osc_{B_R}\log U_q
\leq C.
\end{align}

If $Q=0$, the same argument applies directly to
$v$ using only the computation for $U_p$. If $s\leq t$ and
$p=q$, then
\[
g(\tau)=(P+Q)\tau^{p-1}
\leq 2\max\{P,Q\}\tau^{p-1}.
\]
We repeat the preceding computation with $U=v$ and since
$n<sp\leq tp$, the fractional Morrey inequality yields \eqref{eq:osc-est}.

Finally, if $s>t$, then $tq\leq sp$ and
$a\in L^\infty$. Hence, for $0<\tau\leq M+1$,
\[
g(\tau)
\leq
\left(1+\|a\|_{L^\infty}
R^{sp-tq}(M+1)^{q-p}\right)P\tau^{p-1}
\leq C(M)P\tau^{p-1}.
\]
It follows that
\[
-f'(\tau)\geq\frac{c(M)}{P\tau^p}
\qquad\text{for }0<\tau\leq M+1.
\]
Since $0<v\leq M+1$ in $B_R$, the previous
argument with $U=v$ and the $p$-term in (6.48)
gives
\[
R^{sp}[\log v]_{W^{s,p}(B_R)}^p\leq C(M)R^n.
\]
Then, \eqref{eq:osc-est} follows again from
the fractional Morrey inequality since $sp>n$.

In summary, we conclude from \eqref{eq:osc-est} that, for any $d\in(0,1]$,
\[
\osc_{B_R}\log(u+d)\le C,
\]
that is,
\[
\sup_{B_R}(u+d)\le e^C\inf_{B_R}(u+d).
\]
By sending $d\to0$, we get $\sup_{B_R}u\le C\inf_{B_R}u$, as desired.
\end{proof}

\noindent\textbf{Acknowledgments. }
This work was supported by the National Natural Science Foundation of China (No. 12471128) and the Natural Science Foundation of Heilongjiang Province (No. YQ2025A002). Marvin Weidner was supported by the Deutsche Forschungsgemeinschaft (DFG, German Research Foundation) under Germany's Excellence Strategy - EXC-2047/1--390685813 and through the CRC 1720 ``Analysis of criticality: from complex phenomena to models and estimates'', 53930965. Part of this work was completed while YF was visiting MW at the University of Bonn in Summer 2026.

\noindent\textbf{AI statement. }
AI tools were used exclusively in the final stages of the preparation of this manuscript to check the paper for errors and inconsistencies, and to improve the exposition.

\noindent\textbf{Conflict of interest. }
The authors declare that they have no conflict of interest.

\noindent\textbf{Data availability. }
Data sharing is not applicable to this article because no datasets were generated or analyzed during the current study.

\end{document}